\documentclass[11pt,reqno]{amsart}
\usepackage[T1]{fontenc}
\usepackage{lmodern,microtype,amssymb,mathrsfs,booktabs}
\ifdefined\pdfglyphtounicode
  \InputIfFileExists{glyphtounicode-cmr.tex}{}{}
\fi
\usepackage[hmargin=1.10in,vmargin=1.08in,headheight=15pt]{geometry}
\usepackage{xcolor}
\definecolor{ink}{HTML}{174965}
\usepackage[colorlinks=true,linkcolor=ink,citecolor=ink,urlcolor=ink]{hyperref}
\hypersetup{
  pdftitle={Cyclotomic Iwasawa invariants of newforms and Greenberg's conjecture},
  pdfauthor={Vicen\c{t}iu Pa\c{s}ol and George C. \c{T}urca\c{s}},
  pdfdisplaydoctitle=true
}
\usepackage{enumitem}
\setlist{leftmargin=2em}
\newtheorem{thm}{Theorem}
\newtheorem{lemma}[thm]{Lemma}
\newtheorem{cor}[thm]{Corollary}
\newtheorem{prop}[thm]{Proposition}
\theoremstyle{remark}
\newtheorem*{remark}{Remark}
\newcommand{\Q}{\mathbf Q}
\newcommand{\Z}{\mathbf Z}
\newcommand{\C}{\mathbf C}
\newcommand{\F}{\mathbf F}
\newcommand{\OO}{\mathcal O}
\newcommand{\E}{\mathbf E}
\newcommand{\ind}{\mathbf 1}
\newcommand{\Gal}{\operatorname{Gal}}
\newcommand{\ord}{\operatorname{ord}}
\newcommand{\Tr}{\operatorname{Tr}}
\newcommand{\Sel}{\operatorname{Sel}}
\newcommand{\av}{\mathop{\mathrm{avg}}}
\newcommand{\vph}{\varphi}
\newcommand{\cS}{\mathcal S}
\newcommand{\dS}{d_{\mathcal S}}
\title[Iwasawa invariants on Galois orbits]{Cyclotomic Iwasawa invariants of newforms\\
and Greenberg's conjecture}

\author{Vicen\c{t}iu Pa\c{s}ol}
\address[V.~Pa\c{s}ol]{Simion Stoilow Institute of Mathematics of the Romanian Academy, Bucharest, Romania}

\author{George C. \c{T}urca\c{s}}
\address[G.~C.~\c{T}urca\c{s}]{Babe\c{s}-Bolyai University, Cluj-Napoca, Romania}

\date{}

\begin{document}

\begin{abstract}
Let $g$ be a fixed weight-two cuspidal newform of arbitrary nebentypus. For each tame character at $p$, take the sum of the analytic $\mu$-invariants over ordinary coefficient places, weighted by local degrees and divided by the size of the full Galois orbit of the form and character. For all sufficiently large $p$ this mean is bounded by a constant less than one, uniformly in the character. This is an orbit-averaged form of Greenberg's $\mu$-vanishing prediction. If the real subfield of the field generated by the coefficients and character values has just one prime above $p$, every ordinary $\mu$-invariant vanishes. When $a_p(g)=0$, the bound and the vanishing criterion hold separately for the two signed $p$-adic $L$-series of Pollack type over the full orbit.

For an elliptic curve over $\Q$ and a fixed finite abelian extension $F/\Q$ whose Galois group has exponent $r$, the cyclotomic Selmer $\mu$-invariants over $F$ vanish at all sufficiently large $p$ generating $(\Z/r\Z)^\times/\langle-1\rangle$. For supersingular primes in the same range, both signed Selmer groups have vanishing $\mu$-invariant. In this range the fine Selmer dual is finitely generated over $\Z_p$. Over $\Q$ the result also sharpens the exponent in the Geng--Zhai bound for the Selmer $\lambda$-invariants.
\end{abstract}
\maketitle
\vspace*{-12pt}

\section{Introduction}

For an elliptic curve over $\Q$, Greenberg predicts the vanishing
of the cyclotomic Selmer $\mu$-invariant at a prime of good
ordinary reduction at which the Galois action on the $p$-torsion
is irreducible \cite[Theorem~1.5, and Conjecture~1.11]{Gre}.
At a prime of good supersingular reduction with $a_p(E)=0$,
Pollack \cite[Conjecture~6.3]{Pol} predicts vanishing of the
analytic and algebraic $\mu$-invariants for both signs.
Geng and Zhai
\cite[Theorems 1.1--1.3]{GZ} prove vanishing for a fixed curve
at all sufficiently large ordinary primes, as well as the
signed analogue at supersingular primes and finite generation
of the fine Selmer dual over $\Z_p$. For weight-two newforms
the natural analogue over the cyclotomic $\Z_p$-extension asks
for Selmer $\mu=0$ at every ordinary coefficient place for all
sufficiently large $p$. The corresponding analytic question
asks whether at each such place the cyclotomic $p$-adic
$L$-function has a unit coefficient. The result below gives an
average rather than separate vanishing, but applies to every
component indexed by a tame character.

Let $g$ be a normalized cuspidal newform of weight two and level
$N$, with Fourier coefficients $a_j$, nebentypus $\varepsilon$
and Hecke field $K$. For an odd prime $p\nmid N$, let $\chi$
be a character of the Teichm\"uller subgroup
$\Delta=\mu_{p-1}\subset\Z_p^\times$.
Write $s$ for its order. For a primitive $s$th root $\zeta_s$ put
\[
 B=K(\zeta_s),\qquad h=[B:\Q],\qquad f_v=[B_v:\Q_p]\quad(v\mid p).
\]
The orbit consists of the pairs $(g^\iota,\chi^\iota)$ for the
embeddings of $B$. At an ordinary place, that is, a place $v$ at which $a_p$ is a unit
($v(a_p)=0$), write $\mu_v,\lambda_v$ for the analytic Iwasawa invariants of
the cyclotomic $p$-adic $L$-function on the $\chi$-component,
with periods fixed as in \S\ref{sec:sym}.

\begin{thm}\label{th:mean}
There is a constant $\rho'<1$ depending only on $g$ such that
for every sufficiently large $p$ and every $\chi$,
\[
           \frac1h\sum_{\substack{v\mid p\\v(a_p)=0}}f_v\mu_v\le \rho'.
\]
If $a_p=0$ the bound holds with all $v\mid p$ in the sum,
separately for the two signed series of \eqref{eq:sign}.
\end{thm}

The denominator counts the full orbit, not just its ordinary
part. If all places are ordinary, a positive proportion of the
orbit therefore has $\mu_v=0$, counted with local degrees. The
point is that the bound holds on \emph{each} orbit, even when
the character varies with $p$. For an elliptic curve over $\Q$ and all sufficiently large
ordinary primes, Geng and Zhai prove $\mu(L_\chi)=0$ for
characters of orders $1,2,3,4,6$ and give a lower bound for
the number of tame characters with unit constant term
\cite[Proposition~8.1 and Theorem~8.2]{GZ}.

The average gives a vanishing theorem when the fixed field
of complex conjugation in $B$ has just one prime above $p$.
The Fricke involution pairs the local tests at conjugate
places. In the one-prime case the minima of their valuations
are all equal; the bound below one then forces each minimum
to be zero. This proves $\mu_v=0$ at every ordinary place
and, when $a_p=0$, for both signed series
(Corollary~\ref{cor:one}). The integral divisibility of
Proposition~\ref{prop:kato} gives the corresponding ordinary
Selmer vanishing of $\mu$. With several primes in the real
subfield the average does not in general decide each place.

The arithmetic application is to a fixed elliptic curve over $\Q$ and a fixed finite abelian
extension $F/\Q$. Corollary~\ref{cor:arith}
proves Greenberg-type vanishing for the ordinary Selmer group
over the cyclotomic $\Z_p$-extension of $F$ at every sufficiently
large $p$ whose class generates $(\Z/r\Z)^\times/\langle-1\rangle$,
where $r$ is the exponent of $\operatorname{Gal}(F/\Q)$.
The same holds for both signs at supersingular primes.
The vanishing is a Selmer-group counterpart, in this range
of primes, to the vanishing for class groups over abelian fields
of Ferrero and Washington~\cite{FW}. It also gives
Conjecture~A of Coates and Sujatha
\cite[Conjecture~A]{CS} in that range.
This is a condition on the Frobenius of $p$ in the real subfield
$\Q(\mu_r)^+$ of the field of values of the characters of
$\operatorname{Gal}(F/\Q)$: it requires that $p$ be inert in
$\Q(\mu_r)^+$. It is not a condition on the splitting of $p$ in $F$.
For $r=1,2,3,4,6$ one has $\Q(\mu_r)^+=\Q$ and the condition is empty.
For instance, every cyclic cubic extension is covered for all
sufficiently large $p$, whatever the splitting of $p$ in it. For a character of order five, if $p$ splits in
the real quadratic subfield of $\Q(\mu_5)$, the bound may leave
one of the two places undecided. At a supersingular prime a
positive $\mu$ for this component of the fine dual requires
positive analytic $\mu$ for both signs at the same place
(\S\ref{sec:split-signs}).

The proof uses the $\chi$-weighted evaluation of the signed
modular symbol on $\{x/p^n\}-\{x'/p^n\}$, where $x,x'$ are two
lifts modulo $p^n$ of the same unit modulo $p^{n-1}$, with
$n\ge2$. At an ordinary place $v\mid p$, the valuation of such
an evaluation is at least the $\mu$-invariant of the ordinary
series. When $a_p=0$, the same bound holds at every $v\mid p$
for the signed series of parity $n-1$ (Lemma~\ref{lem:dv}).
Chakravarthy~\cite[Theorem~1.3 and \S\S5--6]{Cha} uses a
nonzero combination of symbol values at two successive
levels to obtain $\mu\le1$ for all sufficiently large
ordinary primes. His bound rules out divisibility by $p^2$,
but not by $p$. For weight-two newforms of trivial nebentypus, He and Yan
compare coefficients at the same level \cite[(3.23), p.~43]{HY}.
At a good prime, under their joint cusp surjectivity hypothesis,
they identify the ordinary analytic $\mu$-invariant, or both
signed invariants when $a_p=0$, with a boundary congruence
depth. Absolute irreducibility of the residual representation
then gives vanishing \cite[Theorems~1.6--1.7 and
Corollaries~1.8--1.9]{HY}.
Geng and Zhai~\cite[Proposition~7.2]{GZ}
use moment estimates at growing depth to find a nonzero
symbol difference of complex absolute value less than $p$.
On the trivial branch this difference is a rational integer. Over a coefficient field the
norm plays the role of absolute value. For a nonzero evaluation
$D\in B$, the $p$-adic valuation of its norm is
$\sum_{v\mid p}f_vv(D)$, and its absolute norm is at most
the $h$th power of the root mean square of $D$ over
the embeddings of $B$. A nonzero value of small mean square
thus bounds the mean of the $\mu_v$. One algebraic integer is
tested at all places together, which is why the result is an
average over the orbit. Such a value exists by an upper
bound for the mean square over the orbit (\S\ref{sec:mean}) and
a lower bound for the probability of nonvanishing
(\S\ref{sec:test}). The fourth moment of
a short Fourier sum suffices for Theorem~\ref{th:mean}.
Higher moments improve the bound for $\lambda$, but do not
lower the resulting bound for the mean of $\mu$.
Over $\Q$ the resulting exponent for the
Selmer $\lambda$-bound improves that of Geng and Zhai
\cite[Theorem 1.4]{GZ}. At fixed conductor exponents, in the ranges of tame orders in \S\ref{sec:quantitative-orbits}, \cite[Theorems~1, 3 and 27]{PP} gives nonvanishing of the complex central value. This gives a nonzero symbol value at the
chosen layer, but does not show that it remains nonzero modulo
the maximal ideal at every coefficient place above $p$.

The quantitative statements are in \S\ref{sec:quantitative-orbits}.
The local test and the comparison of the norm with the mean
square are in \S\ref{sec:sym}. The mean square of the evaluations
over an orbit is bounded in \S\ref{sec:mean}. In \S\ref{sec:test}
a short Fourier sum detects nonvanishing, and
Theorem~\ref{th:mean} is proved. The bound for all even moments
of this sum is stated in \S\ref{sec:fourth} and proved in the
appendix; \S\ref{sec:fourth} also contains the proofs of
Theorems~\ref{th:orbit} and~\ref{th:short} and of
Corollary~\ref{cor:one}. The integral divisibility of the ordinary
series by the characteristic element of the Selmer dual is proved
in \S\ref{sec:selmer}. The signed analogue over abelian fields
and the proof of Corollary~\ref{cor:arith} are in
\S\ref{sec:abelian}. Constant terms and the case of two primes in
the real subfield are treated in \S\ref{sec:anomalous}, and the
Selmer groups for a nonzero central value in \S\ref{sec:control}.

\section{Quantitative bounds and Selmer consequences}
\label{sec:quantitative-orbits}

This section states the quantitative forms of Theorem~\ref{th:mean}: the
bound on each orbit, with its dependence on the order of the tame
character and on the size of $\lambda$ (Theorem~\ref{th:orbit}); the
vanishing when the real subfield has one prime above $p$
(Corollary~\ref{cor:one}); a bound at fixed conductor exponents
(Theorem~\ref{th:short}); and the consequences for Selmer groups over
abelian fields (Corollary~\ref{cor:arith}). The proofs are given in
\S\S\ref{sec:sym}--\ref{sec:abelian}.

Each place $v\mid p$ accounts for $f_v$ embeddings into
$\overline{\Q}_p$. The embeddings of $K$ and $\Q(\zeta_s)$
agree on their intersection. For rational $g$, an orbit comprises
all characters of a given order. For large $p$, $B$ is unramified
at $p$ for every $s\mid p-1$. Normalize $v(p)=1$.

\subsection{The orbit bound}
Let $\xi$ be a character of the principal units $1+p\Z_p$ whose extension
trivial on $\Delta$ has conductor $p^n$, $n\ge2$; such characters are
called \emph{wild}. The $\chi$-component of the $p$-adic $L$-function, also called the
branch with tame character $\chi$, is its restriction to the
characters of $\Z_p^\times$ whose restriction to $\Delta$ is $\chi$;
it is a power series in one variable, constructed in \S\ref{sec:sym}.
Its value at $\xi$ is related to the normalized central value
$\tau(\chi\xi)L(g,(\chi\xi)^{-1},1)/\Omega_\delta$ by the
ordinary or signed interpolation formula \eqref{eq:interpolate}. Evaluate the $\chi$-weighted symbol on
the cusp divisors $\{x/p^n\}-\{x'/p^n\}$ for units $x,x'$ equal
modulo $p^{n-1}$. At each $v$ take the minimum valuation over
these divisors. The norm of one nonzero evaluation bounds the
sum of these minima with weights $f_v$. At a place where the value is
a unit, the depth $n$ bounds $\lambda_v$ for the corresponding
series. Let $c_g$ be the limiting mean of $|a_\ell|/\sqrt\ell$ over
primes. Its value follows from Sato--Tate equidistribution in the
non-CM case and Hecke character equidistribution in the CM case
(see the discussion following \eqref{eq:prime}). We record this
value and define $\kappa$, $b_0$, $b_*$ and $\rho$ by
\[
 c_g=\begin{cases}8/(3\pi)&\text{without CM},\\
                     2/\pi&\text{with CM},\end{cases}
 \quad \kappa=2-2c_g,\quad b_0=\frac1{1+2\kappa},\quad
 b_*=\frac1{1+\kappa},\quad \rho=\frac{1+b_*}{2}.
\]
For an elliptic curve over $\Q$ on the trivial character
branch, Geng and Zhai~\cite[Theorem~1.4]{GZ} prove
that the Selmer $\lambda$-invariant satisfies $\lambda<\exp(p^b)$
for every fixed $b>2/(2+3\kappa)$ and all sufficiently large $p$.
Corollaries~\ref{cor:one} and~\ref{cor:arith} lower the threshold
to $b_0$. The improvement comes from estimates for every fixed
even moment of the short Fourier sum used to detect nonzero
symbol values.

Fix $0\le\sigma<1$ and $0<b<1$. Write
\[
 R_\sigma(b)=\max\left\{
   \frac12\left(1+\frac{1-\sigma}{1+\kappa}\right),
   \frac32-\sigma-\left(\frac12+\kappa\right)b
 \right\}.
\]

\begin{thm}\label{th:orbit}
Uniformly for $\chi$ of order $s\ge p^\sigma$, as $p\to\infty$,
\begin{equation}\label{eq:budget}
 \frac1h\sum_{\substack{v\mid p\\ v(a_p)=0}}f_v
   \bigl(\mu_v+\ind_{\lambda_v\ge \exp(p^b)}\bigr)
 \le R_\sigma(b)+o(1).
\end{equation}
If $a_p(g)=0$, the same bound holds separately for each of the
two signed $p$-adic $L$-series, with the sum taken over all
coefficient places above $p$.
\end{thm}

The bound is strictly below one in the limit for
$b>(1-2\sigma)/(1+2\kappa)$. If every place is ordinary, at
least a proportion $1-R_\sigma(b)-o(1)$ of the orbit has
$\mu_v=0$ and $\lambda_v<\exp(p^b)$. Since $R_0(b_*)=\rho<1$,
any $\rho'$ strictly between $\rho$ and $1$ works in Theorem~\ref{th:mean}.
The proof of the latter in \S\ref{sec:fourth-orbit} uses only the
fourth moment, the case $k=2$ of Theorem~\ref{th:even}.

To see how the two terms in $R_\sigma(b)$ arise, put
$c=(1-\sigma)/(1+\kappa)$ and take $u=\min(b,c)$.
At the two depths $n\sim p^u/\log p$ of \S\ref{sec:mean},
we have $p^n\le\exp(p^b)$. The small Fourier indices and the
sieve give a mean square bound of $p^{A+o(1)}$ for the value
$D$, where $A=\max(1+u,2-\sigma-\kappa u)$.
Proposition~\ref{pr:mom} also gives
$1/\Pr(D\ne0)\le p^{A-1-u+o(1)}$ by taking the upper limit
of the exponent as $p\to\infty$ before letting $\alpha\uparrow u$
and $k\to\infty$. The norm estimate \eqref{eq:amgm} and
Lemma~\ref{lem:dv} therefore bound the left side of
\eqref{eq:budget} by $A-(1+u)/2+o(1)$.
For $b\ge c$ the two terms in $A$ agree at $u=c$, giving the
first term in $R_\sigma(b)$. For $b<c$ we have $u=b$ and
$A=2-\sigma-\kappa b$, giving the second term.

\begin{cor}\label{cor:one}
Fix $b_0<b<1$. For all sufficiently large $p$ and all $\chi$
such that the fixed field $B^+$ of complex conjugation in $B$
has just one place above $p$,
\[
                  \mu_v=0,\qquad \lambda_v<\exp(p^b)
\]
at every ordinary place. If $a_p(g)=0$, then at every coefficient place $v$ above $p$,
both signed $p$-adic $L$-series have $\mu$-invariant zero and
$\lambda$-invariant less than $\exp(p^b)$.
\end{cor}

For a fixed twist of an elliptic curve by a character $\psi$
of order $r$, take $g$ to be the primitive twist and $\chi=1$.
Then $s=1$, regardless of $r$. Since $K\subseteq\Q(\mu_r)$,
it suffices that $p\nmid r$ and $p$ generate
$(\Z/r\Z)^\times/\langle-1\rangle$. This is automatic for
$r=1,2,3,4,6$. For $r=5$ and $p\equiv\pm1\bmod5$ there are
two primes in $\Q(\mu_5)^+$. At the depth used in the proof
the two minimum valuations, one above each prime, have sum
at most one. The pair $(1,0)$ is not excluded. When $a_p=0$ the
exceptional prime may change with the sign (\S\ref{sec:anomalous}).

\subsection{Fixed conductor exponents}
Write $m=n-1$ for the layer index at conductor $p^n$.
Let $\Phi_{p^j}$ denote the $p^j$th cyclotomic polynomial.
Put $H_0=P_0=1$ and, for $m\ge1$,
\[
 H_m=(p-1)p^{m-1},\qquad
 P_m(\mathsf X)=\prod_{\substack{1\le j<m\\j\not\equiv m\bmod 2}}
                  \Phi_{p^j}(\mathsf X).
\]
Fix $\eta_0>0$ and choose a conductor exponent $n$ for which
the order $s=\ord(\chi)$ of the tame character meets the lower
bound in the corresponding column.
\[
 \begin{array}{lccccc}
 n&1&2&3&4&5\\ \midrule
 \text{lower bound on }s&p^{7/10+\eta_0}&p^{55/131+\eta_0}
         &p^{101/776+\eta_0}&1&1
 \end{array}
\]

\begin{thm}\label{th:short}
For all sufficiently large $p$ in terms of $g,\eta_0$,
\begin{equation}\label{eq:poly}
 \frac1h\sum_{\substack{v\mid p\\v(a_p)=0}} f_v
    (\mu_v+\ind_{\lambda_v\ge H_m})
 \le 1-\frac{\log\vph(s)}{2\log p}
         +O_g\left(\frac{\log\log p}{\log p}\right).
\end{equation}
If $a_p=0$, sum over all places above $p$ for the series of
parity $m$ and replace $H_m$ by $H_m-\deg P_m$.
\end{thm}

Only this theorem uses~\cite[Theorems 1, 3 and 27]{PP}. The first
column tests the constant term for $\chi\ne1$; the others test symbol values on the divisors $\{x/p^n\}-\{x'/p^n\}$
with $x\equiv x'\bmod p^{n-1}$, as in the preceding subsection. The first three
signed thresholds are
$1,p-1,(p-1)^2$.
If $s=p^{1-o(1)}$ and every place is ordinary, the first column
gives $\mu_v=\lambda_v=0$ on at least half the orbit up to $o(1)$.
If $a_p=0$ this column tests the even series. The odd
constant term is zero for $\chi\ne1$. At $s=1$ the right side
of \eqref{eq:poly} need not be less than one.

\subsection{Abelian extensions}
Let $E/\Q$ be an elliptic curve and $F/\Q$ a finite abelian
extension of group $G$ and exponent $r$. In the cyclotomic $\Z_p$-extension
of $F$, let $X$ be the dual of the classical $p$-primary Selmer
group at ordinary primes, or either signed dual of
\S\ref{sec:signed} at supersingular primes. Use $c_g,\kappa,b_0,\rho$
for the modular form associated to $E$. Write $\widehat G=\operatorname{Hom}(G,\C^\times)$ for the
character group of $G$. For each Galois orbit $\mathcal Q$ in
$\widehat G$ over $\Q$, let $d$ be the common order of its
characters. For $p\nmid r$, put
$j_d=[(\Z/d\Z)^\times:\langle p,-1\rangle]$.

\begin{cor}\label{cor:arith}
For all sufficiently large $p$, $X$ is torsion over the
cyclotomic Iwasawa algebra and
\[
 \mu(X)\le \sum_{\mathcal Q}
       \frac{\varphi(d)}{j_d}\lfloor\rho j_d\rfloor
          \le\rho [F:\Q].
\]
For fixed $b_0<b<1$ and all sufficiently large $p\nmid r$
generating $(\Z/r\Z)^\times/\langle-1\rangle$,
\[
                 \mu(X)=0,\qquad \lambda(X)<\exp(p^b).
\]
The fine Selmer dual is then finitely generated over $\Z_p$.
\end{cor}

The first bound holds for every $r$. Neither complex
multiplication nor primes shared by the conductors of $E$
and $F$ are excluded. Over $F(\mu_{p^\infty})$ index the Selmer duals by
$\theta\in\widehat G$ and $\chi\in\widehat\Delta$.
At ordinary primes the characteristic element divides the
ordinary series of the primitive twist by $\theta^{-1}$.
At supersingular primes divide the even and odd series by the
plus and minus characteristic elements respectively, first
removing one factor $T$ from the odd series if $\chi\ne1$.
Both quotients are integral and agree up to a unit.
For $\chi\ne1$ a unit in either normalized series
gives both cyclic presentations (Proposition~\ref{pr:both}).
For each rational orbit of $\theta$'s at least
$1/2-O_{E,F}(\log\log p/\log p)$ of the pairs with $\chi\ne1$
admit these presentations (Corollary~\ref{cor:pairs}).

On the trivial tame branch, suppose the central value of the
twist is nonzero. Theorem~\ref{th:control} gives the ordinary
characteristic ideal even at anomalous primes. At supersingular
primes the minus dual vanishes. The plus dual is cyclic and
vanishes unless $\theta(p)^2=-1$, when its quotient by $T$
has rank one over the coefficient ring. Theorem~\ref{th:strict}
gives a local test for nonvanishing of the fine group in the CM
case for a quadratic or trivial character.

\section{Divisibility of modular-symbol values}\label{sec:sym}

The criterion used here tests symbol values on degree-zero
cusp divisors at a finite level.

\subsection{Periods and twists}
Write $e(z)=\exp(2\pi iz)$ and extend $\varepsilon$ by zero
on nonunits modulo $N$. Put $b_j=a_j/j$. The Eichler integral of $g$, normalized
to vanish at $i\infty$, is
\[
 F_g(z)=2\pi i\int_{i\infty}^z g(w)\,dw
       =\sum_{j\ge1} b_j e(jz).
\]
At a rational cusp $r$, put $F_g(r)=\lim_{y\downarrow0}F_g(r+iy)$.
Following \cite[Definition~4.1(a)]{GS}, a modular
symbol for $\Gamma_1(N)$ is a $\Gamma_1(N)$-equivariant homomorphism on
$\operatorname{Div}^0(\mathbf P^1(\Q))$. For $\delta=\pm1$,
choose the period $\Omega_\delta$ of the signed modular symbol
$s^\delta$ so that on the generators $\{r\}-\{\infty\}$,
\[
 s^\delta(\{r\}-\{\infty\})
   =\frac{F_g(r)+\delta F_g(-r)}{2\Omega_\delta}\in\OO_K.
\]
Indeed, by Shimura's theorem, each signed Hecke eigenspace
is one-dimensional over $K$, and the corresponding complex
modular symbol is defined over $K$ after division by a period
\cite[Theorem~4.8]{GS}. For a rational cusp $r$, telescope $\{r\}-\{\infty\}$ along
the successive convergents of a continued fraction for $r$,
starting at $\infty$. Consecutive primitive columns have
determinant $\pm1$. Changing the sign of one column if needed
shows that each difference is an $\mathrm{SL}_2(\Z)$-translate
of $\{0\}-\{\infty\}$, as in the continued-fraction argument
of \cite[\S1.5 and the proof of Proposition~1.6]{Manin}.
In weight two the value on such a translate depends only on
the left coset in $\Gamma_1(N)\backslash\mathrm{SL}_2(\Z)$.
There are finitely many such values, so a single denominator
clears them on every degree-zero cusp divisor. Write $s^\delta(r)$ for
$s^\delta(\{r\}-\{\infty\})$. Choose periods for the conjugate forms to
give the conjugate symbols. The periods are fixed as $p,\chi$
vary. A fixed change of $K$-rational generator is a unit at all
places above sufficiently large rational primes. A prime $\ell$ is called good for $g$ if $\ell\nmid N$; the good
eigenvalues and the good Euler polynomials of $g$ are those at the
good primes.

Put $q=p^n$, $n\ge1$, and identify $\Delta$ with its reduction
$\Delta_q$ modulo $q$. Extend $\chi$ to the units by projection
onto $\Delta$. For $\delta=\chi(-1)$, the $\chi$-weighted
evaluation on $\{x/q\}-\{\infty\}$ is
\[
 S_n(x)=\sum_{a\in\Delta_q}\chi(a)s^\delta(ax/q)
       =\Omega_\delta^{-1}\sum_{a\in\Delta_q}\chi(a)F_g(ax/q).
\]
A bar denotes complex conjugation. For a primitive character
$\nu$ modulo $q$ of parity $\delta$,
\begin{equation}\label{eq:gauss}
 \sum_{x\in(\Z/q\Z)^\times}\bar\nu(x)s^\delta(x/q)
 =\frac{\tau(\bar\nu)}{\Omega_\delta}L(g,\nu,1),
 \qquad
 \tau(\nu)=\sum_{x\bmod q}\nu(x)e(x/q).
\end{equation}
To prove \eqref{eq:gauss}, expand $g(x/q+iy)$ in its Fourier
series for $y>0$. Sum against $\bar\nu(x)$ using the Gauss
sum identity, then integrate the resulting twisted cusp form
along the imaginary axis from $0$ to $\infty$. Thus $S_n$ pairs with twists of
tame part $\chi^{-1}$.

\subsection{The Fricke involution}
Write $g^c(z)=\overline{g(-\bar z)}$. In the determinant-normalized
weight-two action,
\[
 W_N=\begin{pmatrix}0&-1\\N&0\end{pmatrix},
 \qquad g|W_N=w_g g^c,\qquad |w_g|=1
\]
by~\cite[\S1, p.~224]{AL}. In weight two the operator of
\cite[Remark~1.1 and Proposition~4.4, pp.~2, 13]{Zy}
is $N$ times the present one. For $x$ prime to $q$ put $x^\#=-(Nx)^{-1}\bmod q$.
For $y>0$,
\begin{equation}\label{eq:fr}
 F_g(x/q)=F_g(x/q+iy)-
 w_g\varepsilon(q) F_{g^c}\left(x^\#/q+i/(Nq^2y)\right).
\end{equation}
In fact, choose $Aq-xNC=1$ and put
$\sigma=\left(\begin{smallmatrix}A&x\\NC&q\end{smallmatrix}\right)$.
The matrix $W_N\sigma^{-1}$ sends $x/q+iy$ to
$C/q+i/(Nq^2y)$, with $C\equiv x^\#\bmod q$.
Since $A\equiv q^{-1}\bmod N$,
$g^c|W_N\sigma^{-1}=w_g^{-1}\varepsilon(q)^{-1}g$.
Thus the derivative of the right side is zero. Its limit as
$y\downarrow0$ gives \eqref{eq:fr}.

Complex conjugation induces an automorphism $c$ of $B$ commuting
with every embedding into $\C$ in the sense that
$\iota(cz)=\overline{\iota(z)}$. Indeed,
$\bar a_\ell=\overline{\varepsilon(\ell)}a_\ell$ at good primes
in every embedding by the absolute values of the two reciprocal
roots~\cite[(14.10.5), p.~241]{Ka} and their product.
By strong multiplicity one, the coefficients $a_\ell$ at
primes $\ell\nmid N$, together with the diamond eigenvalues,
generate $K$, and the same compatibility holds on
adjoining roots of unity.

Let $y\to\infty$ in \eqref{eq:fr}. Since
$\overline{F_g(r)}=F_{g^c}(-r)$, inversion in $\Delta_q$ gives
\begin{equation}\label{eq:reflect}
 S_n(x)=u_\delta\varepsilon(q)c(S_n(x^\#)),\qquad
 u_\delta=-\delta w_g\bar\Omega_\delta/\Omega_\delta.
\end{equation}
The factor $u_\delta$ belongs to $K^\times$. Indeed, $W_N$
commutes with negation on cusps. On a divisor $D_0$ of degree
zero the change of variable gives
$s^\delta(W_ND_0)=-u_\delta\overline{s^\delta(D_0)}$.
Take $D_0$ with nonzero value. Hence the multiplier in
\eqref{eq:reflect} is a unit for all sufficiently large $p$.

For $n\ge2$ let $x,x'$ run through units modulo $q$ equal
modulo $q/p$, that is, through pairs in the same fibre of
reduction. The $\chi$-weighted evaluation on
$\{x/q\}-\{x'/q\}$ is
\[
 D=\sum_{a\in\Delta_q}\chi(a)\,s^\delta(\{ax/q\}-\{ax'/q\})
   =S_n(x)-S_n(x')\in\OO_B.
\]
Put
\[
 d_v(n)=\min_{x,x'}v(D),\qquad v(0)=+\infty .
\]
Reflection permutes the allowed pairs. Consequently
$d_v(n)=d_{cv}(n)$.

\subsection{Ordinary and signed series}
We recall the construction of the ordinary and signed
$p$-adic $L$-series from the finite-layer symbol values,
fixing the normalization used below.
Write $\langle x\rangle$ for projection onto
$\Gamma=1+p\Z_p$ and use the generator $\gamma=1+p$.
In $\OO_{B_v}[[T]]$ put $\mathsf X=1+T$,
$\omega_m=\mathsf X^{p^m}-1$, $\Phi_j=\Phi_{p^j}(\mathsf X)$
for $j\ge1$. At the cyclotomic layer $m=n-1$, define the group-ring
element $\Theta_m$ by
\[
 \Theta_m=\sum_{i=0}^{p^m-1} S_{m+1}(\gamma^i)\mathsf X^i
             \pmod{\omega_m}.
\]
For $m\ge1$, removing the common Teichm\"uller part $a$ of
$x,x'$ gives indices $i\equiv i'\bmod p^{m-1}$. Both entries
acquire the factor $\chi(a)^{-1}$, since
$S_n(ax)=\chi(a)^{-1}S_n(x)$.

The Hecke relation
$\sum_{t\bmod p}s^\delta((r+t)/p)=a_ps^\delta(r)-
 \varepsilon(p)s^\delta(pr)$ gives, for $m\ge1$,
\begin{equation}\label{eq:rec}
 \Theta_{m+1}\equiv a_p\Theta_m-
   \varepsilon(p)\Phi_m\Theta_{m-1}\pmod{\omega_m}.
\end{equation}
In these coordinates the corestriction from layer $m-1$
to layer $m$ is multiplication by $\Phi_m$: it sends
each basis element to the sum of its $p$ lifts
\cite[\S2.3, p.~359]{PW}.
At an ordinary place let $\alpha$ be the unit root of
$Z^2-a_pZ+p\varepsilon(p)$. Define $L_v$ by
\[
 L_v\equiv\alpha^{-m-1}
 \bigl(\Theta_m-\varepsilon(p)\alpha^{-1}\Phi_m\Theta_{m-1}\bigr)
 \pmod{\omega_m}\qquad(m\ge1).
\]
These classes are compatible by \eqref{eq:rec}, since
$\Phi_{m+1}\equiv p\bmod\omega_m$ and
$a_p-p\varepsilon(p)/\alpha=\alpha$.
This is the ordinary measure with $x$ corresponding to
$[\langle x\rangle]$.

If $a_p=0$, define $L_{v,0}$ and $L_{v,1}$ by
\begin{equation}\label{eq:sign}
 \Theta_m\equiv(-\varepsilon(p))^{\lfloor m/2\rfloor}P_m L_{v,i}
 \pmod{\omega_m}\qquad(m\equiv i\bmod 2).
\end{equation}
Here $P_0=P_1=1$ and $P_{m+1}=\Phi_m P_{m-1}$ for $m\ge1$.
By induction in \eqref{eq:rec}, $P_{m+1}$ divides $\Theta_{m+1}$.
After division the relation holds modulo
$\omega_m/P_{m+1}=\omega_{m-1}/P_{m-1}$. The factor
$-\varepsilon(p)$ gives exactly the change of scalar in
\eqref{eq:sign}, hence compatibility within each parity.
In both constructions the moduli generate nested closed ideals
tending to zero in the $(p,T)$-adic topology, since every $\Phi_j$
belongs to $(p,T)$. Completeness gives existence and uniqueness.
Equation \eqref{eq:sign} fixes the signs. The factors in $P_m$ are the $\Phi_j$ with $1\le j<m$
and $j$ of parity opposite to $m$. Up to the powers of $p$
in Pollack's normalization, these are the initial factors
of $\log_p^-$ for even $m$ and of $\log_p^+$ for odd $m$
\cite[\S4.1, Lemma~4.1 and Corollary~4.2]{Pol}.

Let $\eta=\chi\xi$ be primitive of conductor $p^{m+1}$ with
$m\ge1$ and $\xi$ wild. Then $\xi(\gamma)$ is a primitive $p^m$th root of unity, so
$\omega_m$ vanishes at $\mathsf X=\xi(\gamma)$ and the value of
$\Theta_m$ there is well defined. For a series or a class $f$
modulo $\omega_m$, write $f(\xi)$ for its value at
$\mathsf X=\xi(\gamma)$. Every unit modulo $q=p^{m+1}$ is
$x=a\gamma^i$ with $a\in\Delta_q$ and $0\le i<p^m$, and
$\eta(x)=\chi(a)\xi(\gamma)^i$. Hence
\[
 \Theta_m(\xi)=\sum_{x\in(\Z/q\Z)^\times}\eta(x)\,s^\delta(x/q),
\]
the left-hand side of \eqref{eq:gauss} with $\nu=\eta^{-1}$. This identifies the
normalized central value with a sum of modular-symbol values.
In the following identity, algebraic quantities are viewed in
$\overline{\Q}_p$ via a fixed embedding
$\iota_v:\overline{\Q}\hookrightarrow\overline{\Q}_p$
inducing $v$ on $B$. As $\Phi_m(\xi)=0$, for $i=m\bmod 2$,
\begin{equation}\label{eq:interpolate}
 \frac{\tau(\eta)L(g,\eta^{-1},1)}{\Omega_\delta}
 = \Theta_m(\xi)
 =\begin{cases}
  \alpha^{m+1}L_v(\xi)&\text{at an ordinary place},\\
  (-\varepsilon(p))^{\lfloor m/2\rfloor}P_m(\xi)L_{v,i}(\xi)
      &\text{if }a_p=0 .
 \end{cases}
\end{equation}

\subsection{Valuations on a fibre}
Write $\operatorname{red}_v$ for coefficientwise reduction to
the residue field $k_v$. For $0\ne L=\sum_{j\ge0}a_jT^j\in\OO_{B_v}[[T]]$, let
$\mu(L)=\min_j v(a_j)$ be the Gauss valuation of $L$ and $\lambda(L)$
the order at zero of $\operatorname{red}_v(p^{-\mu(L)}L)$.
Both invariants of zero are $+\infty$.
The next lemma keeps track of the full valuation in the test
of~\cite[Lemma 2.1 and Propositions 2.3, 2.6]{GZ}.

\begin{lemma}\label{lem:dv}
For $m=n-1\ge1$, let $L$ be the ordinary series or the series of
parity $m$ in \eqref{eq:sign}. Put $Q_m=0$ in the ordinary case
and $Q_m=\deg P_m$ in the signed case. If some value $D$ is nonzero
then $L\ne0$ and
\begin{equation}
 d_v(n)\ \ge\ \mu(L)+\ind_{\lambda(L)\ge H_m-Q_m}.
\end{equation}
Equality with $\mu(L)$ holds if $\lambda(L)<H_m-Q_m$.
\end{lemma}

\begin{proof}
The coefficients of $\omega_{m-1}\Theta_m$ modulo $\omega_m$
are consecutive coefficient differences on each fibre.
By telescoping and $S_n(ax)=\chi(a)^{-1}S_n(x)$, they generate
the same ideal of $\OO_{B_v}$ as the values $D$.
The ordinary correction disappears because
$\omega_{m-1}\Phi_m=\omega_m$. Thus in the finite group ring,
\[
       \omega_{m-1}\Theta_m=u\omega_{m-1}UL,
       \qquad U=1\ \text{or}\ P_m
\]
with $u$ a unit scalar. In particular $L\ne0$. The group ring
is free over $\OO_{B_v}$, so division by $p^{\mu(L)}$ followed
by reduction gives
\[
 \operatorname{red}_v(u)\,T^{p^{m-1}+Q_m}
     \operatorname{red}_v(p^{-\mu(L)}L)
       \quad\text{in } k_v[T]/(T^{p^m}),
\]
since $\Phi_j\equiv T^{(p-1)p^{j-1}}\bmod p$. This vanishes
precisely when $\lambda(L)\ge H_m-Q_m$. As $p$ is unramified
in $B$, this proves the lemma.
\end{proof}

\begin{remark}
The integral part of the valuation of a primitive central value at
one layer is given by the differences of the symbol values on the
fibres. Let $m\ge1$ and let $\eta=\chi\xi$ be as in
\eqref{eq:interpolate}. At every $v\mid p$ one has
\[
 d_v(m+1)=\left\lfloor v\left(
 \frac{\tau(\eta)L(g,\eta^{-1},1)}{\Omega_\delta}\right)\right\rfloor ,
\]
where the floor of $+\infty$ is $+\infty$. Indeed, put
$y=\xi(\gamma)$ and, in this remark, $S(j)=S_{m+1}(\gamma^j)$. Since
$\sum_{r=0}^{p-1}y^{rp^{m-1}}=0$, the normalized value equals
\[
 \Theta_m(\xi)=
 \sum_{i=0}^{p^{m-1}-1}\sum_{r=0}^{p-2}
   \bigl(S(i+rp^{m-1})-S(i+(p-1)p^{m-1})\bigr)\,y^{i+rp^{m-1}}.
\]
The powers $1,y,\ldots,y^{H_m-1}$ form an integral basis over
$\OO_{B_v}$, since $\Phi_{p^m}(1+T)$ is Eisenstein there.
Thus the floor is the minimum valuation of the displayed
differences. They generate the same ideal as all the differences
on the fibres. In particular the floor is independent of the
primitive wild character at this layer.

Compute the invariants of $\Theta_m$ on its representative of
degree less than $p^m$ in $T$. For $L,Q_m$ as in
Lemma~\ref{lem:dv}, if $\mu(L)=0$ and $\lambda(L)<H_m-Q_m$, then
\[
 \mu(\Theta_m)=0,\qquad
 \lambda(\Theta_m)=Q_m+\lambda(L)<H_m .
\]
Indeed, in $k_v[T]/(T^{p^m})$ the ordinary correction is a
multiple of $T^{H_m}$ and $P_m$ reduces to $T^{Q_m}$ in the
signed case. The same test applies at all higher layers,
of the same parity in the signed case, since $H_m-Q_m$ increases.
Under Corollary~\ref{cor:one} it holds for both types of series
as soon as $m\ge1+\lceil p^b/\log p\rceil$, since
$Q_m<p^{m-1}$ and $\lambda(L)<\exp(p^b)\le p^{m-1}$.
For the eventual formulas at fixed $p$ see Pollack and Weston
\cite[Proposition~3.7 and Theorem~4.1]{PW} and, in the nonordinary
case, Gajek-Leonard and Lei \cite[Theorem~B]{GL}.
For the role of integrality on the trivial tame component
in weight two see Lei, Pollack and Pratap
\cite[Remark~4.5 and Theorem~4.8]{LPPm}.
\end{remark}

\begin{remark}
Reflection gives a functional equation for the series themselves.
Write $-N^{-1}=a\gamma^b$ with $a\in\Delta$ and $b\in\Z_p$.
The automorphism $c$ of $B$ extends to an isomorphism
$B_{cv}\to B_v$. For $L$ in $\OO_{B_{cv}}[[T]]$, or a class
modulo $\omega_m$ with coefficients in $\OO_{B_{cv}}$, let $L^*$
be obtained by applying $c$ to the coefficients and substituting
$\mathsf X^{-1}$ for $\mathsf X$, that is, $-T/(1+T)$ for $T$.
Then $L^*$ has coefficients in $\OO_{B_v}$.
Since $(\gamma^j)^\#=a\gamma^{b-j}$, \eqref{eq:reflect} gives
\[
 \Theta_m=u_\delta\chi(a)\varepsilon(p)^{m+1}
                   \mathsf X^b\Theta_m^*\pmod{\omega_m}.
\]
It follows that, in the ordinary and signed cases respectively,
\[
 \begin{aligned}
 L_v&=u_\delta\chi(a)\mathsf X^b L_{cv}^*,\\
 L_{v,i}&=u_\delta\chi(a)\varepsilon(p)^{i+1}
       \mathsf X^{b+p^i/(p+1)} L_{cv,i}^* .
 \end{aligned}
\]
Indeed, evaluate at a primitive $p^m$-th root and use
\eqref{eq:interpolate}. In the ordinary case
$c(\alpha_{cv})=\varepsilon(p)^{-1}\alpha_v$ by the root
equation. For $m=2k+i$ the signed scalars give
$\varepsilon(p)^{m+1-2k}=\varepsilon(p)^{i+1}$, and
$P_m(\mathsf X^{-1})=\mathsf X^{-Q_m}P_m(\mathsf X)$ with
$Q_m=(p^m-p^i)/(p+1)$, so $-Q_m\equiv p^i/(p+1)\bmod p^m$.
Weierstrass preparation gives equality of the bounded series
from these evaluations. For large $p$ the multipliers are units
and inversion preserves the order at $T=0$ modulo $p$.
Thus both invariants agree at $v$ and $cv$.

For $i=0,1$ the factors $\mathsf X^{p^i/(p+1)}$ are respectively
$W^-(\mathsf X)$ and $W^+(\mathsf X)$ in Sprung's correction
\cite[Lemma~4.26 and Corollary~5.20]{Spr} of the functional
equations in \cite[Lemma~4.6 and Theorem~5.13]{Pol}.
\end{remark}

\subsection{The norm of a symbol value}
For a nonzero algebraic integer $D\in B$, factoring the norm and
applying the arithmetic--geometric mean inequality gives
\begin{equation}\label{eq:amgm}
 p^{\,2\sum_{v\mid p} f_v v(D)/h}
 \ \le |N_{B/\Q}D|^{2/h}
 \ \le \frac1h\sum_{\iota:B\hookrightarrow\C}|\iota D|^2 .
\end{equation}
For a value $D$ from a pair of lifts one has $v(D)\ge d_v(n)$ at every
$v\mid p$, so that $v(D)$ may be replaced by $d_v(n)$ on the left. The
same pair serves at all places.

For later use fix a conjugate form, a parity $\delta$ and
one unit $x$ or a pair $x,x'$ as above. Write $c_a$ for
$s^\delta(\{ax/q\}-\{\infty\})$ or
$s^\delta(\{ax/q\}-\{ax'/q\})$. Continued fractions decompose
each divisor into $O(\log q)$ unimodular paths. The symbol is
bounded on those paths, which have finitely many classes modulo
$\Gamma_1(N)$. Thus by orthogonality
\begin{equation}\label{eq:tame-parseval}
 \sum_{\chi(-1)=\delta}
 \left|\sum_{a\in\Delta_q}\chi(a)c_a\right|^2
 \le (p-1)\sum_{a\in\Delta_q}|c_a|^2\ll_g p^2\log^2 q .
\end{equation}

\section{The mean square on a single orbit}\label{sec:mean}

Geng and Zhai~\cite[Propositions 4.6, 5.3 and 6.6]{GZ} estimate
three moments for elliptic curves, uniformly in the branch.
The second moment involves a sieve on pairs of Fourier indices.
Here the mean over the embeddings of $B$ extending a fixed
embedding of $K$ is taken before these pairs are estimated.
Such embeddings fix the Fourier coefficients and replace $\chi$
by its conjugates $\chi^a$, so the mean acts on the character
alone. By \eqref{eq:mass} it reduces the total weight of the
ratios $z$ of the two Teichm\"uller representatives from $p-1$
to at most $p^{1+o(1)}/s$. Nonvanishing of the evaluation $D$
does not depend on the embedding. The correlation of
Lemma~\ref{lem:corr} and the moment bound \eqref{eq:short-norm}
for the short sum are therefore needed only at one embedding,
chosen with second moment at most the mean.

Fix $0<\alpha<u<1$. In this and the next two sections put
\begin{gather*}
 n_0=\lfloor p^u/\log p\rfloor,\qquad
 n\in\{n_0,n_0-1\},\qquad q=p^n,\\
 L=\log q\sim p^u,\qquad
 M=2^{12\lfloor p^\alpha\rfloor},\qquad L_M=\log M\asymp p^\alpha .
\end{gather*}
Choose independently a uniform unit $x$ modulo $q$ and a
uniform $t\in\F_p$. Take $x'=x+tq/p$ in the evaluation $D$. Write $\E$ and
$\Pr$ for expectation and probability with respect to $x,t$,
$\E_q^*$
for the mean over units and $\av_\iota$ for the mean over
embeddings of $B$ into $\C$. Estimates are uniform in the two
depths $n$ and in $\chi$. Constants may depend on $g$, the fixed
exponents, the moment order and the smooth cutoff below.
An upper bound $p^{o(1)}$ means $O_\epsilon(p^\epsilon)$ for
each fixed $\epsilon>0$.

\begin{prop}\label{pr:mom}
Fix an integer $k\ge2$.
Suppose $s\ge p^\sigma$, $0\le\sigma<1$. Put
$A=\max(1+u,2-\sigma-\kappa u)$, with $\kappa$ as in $\S 2$. Then
\begin{align}
 \av_\iota\E|\iota D|^2&\ll p^{A+o(1)},\label{eq:second}\\
 \Pr(D\ne0)&\gg p^{-\frac{k}{k-1}(A-1-\alpha)-o(1)}.\label{eq:prob}
\end{align}
\end{prop}

This section contains the proof of \eqref{eq:second}. The bound
\eqref{eq:prob} is proved in \S\ref{sec:fourth-orbit} for $k=2$
and in \S\ref{sec:fourth} for every $k$.
The two terms of $A$ arise as follows. The Fourier indices up to
$q/p^{100}$ contribute $O(p^{1+o(1)}L)=O(p^{1+u+o(1)})$ to the
mean square. At indices of size about $q$ the pairs that remain
after orthogonality satisfy $j\equiv zk\bmod q$ for a
Teichm\"uller representative $z$. For each $z$ the sieve bound
\eqref{eq:sieve} saves a factor $L^{\kappa+o(1)}$ over the
trivial bound for these pairs. By \eqref{eq:mass} the weights
of the ratios $z$ after averaging have sum at most
$p^{1-\sigma+o(1)}$, and orthogonality contributes a further
factor $p-1$. This gives $p^{2-\sigma-\kappa u+o(1)}$.

\subsection{The coefficient estimates}
For each conjugate form, suppressing the embedding, write
$\lambda(j)=a_j/\sqrt j$, $b_j=\lambda(j)/\sqrt j$, and let $d(j)$
denote the divisor function. Then
\begin{align}
 |\lambda(j)|&\le d(j),&
 \sum_{j\le Y}|\lambda(j)|^2&\sim C_gY,\qquad C_g>0,\label{eq:rs}\\
 \sum_{V\le k<2V}|b_{ak}b_{bk}|&\ll \max(a,b)^{-0.45},&
 \sum_{\ell\le z\ {\rm prime}}\frac{|\lambda(\ell)|}{\ell}
    &=(c_g+o(1))\log\log z. \label{eq:prime}
\end{align}
Here $a,b$ are positive integers and $V\ge1$. The first bound
in \eqref{eq:rs} follows by expanding the Euler factors, including
the linear factors at bad primes~\cite[(14.10.5), p.~241]{Ka}.

The second assertion of \eqref{eq:rs} is the Rankin--Selberg
estimate for a normalized newform of character $\varepsilon$
\cite[Proposition~5.1, (61)]{MN}, applied with weight two.

The Hecke relations give
\[
 \lambda(ak)=\sum_{d\mid(a,k)}
 \mu_{\rm M}(d)\varepsilon(d)\lambda(a/d)\lambda(k/d),
\]
where $\mu_{\rm M}$ is the M\"obius function. The triangle
inequality bounds the $\ell^2$ norm of $k\mapsto\lambda(ak)$
over $k\le Y$ by $O(Y^{1/2}d(a)^2)$. Cauchy's inequality gives
$O(d(a)^2d(b)^2/\sqrt{ab})$ for the first sum in
\eqref{eq:prime}, and this is $O(\max(a,b)^{-0.45})$ by the
divisor bound.

For non-CM $g$, let $\ell$ run over the primes in a fixed class
modulo $N$. Then $\lambda(\ell)/2$, multiplied by a fixed square
root of $\overline{\varepsilon(\ell)}$, is real and has the
semicircle distribution on $[-1,1]$
\cite[Corollary 8.4]{ST}. Hence the mean absolute value
of $\lambda(\ell)$ is $8/(3\pi)$. For CM take the unitary Hecke
character of the imaginary quadratic field giving $g$
\cite[Theorems 3.2.3(a), 3.2.5]{AIW}. At split
primes $|\lambda(\ell)|=|1+z|$, where $z$ is the quotient of
the character by its quadratic conjugate at a prime above
$\ell$. This quotient is a Hecke character of infinity type
$\alpha\mapsto\alpha/\bar\alpha$, hence of infinite order, and
by Hecke's theorem its values at prime ideals are equidistributed
on the circle. The two
choices give $z$ and $z^{-1}$. Prime ideals of degree two have
density zero, so the mean at split rational primes is $4/\pi$.
Inert primes give zero, whence the mean $2/\pi$. Partial
summation gives \eqref{eq:prime}. A conjugate of a form with CM
again has CM, by conjugation of the quadratic self-twist, so
$c_g$ is the same for all conjugate forms.

\subsection{Ratios of Teichm\"uller representatives}
For $Q$ a power of $p$ with $\log Q\gg L$, let $\mathcal R_Q(X)$
consist of the nonzero rational numbers of height at most $X$
reducing into $\Delta_Q$. The height of $a/b$ in lowest terms
is $\max(|a|,|b|)$. As in~\cite[Lemma 3.1]{GZ}, for every fixed
$C>0$ the vectors
\[
 \mathbf v(r)=(v_\ell(r)\log\ell)_\ell,\qquad
 r\in\mathcal R_Q(M^C),
\]
span a space of bounded dimension. Indeed, take an integer
$R>3/(u-\alpha)$ and $J_0=1+\lfloor p^{(u-\alpha)/3}\rfloor$.
For any $R$ such ratios, two products with exponents between $0$
and $J_0-1$ coincide modulo $Q$, since $J_0^R>p-1$.
Cross multiplication gives equality over $\Q$, since
$2M^{2CRJ_0}<Q$ for large $p$. Thus the rank is less than $R$.
Fewer than $R$ valuation coordinates therefore distinguish these
ratios up to sign. In particular
$\#\mathcal R_Q(p^C)\ll_C(1+\log p)^R$, since each of these
valuations is $O_C(\log p)$ in absolute value.

A lattice of index $d$ in $\Z^2$ with two independent points
in $[-U,U]\times[-V,V]$, $U,V\ge1$, has $O(UV/d)$ points there
\cite[Lemma 3.5]{GZ}. Indeed, the $d$ cosets of the lattice in $\Z^2$ have representatives in
the doubled box, obtained by reduction modulo the two vectors. The
translates by these representatives of the set of lattice points in
the box are pairwise disjoint and lie in the tripled box, which
contains $O(UV)$ integer points.

\subsection{Averaging the character}
Fix the restriction of $\iota$ to $K$. The embeddings of $B$
above it send $\chi$ to $\chi^a$, where $a$ runs uniformly over
a coset in $(\Z/s\Z)^\times$ of the subgroup fixing
$K\cap\Q(\mu_s)$. Take $C_0$ with
$K\cap\Q^{\rm ab}\subset\Q(\mu_{C_0})$ and set $c_0=(s,C_0)$.
Since $\Q(\mu_{C_0})\cap\Q(\mu_s)=\Q(\mu_{c_0})$, the coset is a
union of classes $a\equiv a_0\bmod c_0$ in $(\Z/s\Z)^\times$.
In one such class let $W_\chi(z)$ be the mean of $\chi^a(z)$.
Then
\begin{equation}\label{eq:mass}
 |W_\chi(z)|\le1,\qquad
 \sum_{z\in \Delta_q}|W_\chi(z)|\le
 \frac{\varphi(c_0)(p-1)d(s)}{\varphi(s)}\le p^{1-\sigma+o(1)} .
\end{equation}
Indeed, for a generator $\eta$ write $z=\eta^j$ and impose $(a,s)=1$
by M\"obius inversion. The term $k\mid a$, $k\mid s$ requires
$(k,c_0)=1$. Summation on the progression of step $c_0k$ gives zero
unless $s/(c_0k)\mid j$ and has modulus at most $s/(c_0k)$. There are
$c_0k(p-1)/s$ such $j$, and the normalizing denominator is
$\varphi(s)/\varphi(c_0)$. This proves \eqref{eq:mass} also for the
inverse character.

Apply \eqref{eq:fr} with $y=1/(\sqrt N q)$. Call the first term
on the right the direct term and the second the reflected term.
For this $y$ both are evaluated at points of imaginary part
$1/(\sqrt N q)$, so their Fourier series are damped by the same
factor $e^{-2\pi j/(\sqrt N q)}$. In
$D=S_n(x)-S_n(x')$ the Fourier terms with $p\mid j$ cancel in
both terms, since $x\equiv x'$ and $x^\#\equiv(x')^\#$ modulo $q/p$.
Each of $x,x',x^\#,(x')^\#$ is a uniform unit. Hence the mean
square of any exponential sum in one of them is at most
$q/\vph(q)$ times its mean square over all residues modulo $q$.
Write $b'_j=b_j e^{-2\pi j/(\sqrt N q)}$ for the damped
coefficients. For an interval of frequencies with the
multiples of $p$ omitted, denoted by $I$, expand the complete
square and average over one class of embeddings. Up to a fixed
period factor the result for either term is bounded by
\begin{equation}\label{eq:pairs}
 (p-1)\sum_{z\in \Delta_q}|W_\chi(z)|
       \sum_{\substack{j,k\in I\\j\equiv zk\bmod q}} |b'_j b'_k|.
\end{equation}
Indeed, each of the two terms is a sum over $\eta\in\Delta_q$
and $j\in I$ of $\chi(\eta)$ times a Fourier coefficient times
an exponential of frequency $j\eta$ modulo $q$. In the square
of its modulus, the product of the summands indexed by
$(\eta,j)$ and $(\eta',k)$ has mean zero over the residues
modulo $q$ unless $j\eta\equiv k\eta'\bmod q$. The ratio
$z=\eta'/\eta$ is thus determined by $j$ and $k$, and $p-1$
pairs $(\eta,\eta')$ have this ratio. The characters contribute
$\chi(\eta)\overline{\chi(\eta')}=\chi(z)^{-1}$. The
coefficients of the direct term are the same for all embeddings
in the class, and those of the reflected term are their
conjugates. The mean over the class therefore falls on the
character value alone and gives a factor $W_\chi(z^{-1})$ or
$W_\chi(z)$ before absolute values are taken in
\eqref{eq:pairs}. It suffices to bound the mean over one class. Indeed, let
$\mathfrak c$ run over the classes, for all embeddings of $K$ and
all $a_0$. They partition the embeddings of $B$ into sets of
equal size, so
\[
 \av_\iota\E|\iota D|^2
 =\frac1{\#\{\mathfrak c\}}\sum_{\mathfrak c}
        \av_{\iota\in\mathfrak c}\E|\iota D|^2
 \le\max_{\mathfrak c}\,\av_{\iota\in\mathfrak c}\E|\iota D|^2 .
\]
The bound for one class is uniform in the class. In
\eqref{eq:mass} the factor $\varphi(c_0)$ is at most
$\varphi(C_0)$, since $c_0\mid C_0$. On a class the form is one
of the $[K:\Q]$ conjugates of $g$, and the estimates
\eqref{eq:rs} and \eqref{eq:prime} hold for each of them, hence
with constants common to all.

\subsection{Two linear forms}
This subsection proves the sieve bound \eqref{eq:sieve}: for a
fixed ratio $z$, the pairs $(j,k)$ of size $U$ with
$j\equiv zk\bmod q$ off the line through the shortest lattice vector carry a total weight
$|\lambda(j)\lambda(k)|$ smaller than their number by a factor
$L^{\kappa-o(1)}$. On each line of the lattice $j$ and $k$ are two
linear forms in one variable, and the saving comes from the mean
$c_g<1$ of $|\lambda(\ell)|$ at primes, once for each form. The
argument follows~\cite[Lemmas 4.3--4.4]{GZ}.
Let $U_0=q/p^{100}$, $U_0\le U\le C_1qL$ for fixed $C_1$,
and $z\in\Delta_q$.
In the lattice $j\equiv zk\bmod q$ choose a shortest nonzero
sup-norm vector $(a,b)$ of length $s_0\le2\sqrt q$ by pigeonholing.
Both coordinates are nonzero. It is primitive in the lattice,
so complete it to a basis $(a,b),(c',d')$ of determinant $q$.
In the box $(U,2U]^2$ write
\[
 j=av+c'\ell_0,\qquad k=bv+d'\ell_0,\qquad ak-bj=q\ell_0 .
\]
Then $|\ell_0|\le4s_0U/q$, and for each $\ell_0$ the interval for $v$ has
length at most $U/s_0$, with $U/s_0\ge q^{1/2-o(1)}$.
For every fixed $\nu>0$,
\begin{equation}\label{eq:sieve}
 \frac1U\sum_{\substack{U<j,k\le2U\\j\equiv zk\bmod q\\\ell_0\ne0}}
 |\lambda(j)\lambda(k)|
 \ll_\nu (U/q)L^{-\kappa+2\nu+o(1)}+(1+U/q)L^{-10}.
\end{equation}

Set $z_0=\exp(L/(\log L)^5)$, $J=2\lceil(\log L)^2\rceil$ and let
$\mathcal P$ consist of primes through $z_0$ not dividing $2pab$.
Write $j=j_sj_r$, where $j_s$ is its full $\mathcal P$-part, and
similarly for $k$. Fix $\ell_0\ne0$ and prescribe $j_s=A_1$, $k_s=A_2$
with $A_i\le z_0^J$. Solubility requires $(A_1,A_2)\mid \ell_0$
and fixes one class of $v$ modulo $l=[A_1,A_2]$. At every
$\ell\in\mathcal P$ not dividing $\ell_0 A_1A_2$ two distinct classes must
be omitted, by the determinant. Truncating inclusion-exclusion at
the even order $J$ bounds the count by
\[
 \ll\frac{U}{s_0l}\left(
   \prod_{\substack{\ell\in\mathcal P\\\ell\nmid \ell_0 A_1A_2}}(1-2/\ell)
       +L^{-100}\right)+z_0^{2J}.
\]
The discrepancy is $\ll\sum_{i\le J}(2z_0)^i$ and the product
tail is at most $2^{-J}\prod_{\ell\le z_0}(1+4/\ell)$.
For any nonzero integer of size $q^{O(1)}$ the sum of the
reciprocals of its prime divisors is $O(\log\log L)$, by
splitting at $L^2$. Apply this to $2pab\ell_0A_1A_2$.
Mertens' theorem gives $O(L^{-2+o(1)})$ for the product.
Sum with weights $|\lambda(A_1)\lambda(A_2)|$. The discrepancy
contributes $\ll z_0^{5J}=q^{o(1)}$. In the sum with denominator
$l$, the Euler factors at primes not dividing $\ell_0$ are
$1+2|\lambda(\ell)|/\ell+O(\ell^{-2})$, and at $\ell\mid \ell_0$
they are at most
$\sum_{i,j\ge0}(i+1)(j+1)\ell^{-\max(i,j)}=1+O(1/\ell)$.
Their product is $\ll L^{2c_g+o(1)}$ by \eqref{eq:prime}.
Since $U/s_0\ge q^{1/2-o(1)}$, the discrepancy is absorbed
and the bound per $\ell_0$ is $\ll(U/s_0)L^{-\kappa+o(1)}$.

To restore the removed factors take a fixed integer $K_1$ with
$K_1\nu>22$, and put $t_0=1/\log z_0$. Multiplicativity and
\eqref{eq:rs} give
\begin{align*}
 \sum_{j\le2U}|\lambda(j)|^2|\lambda(j_r)|^{K_1}
 &\ll U\!\!\prod_{\substack{\ell\le2U\\\ell\notin\mathcal P}}
 \left(1+\sum_{a\ge1}(a+1)^{K_1+2}\ell^{-a}\right)
 \ll_{K_1} U L^{o(1)},\\
 \sum_{j\le2U}|\lambda(j)|^2 j_s^{t_0}
 &\ll U\prod_{\ell\in\mathcal P}\sum_{a\ge0}
       (a+1)^2\ell^{-a(1-t_0)}\ll U(\log z_0)^{O(1)}.
\end{align*}
The first bound is uniform since the excluded primes have
reciprocal sum $O(\log\log L)$, including those between
$z_0$ and $2U$. In the second use $\ell^{t_0}\le e$ for
$\ell\le z_0$. Thus the exceptional $j$ with
$|\lambda(j_r)|>L^\nu$ or $j_s>z_0^J$ have total squared
weight $\ll_\nu UL^{-21}$. Each value of $j$, and each value
of $k$, occurs in at most $1+U/q$ pairs. By Cauchy's inequality
the exceptional pairs
contribute $\ll_\nu(1+U/q)L^{-21/2}$ to \eqref{eq:sieve}.
For all other pairs multiply the estimate per $\ell_0$ by
$L^{2\nu}$ and sum over at most $8s_0U/q$ nonzero $\ell_0$.

\subsection{Proof of the mean square bound}
This subsection completes the proof of \eqref{eq:second}. By
the preceding reduction, the part of $D$ with Fourier indices in
an interval $I$ has mean square bounded by \eqref{eq:pairs}. Put
$U_0=q/p^{100}$. For $I=[1,U_0]$ the bound obtained below for
\eqref{eq:pairs} is $p^{1+o(1)}L$, by counting lattice points.
For each dyadic interval $I=(U,2U]$ with $U\ge U_0$ it is
$p^{1+o(1)}+p^{2-\sigma+o(1)}L^{-\kappa}$, by \eqref{eq:sieve}
and \eqref{eq:mass}. There are $O(\log p)$ such intervals, and
$L=p^{u+o(1)}$, so the two bounds give the two terms of $A$.
For $j,k\le U_0$ use dyadic boxes of sides of order $U,V$.
A box containing two independent vectors has $O(UV/q)$ lattice
points. Either coordinate determines the other. By H\"older's
inequality the inner sum of \eqref{eq:pairs} on this box is
\[
 \ll (UV/q)^{1/2}(UV)^{-1/4}L^{15/2}
 \le p^{-50} L^{15/2},
\]
since $\sum_{j\le x}d(j)^4\le\sum_{j\le x}d_{16}(j)\ll x\log^{15}(2x)$,
where $d_{16}$ counts ordered factorizations into sixteen factors.
In each remaining nonempty box the lattice points lie on one
line through the origin; write $(j,k)=v(a,b)$ with $(a,b)=1$. If $\max(a,b)>p^{100}$ the cost per box is
$O(p^{-45})$ by \eqref{eq:prime}. There are $O(L^2)$ boxes
per $z$. For smaller height there are only $p^{o(1)}$ ratios
$a/b$ in all. Each determines $z$ and contributes $O(L)$ by
dyadic summation in $v$. With $|W_\chi(z)|\le1$ the total
including the factor $p-1$ is $\ll p^{1+o(1)}L$.

For the remaining indices, exponential decay permits truncation
at $C_1 qL$ with error $O(q^{-2})$ for $C_1$ large in terms
of $g$. Divide into $O(\log p)$ dyadic intervals from $U_0$.
In each square $ak-bj=0$ contributes $O(p^{1+o(1)})$ including
the factor $p-1$, by the same ratio estimate with one interval
per line. For the other pairs use \eqref{eq:sieve} and
$|b'_jb'_k|\le U^{-1}e^{-4\pi U/(\sqrt N q)}|\lambda(j)\lambda(k)|$.
Since $(1+U/q)e^{-4\pi U/(\sqrt N q)}\ll1$, \eqref{eq:mass} bounds their
contribution by
\[
     p^{2-\sigma+o(1)}(L^{-\kappa+2\nu}+L^{-10}).
\]
Apply the $L^2$ triangle inequality over embeddings and residues
to the sums on these intervals and the small range. Squaring
costs $O((\log p)^2)$ times the largest bound. Letting $\nu$
decrease to zero proves \eqref{eq:second}.

\section{A Fourier test for nonvanishing}\label{sec:test}

Fix a complex embedding of $B$ and suppress it in the notation. Nonvanishing of $D$ is detected
by its correlation with a short Fourier sum, as
in~\cite[\S5]{GZ}. For complex coefficients the pairing is
Hermitian. The Euler factors at a bounded set $\cS$ of primes are
removed from $S_n$ by an operator $\mathcal P$, so that only
frequencies prime to $\cS$ remain and \eqref{eq:depleted} applies.
The short sum $Y$ below is correspondingly replaced by its image
$Z$ under the adjoint operator.

Choose a set $\cS$ of fewer
than $R$ primes whose valuations distinguish the members of
$\mathcal R_{q/p}(M^4)$ up to sign. Such a set exists by the
rank bound for ratios in \S\ref{sec:mean}. The primes of $\cS$ may be
taken at most $M^4$ and different from $p$, since the valuations
of these ratios vanish at all other primes.
Write $\dS=\prod_{\ell\in\cS}\ell$. For $Q=q,q/p$,
\begin{equation}\label{eq:depleted}
 (ab,p\dS)=1,\quad 1\le a,b\le M^4,\quad a/b\bmod Q\in \Delta_Q
       \quad\Longrightarrow\quad a=b .
\end{equation}
Indeed $a/b$ and $1$ both belong to $\mathcal R_{q/p}(M^4)$ and
have the same valuations at the primes of $\cS$, hence agree up
to sign. The set $\cS$ may vary with the depth $n$.

Choose a fixed smooth nonincreasing $w$ on $[0,\infty)$ equal to
one on $[0,1/2]$ and zero on $[1,\infty)$. Put
\[
 W(j)=w(j/M)-w(j/\sqrt M),\qquad
 G(v)=\sum_{(j,p\dS)=1} b_jW(j)e(jv).
\]
Thus $W$ is supported on $[\sqrt M/2,M]$ and is one on
 $[\sqrt M,M/2]$. The diagonal sum satisfies
\begin{equation}\label{eq:diag}
 J_M=\sum_{(j,p\dS)=1}|b_j|^2 W(j)\asymp L_M.
\end{equation}
The upper bound follows from \eqref{eq:rs}. For the lower bound,
the sum of $|b_j|^2$ on $[M^{2/3},M/2]$ is $\asymp L_M$ by
partial summation. Write $j=dm$, where $d$ is the part supported
on $\mathcal F=\cS\cup\{p\}$. By multiplicativity and
\[
 \sum_{d\ {\rm supported\ on}\ \mathcal F}\sqrt d\,|b_d|^2
 \le\prod_{\ell\in\mathcal F}\sum_{a\ge0}(a+1)^2\ell^{-a/2}
 \ll_R1,
\]
the terms with $d>M^{1/6}$ contribute $O_R(M^{-1/12}L_M)$.
Otherwise $\sqrt M\le m\le M/2$, so $W(m)=1$ and the remaining
sum is $O_R(J_M)$. This proves \eqref{eq:diag} uniformly in
the deleted primes; cf.~\cite[Lemma~5.2]{GZ}.

With $U_dF(x)=F(dx)$, define
\[
 \mathcal P=\prod_{\ell\in\cS}\left(1-b_\ell U_\ell+
      \frac{\varepsilon(\ell)}{\ell}U_\ell^2\right)=\sum_d c_d U_d,
 \qquad Y(x)=\sum_{\eta\in \Delta_q}\chi(\eta)G(\eta x/q).
\]
At a prime dividing the level the quadratic term is zero.
The number of nonzero $c_d$ is bounded, $|c_d|\ll d^{-1/2}$ and
\begin{equation}\label{eq:conv}
 \sum_{d\mid l} c_d b_{l/d}=b_l\ind_{(l,\dS)=1}
\end{equation}
by the local Hecke polynomials. Put
\[
 Z=\mathcal P^*Y=\sum_d\bar c_d U_{d^{-1}}Y ,
\]
where $d^{-1}$ is the inverse modulo $q$. This is the image of
$Y$ under the adjoint of $\mathcal P$ for the mean over units.
Evaluate $Z$ at $x$. All its frequencies are units at $p$, so
its mean on each fibre is zero. Conditionally on the fibre,
$x$ and $x'$ are independent, so the term $S_n(x')$ of $D$
contributes nothing to $\E(D\bar Z)$.
Consequently
\begin{equation}\label{eq:adjoint}
 \E(D\bar Z)=\E_q^*(S_n\bar Z)=\E_q^*((\mathcal P S_n)\bar Y).
\end{equation}

\begin{lemma}\label{lem:corr}
For every embedding,
$\E(D\bar Z)=\Omega_\delta^{-1}(p-1)J_M+o(1)$.
In particular $|\E(D\bar Z)|\gg p L_M$.
\end{lemma}

\begin{proof}
Use \eqref{eq:fr} in \eqref{eq:adjoint} with $y=q^{-3/2}$.
The reflected term contains the mean $\E_q^*$, over the units $x$ modulo
$q$, of $e((-j\eta' x-k(Nd\eta x)^{-1})/q)$, with $p\nmid j$. Its modulus
is $\ll(n+1)q^{-1/2}$ by the Weil bound for Kloosterman sums
\cite[(1.23)]{FGKM}. For this $y$ the reflected term is evaluated at imaginary part
$1/(N\sqrt q)$, so its Fourier series is effectively of length
$\sqrt q$ and, by \eqref{eq:rs}, its coefficients have total
modulus $O_\nu(q^{1/4+\nu})$. Those of the short sum have total
modulus $O_\nu(M^{1/2+\nu})$, and there are $(p-1)^2$ pairs
$\eta,\eta'$. The total cost is therefore
$\ll_\nu p^2(n+1)M^{1/2+\nu}q^{-1/4+\nu}=o(1)$ for small fixed
$\nu>0$.

For the direct term write $z=\eta'/\eta$, the ratio of the short
to the long Teichm\"uller index. The mean over the units $x$ modulo $q$ of $e(ax/q)$ is
$(p\ind_{q\mid a}-\ind_{q/p\mid a})/(p-1)$. The two sums before
multiplication by $p/(p-1)$ and $-1/(p-1)$ and by the period
factor are therefore
\[
 (p-1)\sum_{z\in \Delta_Q}\overline{\chi(z)}
 \sum_{(j,p\dS)=1}\bar b_j W(j)
 \sum_d c_d\sum_{\substack{k\ge1\\dk\equiv zj\bmod Q}}
              b_k e^{-2\pi k/q^{3/2}},\qquad Q=q,q/p .
\]
For $0<\nu<1/10$ bound the first term with $dk>M^4$ in each
progression by
\[
 |c_d b_k|\ll_\nu d^{-1/2}(M^4/d)^{-1/2+\nu}
      = M^{-2+4\nu}d^{-\nu},
\]
even for $d>M^4$. The rest is bounded by the integral of
$t^{-1/2+\nu} e^{-2\pi t/q^{3/2}}$ divided by $Q$, up to a
constant. Summing over the $O_R(1)$ indices $d$ and over $j,z$
gives a total error
\[
 \ll_\nu p^2 M^{1/2+\nu}
       \bigl(M^{-2+4\nu}+q^{3/4+2\nu}/Q\bigr)=o(1).
\]
For $dk\le M^4$ dropping the exponential costs
$O_\nu(p^2M^{13/2+5\nu}q^{-3/2})=o(1)$. Here $p=M^{o(1)}$,
$M=q^{o(1)}$, and $Q\ge q/p$. Group by $l=dk$. By \eqref{eq:conv}
only $l$ prime to $\dS$ remain. The congruence implies $p\nmid l$, so
\eqref{eq:depleted} forces $l=j$ and $z=1$. Both moduli yield
$(p-1)J_M+o(1)$, and their multipliers add to one.
\end{proof}

\subsection{The fourth moment and the mean of the local minima}
\label{sec:fourth-orbit}
For the sum just constructed one has
\begin{equation}\label{eq:short-fourth}
 \frac1q\sum_{x\bmod q}|Y(x)|^4\ll p^{2+o(1)}L_M^2 .
\end{equation}
This is the case $k=2$ of Theorem~\ref{th:even} below, applied
with $\beta=1/2$, $\mathcal D=\cS\cup\{p\}$, $c_\eta=\chi(\eta)$
and $t_\eta=0$. The proof of that theorem, given in the appendix,
does not use the present section. For elliptic curves compare
\cite[Proposition~6.6]{GZ}.

\begin{proof}[Proof of Proposition~\ref{pr:mom} for $k=2$ and of
Theorem~\ref{th:mean}]
Choose an embedding $\iota$ with second moment at most the mean
in \eqref{eq:second}. The event $D\ne0$ is independent of the
embedding. Write $\|Z\|_{2k}$ for the norm on the units with
probability measure. For any fixed $k\ge2$ for which
\begin{equation}\label{eq:short-norm}
                     \|Z\|_{2k}\ll p^{1/2+o(1)}L_M^{1/2},
\end{equation}
Lemma~\ref{lem:corr} and H\"older's inequality give
\[
 pL_M\ll|\E(\iota D\bar Z)|
 \le(\E|\iota D|^2)^{1/2}\|Z\|_{2k}\Pr(D\ne0)^{(k-1)/(2k)} .
\]
This proves \eqref{eq:prob} for that $k$. In particular
\eqref{eq:short-fourth} gives \eqref{eq:short-norm} for $k=2$:
restriction to units costs at most $q/\vph(q)$ in the moment,
unit dilations preserve their measure and $\sum_d|c_d|\ll1$.

Put $\bar d=h^{-1}\sum_{v\mid p}f_v d_v(n)$, including all
places. Apply \eqref{eq:amgm} to each pair with $D\ne0$ and take
the expectation over the pairs. This gives
$p^{2\bar d}\Pr(D\ne0)\le\av_\iota\E|\iota D|^2$. Thus, by
\eqref{eq:second} and \eqref{eq:prob},
\begin{equation}\label{eq:fixed-order}
       2\bar d\le A+\frac{k}{k-1}(A-1-\alpha)+o(1).
\end{equation}
Take $c=(1-\sigma)/(1+\kappa)$ and $u=\min(b,c)$.
At either depth $0<H_{n-1}-Q_{n-1}<p^n\le\exp(p^b)$.
Some value $D$ is nonzero by \eqref{eq:prob}. Hence
Lemma~\ref{lem:dv} bounds the left side of
\eqref{eq:budget} by $\bar d$, at the depth of the prescribed
parity in the signed case.

Since $A-1-u=(1+\kappa)(c-u)$, taking the upper limit in $p$
in \eqref{eq:fixed-order} and then letting $\alpha\uparrow u$ gives
\begin{equation}\label{eq:fourth-orbit}
 2\limsup_{p\to\infty}\bar d
 \le 1+c+\frac{k+(2k-1)\kappa}{k-1}\max(c-b,0).
\end{equation}
The bound is uniform in both depths and the permitted characters.
At $\sigma=0$, $b=b_*$ the last term vanishes. Thus $k=2$
already gives $\limsup\bar d\le\rho$, proving Theorem~\ref{th:mean}.
\end{proof}

\section{Higher moments and the bound for \texorpdfstring{$\lambda$}{lambda}}\label{sec:fourth}

This section proves the bound \eqref{eq:short-norm} for every
$k$. This completes the proof of Proposition~\ref{pr:mom} and
gives Theorem~\ref{th:orbit} and Corollary~\ref{cor:one}. The
bound follows from Theorem~\ref{th:even} below, an estimate for
all even moments of the short sum. For $k=2$ and an elliptic
curve it is the fourth moment estimate of Geng and
Zhai~\cite[Proposition 6.6]{GZ}. When the $2k$th moment in
\eqref{eq:allmoments} is expanded, the terms that remain are
indexed by the solutions of the congruences \eqref{eq:rows},
which are linear relations with coefficients at most $M$ among
$2k$ Teichm\"uller representatives. Two points require care.
Several distinct representatives can enter the same relation.
And even when all the representatives coincide, replacing the
Fourier coefficients by their absolute values in the count of
solutions loses a power of $M$, so the cancellation among them
has to be kept.

Retain $n,q,\alpha,u,w$ from \S\S\ref{sec:mean}--\ref{sec:test}
and allow any $M$ with $L_M=\log M\asymp p^\alpha$ for fixed
comparison constants. As in \S\ref{sec:sym}, an element of $\Delta$ is identified with
its residue modulo any power of $p$; reduction is injective on
$\Delta$. For a finite set $\mathcal D$ of primes,
write $j\perp\mathcal D$ if none divides $j$ and put
\[
 G_{U,V}(v)=\sum_{j\perp\mathcal D} b_j
             \bigl(w(j/V)-w(j/U)\bigr)e(jv)\qquad(1\le U\le V).
\]

\begin{thm}\label{th:even}
Fix $0<\beta<1$, an integer $k\ge1$ and a bound on
$|\mathcal D|$. Uniformly for $|c_\eta|\le1$,
$t_\eta\in\mathbf R$ and all such $\mathcal D$,
\begin{equation}\label{eq:allmoments}
 \frac1q\sum_{x\bmod q}
 \left|\sum_{\eta\in\Delta} c_\eta
 G_{M^\beta,M}\left(\frac{\eta x}q+t_\eta\right)\right|^{2k}
 \ll p^{k+o(1)} L_M^k .
\end{equation}
\end{thm}

The proof is given in the appendix. Its steps are the following.
Partition the Teichm\"uller representatives into sets, called
\emph{cells}, in which ratios to a fixed representative admit
algebraic approximations of small height. Within each cell,
high precision transfers the moment to a torus without
changing the Fourier coefficients. Relations between cells are
controlled by their rank and the finiteness of factorizations
in a fixed finite-dimensional subspace, as in the proof of
Lemma~\ref{lem:cells}. Both arguments require a bound on
the degrees of the approximants. It suffices to obtain it on
a subsequence of every sequence with $p\to\infty$, since an
estimate that fails along a sequence fails along each of its
subsequences.

\subsection{Proofs of Theorem~\ref{th:orbit} and
Corollary~\ref{cor:one}}
\begin{proof}[Conclusion of Proposition~\ref{pr:mom}]
Apply Theorem~\ref{th:even} with $\beta=1/2$,
$\mathcal D=\cS\cup\{p\}$, $c_\eta=\chi(\eta)$ and $t_\eta=0$.
The passage from $Y$ to $Z$ in \S\ref{sec:fourth-orbit} gives
\eqref{eq:short-norm}, hence \eqref{eq:prob}, for every fixed $k\ge2$.
\end{proof}

\begin{proof}[Proof of Theorem~\ref{th:orbit}]
By the preceding proof, \eqref{eq:fourth-orbit} now holds for
every fixed $k\ge2$, and $\bar d$ bounds the left side of
\eqref{eq:budget}. The upper limit of $2\bar d$ is therefore at
most the infimum over $k$ of the right side of
\eqref{eq:fourth-orbit}, which is
\[
             1+c+(1+2\kappa)\max(c-b,0)=2R_\sigma(b).
\]
No uniformity in $k$ is required. For fixed $k$ the right side
is less than two precisely when
$b>(k-(2k-1)\sigma)/(k+(2k-1)\kappa)$.
\end{proof}

\begin{proof}[Proof of Corollary~\ref{cor:one}]
The places of $B$ above a prime $w\mid p$ of $B^+$ are conjugate
under $c$, so the minima $d_v(n)$ at these places agree by
\eqref{eq:reflect}. Their common value is a nonnegative integer
with weight $[B^+_w:\Q_p]/[B^+:\Q]$ in $\bar d$. It is therefore
zero whenever this weight exceeds $R_\sigma(b)$ by a fixed
positive amount and $p$ is sufficiently large. In particular,
for a single $w$ the weight is one and $R_0(b)<1$ for $b>b_0$.
By Lemma~\ref{lem:dv}, $d_v(n)=0$ gives $\mu=0$ and
$\lambda<H_{n-1}-Q_{n-1}<\exp(p^b)$ for the series concerned.
If $a_p=0$ the two depths give the two parities.
\end{proof}

For the example following Corollary~\ref{cor:one} in
\S\ref{sec:quantitative-orbits}, the coefficient field
of the primitive twist lies in $\Q(\mu_r)$ by strong multiplicity
one. The Frobenius of $p$ acts on $\Q(\mu_r)^+$ as $p$ modulo
$r$ up to sign. The generation condition therefore gives one
prime in that real field. For the case of two real primes see
\S\ref{sec:anomalous}.

\begin{remark}
The statement of~\cite[Theorem 1.4]{GZ} holds with the threshold
$b_0$ in place of $2/(2+3\kappa)$. This is not used in the sequel.
To see it, take $g$ attached to $E/\Q$ and $\chi=1$. The analytic
invariants in that theorem are defined with the normalization
of~\cite[\S2]{GZ}, which compares with the present one as follows.
With the notation of~\cite[(2.1), p.~4]{GZ}, taking
$\Omega_+=\Omega_E/d_E$ gives their integral plus modular symbol, since
$F_g(-x)=\overline{F_g(x)}$ at rational cusps. A fixed rational
change of generator is a $p$-unit for large $p$. The proof of
Corollary~\ref{cor:one} shows that $d_v(n)=0$ at two consecutive
depths, that is, that $S_n$ is not constant modulo $p$ on some
fibre. This is the hypothesis of~\cite[Propositions 2.3 and 2.6]{GZ}, which give the bound for their analytic invariants,
since the fixed factor $2d_{\rm KK}$ in their (2.4) is a unit for
large $p$. Their analytic sign is $+$ for $m$ odd and $-$ for $m$
even. For the Selmer invariants take $F=\Q$ in
Corollary~\ref{cor:arith}.
\end{remark}

\subsection{Nonvanishing at fixed conductor exponents}
The proof of Theorem~\ref{th:short} uses the following result
of~\cite{PP}, stated here in weight two. Let $\nu$ be a primitive
Dirichlet character of conductor $p^n$ and let $s$ be the order
of its tame part, that is, of its restriction to the
Teichm\"uller subgroup. Fix $\eta_0>0$. For all sufficiently large
$p$ in terms of $g$ and $\eta_0$,
\[
                         L(g,\nu,1)\ne0
\]
in each of the following cases: $n\ge4$
\cite[Theorem~1]{PP}; $n=1$ and $s\ge p^{7/10+\eta_0}$
\cite[Theorem~3]{PP}; $n=2$ and $s\ge p^{55/131+\eta_0}$, or
$n=3$ and $s\ge p^{101/776+\eta_0}$ \cite[Theorem~27]{PP}. For
$n\ge4$ the bound on $p$ depends only on $g$, not on $n$.
These are the conditions of the table in
\S\ref{sec:quantitative-orbits}.

\begin{proof}[Proof of Theorem~\ref{th:short}]
Choose a primitive $\nu$ of conductor $p^n$ with tame part
$\chi^{-1}$. Its tame part has order $s$, so $L(g,\nu,1)\ne0$
by the result just recalled. Only one such twist is needed.

For $n\ge2$ the wild character sums to zero on each fibre.
The nonzero sum in \eqref{eq:gauss} therefore implies that
$S_n$ is not constant on some fibre. For a pair of lifts with
nonzero value $D$, Lemma~\ref{lem:dv} bounds the asserted local
summand by $v(D)$.
For $n=1$ take $D=S_1(1)\ne0$ by \eqref{eq:gauss}.
Here $\chi\ne1$, so summing the Hecke relation against $\chi$
gives $\Theta_1(1)=a_p\Theta_0(1)$. The ordinary constant is
$\alpha^{-1}D$ by the root equation. At $a_p=0$ the even
constant is $D$ and the odd one is zero. In either asserted
case $v(D)\ge\mu+\ind_{\lambda\ge1}$.

The embeddings of $B$ give distinct pairs of embeddings of $K$
and tame characters. Since $n\le5$, \eqref{eq:tame-parseval}
and \eqref{eq:amgm} give
\[
  p^{2\sum_{v\mid p}f_v v(D)/h}
       \ll_g p^2\log^2 p/h .
\]
Take logarithms and use $h\ge\varphi(s)$.
\end{proof}

\begin{remark}
The bound of Theorem~\ref{th:short} also controls the central values
at all the coefficient places above $p$, ordinary or not. For $n\ge2$
in that theorem, the same bound
\eqref{eq:poly} holds with the left side replaced by
\[
 \frac1h\sum_{v\mid p} f_v\left\lfloor v\left(
 \frac{\tau(\chi\xi)L(g,(\chi\xi)^{-1},1)}{\Omega_\delta}
 \right)\right\rfloor
\]
for every wild $\xi$ of order $p^{n-1}$. Indeed each floor is
$d_v(n)\le v(D)$ by the calculation following Lemma~\ref{lem:dv}.
This includes places with $v(a_p)>0$ even when $a_p\ne0$.
In particular, on a proportion at least
$\log\varphi(s)/(2\log p)-O_g(\log\log p/\log p)$ of the orbit
these values all have valuation less than one at the given layer.
\end{remark}

\subsection{Additive quadratic twists}
This subsection relates the elements $\Theta_m$ of an elliptic curve
to those of its quadratic twist with additive reduction at $p$
(Proposition~\ref{pr:additive}). It is not used in the sequel.

Let $E/\Q$ be an elliptic curve. For a sufficiently large prime $p$ of
good reduction let $\psi_p$ be the quadratic character modulo $p$, put
$p^*=\psi_p(-1)p$, and let $E^*=E^{(p^*)}$ be the twist of $E$ by
$\psi_p$; it has additive reduction at $p$. Write $\Theta_m(E,\chi)$
for the element of \S\ref{sec:sym} attached to the newform of $E$ and
to the tame character $\chi$. The element $\Theta_m(E^*,\chi)$ is
defined in the same way, with the real N\'eron period of $E^*$ on the
even components. The invariants $\mu$ and $\lambda$ of these elements
are computed on their representatives of degree less than $p^m$ in
$T$.

\begin{prop}\label{pr:additive}
Let $\chi(-1)=\psi_p(-1)$ and $m\ge1$. Then
\[
 \Theta_m(E^*,\chi\psi_p)=\upsilon\,\tau_m\,\Theta_m(E,\chi),\qquad
 \tau_m=\sum_{t\bmod p}\psi_p(t)[1+tp^m]^{-1},
\]
where the brackets denote group elements in the layer of order $p^m$
and $\upsilon$ is a $p$-adic unit. Let $L$ and $Q_m$ be as in
Lemma~\ref{lem:dv} for the $\chi$-component of $E$; in the signed case
$L$ is the series of parity $m$ in \eqref{eq:sign}, including any
factor $T$ in the odd series. If $H_m/2+Q_m+\lambda(L)<p^m$, then
\[
 \mu(\Theta_m(E^*,\chi\psi_p))=\mu(L),\qquad
 \lambda(\Theta_m(E^*,\chi\psi_p))=H_m/2+Q_m+\lambda(L).
\]
\end{prop}

\begin{proof}
Let $F_E$ and $F_{E^*}$ be the Eichler integrals of the newforms of
$E$ and of $E^*$. The Fourier expansion gives
$F_{E^*}(z)=\tau(\psi_p)^{-1}\sum_{a\bmod p}\psi_p(a)F_E(z+a/p)$,
since $p$ is prime to the conductor of $E$. In the sum over
the units $x\bmod p^{m+1}$ put $a=xt\bmod p$ and replace $x$ by
$x(1+tp^m)$. Since $\psi_p(a)=\psi_p(x)\psi_p(t)$, the tame weight
on the new variable is $\chi$ and the group element acquires
the factor $[1+tp^m]^{-1}$. This gives the identity, with
$\upsilon=\Omega_{E,\psi_p(-1)}/(\tau(\psi_p)\Omega_{E^*}^+)$. This
scalar is a $p$-adic unit by \cite[Theorem~4.2]{LPPa}, using the
imaginary period for the minus sign and $\tau(\psi_p)^2=p^*$. The
periods fixed for $E$ differ from the N\'eron periods by fixed
rational factors.

The elements $[1+tp^m]$ form the subgroup of order $p$,
whose sum is $\Phi_m$. Thus $\tau_m\Phi_m=0$ and
$\tau_m^2=\psi_p(-1)(p-\Phi_m)$, by the evaluation of the quadratic
Gauss sum. Consequently the reduction of $\tau_m$ modulo $p$ has
order $H_m/2$ in $T$. The ordinary correction disappears on
multiplication by $\tau_m$. In the signed case use \eqref{eq:sign}.
Divide by $p^{\mu(L)}$ and reduce modulo $p$. If
$H_m/2+Q_m+\lambda(L)<p^m$, the product is not zero modulo $T^{p^m}$,
and the two formulas follow.
\end{proof}

In particular take $\chi=\psi_p$, so that the component for $E^*$ is
the trivial one. For fixed $b_0<b<1$, Corollary~\ref{cor:one} applies
with $B=\Q$. The formulas hold with $\mu(L)=0$ for every
sufficiently large good $p$ and every $m\ge1+\lceil p^b/\log p\rceil$, since
$\lambda(L)<\exp(p^b)\le p^{m-1}$ and $Q_m<p^{m-1}$.
This verifies the hypotheses and gives a uniform starting layer
for the formulas of Lei, Pollack and Pratap
\cite[Theorems~4.3 and~4.5]{LPPa} in this family.
For the ordinary quadratic component see also Geng and Zhai
\cite[Proposition~8.1]{GZ}.
For $\chi$ of order $s\ge p^{7/10+\eta_0}$ and the prescribed
parity, the first column of Theorem~\ref{th:short} gives a
unit series on a proportion at least
$\log\varphi(s)/(2\log p)-O_E(\log\log p/\log p)$ of the
conjugates of $\chi$. On the corresponding components of $E^*$
the formula therefore holds with $\lambda(L)=0$ at every
$m\ge1$ in the ordinary case and every even $m\ge2$ in the
supersingular case.

\section{Ordinary Selmer groups}\label{sec:selmer}

This section proves that at an ordinary place, for all
sufficiently large $p$, the characteristic element of the dual
Selmer group of $g$ divides the series $L_v$ of \S\ref{sec:sym}
in $\OO[[\Gamma]]$, on each $\chi$-component
(Proposition~\ref{prop:kato}). The $\mu$- and
$\lambda$-invariants of the Selmer dual are then at most those
of $L_v$, so the bounds for the analytic invariants pass to the
Selmer groups. The divisibility is used in $\OO[[\Gamma]]$
itself, and not only after inverting $p$, because $\mu$ records
divisibility by $p$. For good ordinary reduction, Kato proves the height-one bound
away from $p$ in \cite[Theorem~17.4(2)]{Ka}. His integral
argument assumes $p\ne2$, the image condition (12.5.2) and
good generators in the sense of \S17.5
\cite[Theorem~17.4(3) and \S17.13, pp.~273--274, 279--280]{Ka}.
We follow the lattice convention of the proof in \S17.13.
For $f=g$ the generators belong to the realizations of
$f^*=g^c$, and goodness is tested on a lattice $\mathcal T_0$
for $g^c$. The Selmer lattice for $g$ is
$\mathcal T=\mathcal T_0^\vee(-1)$.
Lemma~\ref{lem:kglobal} supplies the integral global bound,
including the CM case. Lemma~\ref{lem:ratio} compares the periods
with those of \S\ref{sec:sym}, and Proposition~\ref{prop:kato}
gives the divisibility for $L_v$.

In this section, the references written with dotted numbers, such as
Theorem~12.5 or (17.13.1), refer to \cite{Ka}. Kato's newform $f$ is
taken to be $g^c$ in his \S\S12--15, for the global classes, and to be
$g$ in his \S\S16--17, for the ordinary comparison. His $f^*$ is the
form with the complex conjugate coefficients: it is $g$ in the first
case and $g^c$ in the second.

This section is the most technical of the article. Its proofs consist
in verifying, at every coefficient place above a sufficiently large
$p$, the integral hypotheses under which the arguments of \cite{Ka}
give the divisibility, and they are meant to be read with that article
at hand. The later sections use the notation fixed below, the
statements of Lemmas~\ref{lem:kglobal} and~\ref{lem:ratio} and of
Proposition~\ref{prop:kato}, and the formula \eqref{eq:common-length}.

Fix $g$ as in \S\ref{sec:sym}. Since
$\mu_s\subset\Q_p$, the completion $B_v$ is already the
completion of $K$ under the same embedding. Write $\OO$ for its
integers and $V_v(g)$ for Kato's representation, with inverse arithmetic Frobenius on inertia invariants at $\ell\ne p$ as in~\cite[(14.10.3), p.~240]{Ka}. Put
\[
 G_\infty=\Gal(\Q(\mu_{p^\infty})/\Q)=\Delta\times\Gamma,
 \qquad \Lambda=\OO[[G_\infty]]
       =\prod_{\chi\in\widehat\Delta}\OO[[\Gamma]] .
\]
Let $\kappa_p$ be the cyclotomic character, $\omega$ its
restriction to $\Delta$ and $e_\chi$ the projector onto the
component where $\Delta$ acts by $\chi$. Use the contragredient
action on duals. The notation of
\cite[\S\S6.2--6.3, 8.3, 9.4 and 12.1--12.3]{Ka} corresponds to the
present one as follows. Kato's $F,\lambda,F_\lambda,O_\lambda$ are
$K,v,B_v,\OO$, and his $V_{F_\lambda}$ is $V_v$. In his decomposition
$G_\infty=\Delta\times G_\infty^1$ \cite[\S12.1, p.~219]{Ka} the
factor $G_\infty^1$ is $\Gamma$. His $\kappa$ is $\kappa_p$ and his
$\sigma_a$ is $[a]$. For $\chi=\omega^j$, $e_\chi\Lambda$ is his
quotient $O_\lambda[[G_\infty]]_j$ of $\Lambda$, on which $\Delta$
acts by $\kappa^j$ \cite[\S12.1, pp.~219--220]{Ka}. At layer $m$
of \S\ref{sec:sym} his conductor exponent is $n=m+1$.

For a stable lattice $\mathcal T\subset V_v(g)$
put
\[
 Y(\mathcal T)=
 \operatorname{Hom}_{\OO}\left(
   \varinjlim_n\Sel(\Q(\mu_{p^n}),\mathcal T(1)),B_v/\OO\right).
\]
The limit is by restriction. In the notation of \S14.1,
pp.~234--235, the discrete coefficients are
$\mathcal T(1)\otimes_{\OO}(B_v/\OO)$. Each local condition
is the image of the finite condition on $V_v(g)(1)$.
In the ordinary case the twist $(-1)$ in the definition of
$\operatorname{Sel}_\infty$ in \cite[\S17.3, p.~273]{Ka}
becomes $(1)$ on dualizing, so $X(\mathcal T)=Y(\mathcal T)(1)$.

\subsection{The integral global inequality}
Choose a stable lattice $\mathcal T_0$ in
$V_v(g^c)$ and take $\mathcal T=\mathcal T_0^\vee(-1)$,
with $\vee$ the $\OO$-dual, by (14.10.1). For almost all $v$
the stable lattices in either representation are homothetic,
even after scalar extension, by~\cite[Lemma~14.7 and \S15.19]{Ka}.
A homothety identifies the discrete quotients and their local
conditions. The global classes for $g^c$ enter the ordinary
comparison with twist $2$ and the signed comparison (\S\ref{sec:signed}) with twist $1$.

Write $\mathbf H^1,\mathbf H^2$ and $\mathbf H^1_{\rm loc},\mathbf H^2_{\rm loc}$ for the global
and local Iwasawa cohomology of \S12.2, the latter at $p$.
Using the linear map $\gamma'\mapsto z^{(p)}_{\gamma'}$ of \cite[Theorem~12.5(1), (4)]{Ka}, define
\[
 Z_0=Z(g^c,\mathcal T_0)
    =\sum_{\gamma'\in\mathcal T_0}\Lambda\, z^{(p)}_{\gamma'}
    \ \subset\ \mathbf H^1(\mathcal T_0)\otimes_{\Z_p}\Q_p .
\]
If $\beta^\pm$ generate the complex conjugation eigenspaces
$\mathcal T_0^\pm$ and $\beta=\beta^++\beta^-$, then
$z^{(p)}_\beta$ generates $Z_0$. Indeed, before twisting,
Theorem 12.5(1) gives
$z^{(p)}_{\beta^\pm}=(1\mp[-1])z^{(p)}_\beta/2$.

\begin{lemma}\label{lem:kglobal}
For fixed $g$ of weight two, every sufficiently large $p$ and
every $v\mid p$,
\begin{equation}\label{eq:k-global}
 Z_0\subseteq\mathbf H^1(\mathcal T_0),\qquad
 \ell_P\mathbf H^2(\mathcal T_0)\le
 \ell_P\bigl(\mathbf H^1(\mathcal T_0)/Z_0\bigr)
 \quad\text{for every height-one }P\subset\Lambda,
\end{equation}
where $\ell_P$ denotes length after localization. No ordinarity
hypothesis is needed.
\end{lemma}

\begin{proof}
For CM this is~\cite[Proposition~15.21 and its proof]{Ka}, including the
primes over $p$.

Suppose $g$ has no CM. The last inequality printed in
Theorem 12.5(4) has rational coefficients. The integral argument of~\cite[\S13.14, p.~234]{Ka} uses~\cite[Theorem~13.4(3)]{Ka}. By (12.8.1) and
homothety take the lattice of Theorem 12.6 satisfying (12.5.2).
Theorem 12.5(4) gives the inclusion in \eqref{eq:k-global}.
The image contains $\mathrm{SL}_2(\Z_p)$, so the residual
representation is irreducible. Thus $\mathbf H^1(\mathcal T_0)$
is free of rank one by Theorem 12.4(3). Its quotient by $Z_0$
is torsion by Theorem 12.5(2), since $Z_0$ spans the rational
zeta submodule after inverting $p$.

Local Tate duality~\cite[immediately after (12.2.3), p.~220]{Ka}
identifies the dual of
$\mathbf H^2_{\rm loc}(\mathcal T_0)$ with
\[
 H^0\bigl(\Q_p(\mu_{p^\infty}),
    \operatorname{Hom}_{\OO}(\mathcal T_0,B_v/\OO)(1)\bigr).
\]
Here the trace pairing is perfect since $B_v/\Q_p$ is unramified.
This discrete module is cofinitely generated over $\OO$.
By the weight argument in \S13.13, positive
corank would rule out potentially good reduction. This is
impossible for $p\nmid N$ by Remark 12.7. The local group is
therefore finite and vanishes on localization at height one.
For $p\notin P$ the inequality follows from Theorem 12.5(3).

Let $p\in P$. In \cite[Theorem~12.6]{Ka} use the
first family with $A$ a power of $p$ and the second family
with $c\equiv d\equiv1\bmod N$, retaining all the stated
coprimality conditions. These classes still span a submodule
of finite index in $Z_0$. Indeed the first step of
\cite[\S13.12]{Ka} uses Theorem~13.6 and
Lemma~13.10(2) for the second family, and the argument
away from $p$ uses only powers $A$ of $p$ in the first
family \cite[(13.12.1)--(13.12.4) and the ensuing argument,
p.~232]{Ka}. Thus the classes generate $(Z_0)_P$.
Each comes from \cite[Example~13.3]{Ka}, with $r=k=2$ and $j=1$ in the
notation there. At the index $p^n$, $n\ge1$, which is denoted by $m$
there, the prime sets in
the class symbols are those of $pA$ and $pN$, respectively.
The exceptional sets for the two families are the
prime divisors of $cdpAN$ and $cdpN$, respectively.

Choose generators $z_1,\ldots,z_w$ of their span from these
classes. One, say $z_*$, has minimal valuation on the component
of $P$, so generates $(Z_0)_P$ over the discrete valuation ring
$\Lambda_P$. To obtain an Euler system with a nonzero class on
every component, take
\[
                        z_*+p\sum_{i=1}^w t^i z_i,\qquad t\in\Z .
\]
It still generates $(Z_0)_P$. Indeed each $z_i$ is a multiple of
$z_*$ in $(Z_0)_P$, and $p$ lies in the maximal ideal of
$\Lambda_P$, so the new class is a unit multiple of $z_*$ there.
On each component of $\Lambda$, the coordinate of the new class in
the free module $\mathbf H^1(\mathcal T_0)$ is a polynomial in $t$.
Its coefficients are not all zero, since at least one $z_i$ is
nonzero on that component. Such a polynomial has finitely many
roots, and there are finitely many components, so only finitely
many integers $t$ are forbidden.
Let $\Sigma$ be the union of the exceptional sets in Example 13.3.
By \S13.1, pp.~224--225, the common indices are the positive integers
whose set of prime divisors meets $\Sigma$ exactly in $\{p\}$. They include every $p^n$,
$n\ge1$. For divisibilities among these indices the Euler factors
in (13.1.1) depend only on $\mathcal T_0$, so the same linear
combination of the restricted systems is an Euler system.

This gives (i) of Theorem 13.4, p.~226. Conditions (ii)--(iv)
hold for Example 13.3 as stated there and persist on enlarging
the exceptional set. The unipotent matrix with upper right
entry one in (12.5.2) supplies (v) and the free rank-one
cokernel of part (3). The residual representation is irreducible
and $p$ is odd. In a basis of the free global $\mathbf H^1$, the
ideal $J$ of that theorem is generated by the coordinate of the
chosen class. Thus
\[
 \ell_P(\Lambda/J)
       =\ell_P\bigl(\mathbf H^1(\mathcal T_0)/Z_0\bigr).
\]
Theorem 13.4(3) bounds the length of the kernel of localization
on $\mathbf H^2$ by this number. Finiteness of the local term
gives \eqref{eq:k-global}.
\end{proof}

\subsection{The choice of periods}
Fix a nonzero $\nu$ in the de Rham line $S(g^c)$ and a vector
$\beta$ in the Betti realization $V_K(g^c)$ with both projections
$\beta^\pm$ nonzero. Here $S(g^c)$ is the one-dimensional $K$-space and
$\operatorname{per}_{g^c}$ is the period map of
\cite[\S6.3, pp.~161--162]{Ka}. Its realization as
$\operatorname{Fil}^1$ is given in \cite[\S9.4, p.~188]{Ka}.
Our $\nu,\beta$ are the $\omega,\gamma$ of
\cite[Theorem~16.2]{Ka} for $f=g$. Define $\Omega^{\rm K}_\delta$ by
$\operatorname{per}_{g^c}(\nu)^\delta=\Omega^{\rm K}_\delta\beta^\delta$.

\begin{lemma}\label{lem:ratio}
The ratios $\Omega_\delta/\Omega^{\rm K}_\delta$ are nonzero and
algebraic. In a fixed number field containing them they are units
at every place above every sufficiently large $p$.
\end{lemma}

\begin{proof}
Fix an auxiliary odd prime $\ell\nmid N$. For each sign $\delta$,
choose a primitive character $\eta$ of $\ell$-power conductor
$q>1$ and parity $\delta$ with $L(g,\eta^{-1},1)\ne0$. Indeed,
Rohrlich's theorem as stated in~\cite[Theorem~13.5(2)]{Ka} excludes only
finitely many characters supported on $\{\ell\}$. Apply~\cite[Theorem~12.5(1)]{Ka} to $g^c$ and $\beta$, with the prime
$\ell$ in the place of Kato's $p$, at a place of $K$ above $\ell$, and
with $k=2$, $r=1$. Thus the form on the $L$-value side is $(g^c)^*=g$,
the cohomological twist is $k-r=1$ and Kato's character
is $\eta^{-1}$.
In the basis $\nu$ the dual exponential has coordinate
$c'\in K\otimes_{\Q}\Q(\mu_q)$. With Kato's character $\eta^{-1}$
the sign is $\delta$ and the power of $2\pi i$ is zero. Thus
\[
 \Omega^{\rm K}_\delta\sum_{a\bmod q}^*\eta^{-1}(a)a(c')
  =L_{\{\ell\}}(g,\eta^{-1},1)=L(g,\eta^{-1},1).
\]
Here $a$ acts on the cyclotomic factor before complex embedding.
The sum belongs to $K(\mu_q,\eta)$, with the values of $\eta$
adjoined.
The local factor at $\ell$ is one by ramification. The period is
nonzero and division by it gives an algebraic value.
Equation~\eqref{eq:gauss} gives the same conclusion for
$\Omega_\delta$. Taking the quotient proves the lemma.
\end{proof}

\subsection{The ordinary comparison}
The ordinary and signed comparisons use the same calculation
at height one. Over a component $R=\OO[[\Gamma]]$ suppose
\[
  0\longrightarrow H\longrightarrow M\longrightarrow X
    \longrightarrow C\longrightarrow0
\]
is exact, with finitely generated modules, $C$ torsion and
$H$ torsion-free of rank one. Let $Z\subset H$ and let
$\mathcal L_M:M\to R$ have torsion kernel and
$\mathcal L_M(Z)=(f)\ne0$. Its restriction to $H$ is then
injective, since $H$ is torsion-free.
Then $X$ is torsion and at every height-one prime $P$,
\begin{equation}\label{eq:common-length}
 \ell_P X=\ord_P f-\ell_P(H/Z)+\ell_P C
       +\ell_P\ker\mathcal L_M-\ell_P\operatorname{coker}\mathcal L_M .
\end{equation}
Indeed, compute $\ell_P(M/Z)$ first by the submodules
$H/Z\subset M/Z$ and $M/H\subset X$, then by the map
$M/Z\to R/(f)$, whose kernel and cokernel are those of
$\mathcal L_M$.

\begin{prop}\label{prop:kato}
For all sufficiently large $p$, every ordinary $v\mid p$, every
stable lattice $\mathcal T$ and every $\chi$, the module
$e_\chi Y(\mathcal T)$ is torsion over $\OO[[\Gamma]]$.
Its characteristic element divides $L_v$ in this ring. This includes
forms with complex multiplication.
\end{prop}

\begin{proof}
The proof has three steps. In the first, the fixed classes $\nu$
and $\beta$ of Lemma~\ref{lem:ratio} are shown to generate, at
almost all places, the lattices that enter Kato's local map.
His $p$-adic $L$-function $\mathcal L$ formed with these classes
is then the image of the zeta element $z^{(p)}_\beta$ under a map
into $\Lambda$ with finite cokernel. In the second step the
length formula \eqref{eq:common-length} is applied to his
localization sequence, and Lemma~\ref{lem:kglobal} gives
$\ell_P X(\mathcal T)\le\ord_P\mathcal L$ at every height-one
prime $P$, where $X(\mathcal T)=Y(\mathcal T)(1)$. In the third
step $\mathcal L$ is compared with $L_v$ through their values at
finite characters. The two agree up to a unit by
Lemma~\ref{lem:ratio}.

\emph{The two integral generators.}
We use only the lattice construction in
\cite[\S\S14.20, 14.22, pp.~248--250]{Ka}, through the
basis assertion at the top of p.~250. Take a fixed multiple
$N'\ge3$ of $N$ and exclude $p\mid N'$ and $p\le2$.
For $g^c$ this gives a strongly divisible lattice $\mathscr D$
in $D_{\rm cris}(V_v(g^c))$ with $\mathcal T_0=T(\mathscr D)$.
The Hodge and Betti lattices there are obtained from fixed
integral structures. Excluding the finitely many places
arising from denominators and indices, $\nu$ generates
$\operatorname{Fil}^1\mathscr D$ and each $\beta^\pm$
generates $\mathcal T_0^\pm$. We apply the Betti comparison
to both signs. The central nonvanishing hypothesis in the
surrounding proof is used for the subsequent application of
Proposition~14.21. Compare also the proof of
\cite[Lemma~15.22]{Ka} in the CM case.

For the projected lattice of \S17.5, note that ordinarity passes
to $g^c$ by~\cite[Proposition~17.1 and the discussion following it, p.~272]{Ka}. Intersect $\mathscr D$ with the
crystalline line of the unramified subrepresentation to obtain
$\mathscr D'$, and put $\mathscr D''=\mathscr D/\mathscr D'$.
The intersection is saturated and Frobenius acts there by a unit.
If the image of $\nu$ in $\mathscr D''$ belonged to $p\mathscr D''$,
the reduction of $\nu$ in $\mathscr D/p\mathscr D$, nonzero since $\operatorname{Fil}^1\mathscr D$ is saturated, would lie on
the unit line, whereas $\varphi(\nu)\in p\mathscr D$. Thus
$\operatorname{Fil}^1\mathscr D\to\mathscr D''$ is an isomorphism.
Give $\mathscr D'$ the filtration induced from $\mathscr D$ and
$\mathscr D''$ the image filtration. On $\mathscr D'$ one has
$\operatorname{Fil}^0\mathscr D'=\mathscr D'$ and
$\operatorname{Fil}^1\mathscr D'=0$, and $\varphi$ acts by a unit,
so $\varphi(\mathscr D')=\mathscr D'$. On $\mathscr D''$ one has
$\operatorname{Fil}^1\mathscr D''=\mathscr D''$ and
$\operatorname{Fil}^2\mathscr D''=0$, and $\varphi/p$ acts by a
unit, since the determinant of $\varphi$ on $D_{\rm cris}(V_v(g^c))$ is $p\overline{\varepsilon(p)}$ by~\cite[(14.10.4), p.~241, and \S17.7, pp.~274--275]{Ka}. Hence $p^{-1}\varphi(\mathscr D'')=\mathscr D''$. Thus
$\mathscr D'$ and $\mathscr D''$ are strongly divisible lattices,
in the sense of~\cite[\S14.20, p.~248]{Ka}, in the corresponding subspace and
quotient of $D_{\rm cris}(V_v(g^c))$.
With $(i,j)=(0,2)$ in (14.17.1), exactness in~\cite[(14.17.2), p.~246]{Ka} shows that $T(\mathscr D')$ is the saturated
unramified sublattice and $T(\mathscr D'')$ is the ordinary
quotient $\mathcal T_0''$.

Let $d$ be the image of $\nu$ in the weight-zero module
$\mathscr D''(1)$, using the tensor compatibility of (14.17.2) with the weight $-1$ Tate line. Write
$\varphi(d)=ad$, $a\in\OO^\times$. The equation
$\varphi(b)a=b$ has a unit solution in
$W(\overline{\F}_p)\otimes_{\Z_p}\OO$, where
$W(\overline{\F}_p)=\widehat{\Z_p^{\rm ur}}$ is the completion of
the ring of integers of the maximal unramified extension of
$\Q_p$. Indeed $B_v$ is unramified.
Frobenius permutes the factors cyclically. After one cycle the
equation modulo $p$ has a nonzero solution over $\overline{\F}_p$,
and successive corrections solve $x^{p^f}-x=c$, $f=[B_v:\Q_p]$.

Take the rings $B_n$ of \S10.1, pp.~189--190, over $\Z_p$; they are
written $\mathbb B_n$ here, to keep them apart from the field $B$. Write
$\overline{\Z}_p$ for the integers of $\overline{\Q}_p$.
The kernel of $\mathbb B_n\to\overline{\F}_p$ is nil. Indeed
$x^j=j!\gamma_j(x)$ in the divided power kernel and the maximal
ideal of $\overline{\Z}_p/p^n$ is nil. For each finite subfield $\F_{p^h}\subset\overline{\F}_p$,
the residue map from $W(\F_{p^h})$ lifts uniquely to $\mathbb B_n$.
Indeed a primitive generator of the multiplicative group
lifts uniquely as a root of unity of order prime to $p$
across the nil ideal, and it satisfies its unramified
defining polynomial by coprimality of the other factors.
These lifts are compatible in $h,n$ and with Frobenius.
Since $p^n \mathbb B_n=0$, they give a map
$W(\overline{\F}_p)\to\mathbb B_\infty$. It is injective by
reduction to the residue field and $p$-torsion-freeness
of $\mathbb B_\infty$ \cite[\S14.17, p.~246]{Ka}.
In $B_{\rm dR}^+$ the lifted roots agree with the unique
prime-to-$p$ roots lifting their images in $\C_p$.

With $r=0$ in the definition of $T(D)$
in~\cite[\S14.17, pp.~246--247]{Ka}, $e=bd$ belongs to
$T(\mathscr D''(1))=\mathcal T_0''(1)$ by (14.17.2).
Its coefficient in $\mathbb B_1\otimes_{\Z_p}\OO$ is a unit, so $e$
generates this rank-one lattice. Since $h(e)=h(b)b^{-1}e$ for
$h\in\Gal(\overline{\Q}_p/\Q_p)$, the vector $b^{-1}e$ generates
\[
 H^0(\Q_p,\widehat{\Z_p^{\rm ur}}\otimes_{\Z_p}\mathcal T_0''(1))
\]
and maps to $d$ by (14.17.3). This proves goodness in the sense of~\cite[\S17.5, pp.~273--274]{Ka}.

\emph{Localization.}
Let $\mathcal L$ be Kato's $p$-adic $L$-function with the unit
root $\alpha$ and these data. In \S17.13, pp.~279--280,
put $X(\mathcal T)=Y(\mathcal T)(1)$ as in \S17.3. Take $T=\mathcal T_0$, $k=2$ and $r=1$ in
\cite[(17.13.1), p.~279]{Ka}. This sequence is exact for
odd $p$ by (14.9.3), p.~240, and (17.10.1), p.~277.
The latter identifies the direct limits for the relaxed
group of \S14.8 and the Selmer group of \S14.1. Its use in (17.13.1) gives the term
$X(\mathcal T_0^\vee(-1))=X(\mathcal T)$.
By \cite[Lemma~17.9]{Ka}, at $r=1$ the
inverse-limit finite condition is the image from the
unramified sublattice. Twisting once more gives the quotient
\[
 \mathbf H^1_{\rm loc}(\mathcal T_0(2))/
 \operatorname{im}\bigl(\mathbf H^1_{\rm loc}(\mathcal T_0'(2))\bigr)
\]
with $\mathcal T_0'$ the unramified sublattice. The basis dual
to $b^{-1}e$ is
\[
 b e^\vee\in H^0\bigl(\Q_p,\widehat{\Z_p^{\rm ur}}\otimes_{\Z_p}
                  (\mathcal T_0'')^\vee(-1)\bigr).
\]
In \cite[Theorem~16.4 and the paragraph before Theorem~16.6]{Ka} take $V=V_v(g^c)(2)$ and use this basis
as the crystalline vector, which is denoted by $\eta$ there. It pairs to one with
the image of $\nu$. By (14.10.1),
$(\mathcal T_0'')^\vee(-1)$ spans an unramified subline
of $V_v(g)$. By uniqueness in Proposition~17.1 and its
proof in \S17.7 this is the line on which crystalline
Frobenius acts by $\alpha$. Thus the basis satisfies both
normalizations of \cite[Theorem~16.6(1)]{Ka}.
With this basis and $f=g$, Proposition 17.11, p.~277, injects
the quotient into $\Lambda$ with finite cokernel.
By~\cite[Theorem~16.6(2)]{Ka}, the rational map sends the localization
of $z^{(p)}_\beta(2)$ to $\mathcal L$. Neither local result requires
a large global image. Since $z^{(p)}_\beta$ generates $Z_0$,
\eqref{eq:k-global} gives $\mathcal L\in\Lambda$ and identifies
the image of $Z_0(2)$ with $(\mathcal L)$. It is nonzero on each
component by Theorems 16.2(i) and 13.5(2), the latter applied
for each individual $p$ with fixed support $\{p\}$.
Hence localization from global $\mathbf H^1$ has rank one on
each component and zero kernel by Theorem 12.4. This gives
(17.13.2). The local $\mathbf H^2$ is finite by (17.13.4),
since $p\nmid N$.

Apply \eqref{eq:common-length} to (17.13.1) componentwise,
with $H=\mathbf H^1(\mathcal T_0(2))$, $Z=Z_0(2)$, $M$ the
local quotient and $f=\mathcal L$. For $\mathcal L_M$ take the
map of Proposition 17.11. It is injective with finite cokernel,
so the last two terms of \eqref{eq:common-length} vanish at every
height-one prime. The image $C$ of $X(\mathcal T)$ in
$\mathbf H^2(\mathcal T_0(2))$ agrees there with the latter
module by finiteness of local $\mathbf H^2$. Since twisting
permutes the height-one primes, \eqref{eq:k-global} gives
$\ell_P C\le\ell_P(H/Z)$, hence
$\ell_P X(\mathcal T)\le\ord_P\mathcal L$.
For CM, Proposition 15.21 supplies precisely the global bound
used here in place of the large-image hypothesis of
Theorem 17.4(3).

\emph{Untwisting.}
Since $X=Y(1)$, the $\chi$-component of $Y$ comes from the
$\omega\chi$-component of $X$. Its characteristic element divides
the branch $\eta\mapsto\mathcal L(\kappa_p\eta)$ by the automorphism
$[a]\mapsto\kappa_p(a)[a]$ of $\Lambda$. Take $\eta=\chi\xi$,
where $\xi$ is a nontrivial finite character of $\Gamma$ and
$\eta$ has conductor $q=p^n$. Use $\zeta_{p^n}=e(1/p^n)$ through the fixed embeddings.
In \cite[Theorem~16.2(i), p.~269]{Ka} take $f=g$, $r=1$
and Kato's character equal to $\eta^{-1}$. That formula gives the
value at the product of $\kappa^r$ and of the inverse of Kato's
character, so that the argument is $\kappa_p\eta$, the Gauss sum is $\tau(\eta^{-1})$
and the sign is $\delta=\chi(-1)$. That formula and
\eqref{eq:interpolate} give respectively
\[
 \mathcal L(\kappa_p\eta)
  =\alpha^{-n}\frac q{\tau(\eta^{-1})}
          \frac{L(g,\eta^{-1},1)}{\Omega^{\rm K}_\delta},
 \qquad
 L_v(\xi)=\alpha^{-n}\tau(\eta)
          \frac{L(g,\eta^{-1},1)}{\Omega_\delta}.
\]
The character is ramified at $p$. Since
$\tau(\eta)\tau(\eta^{-1})=\delta q$, the multiplier relating
the two values is $\delta\Omega_\delta/\Omega^{\rm K}_\delta$.
It is fixed at each parity and is a unit for large $p$ by
Lemma~\ref{lem:ratio}. Extend the coefficient ring to contain
it if necessary. Weierstrass preparation identifies the bounded
series up to this multiplier, including the constant terms.
If the coefficient ring was extended from $\OO$ to a larger ring
$\OO'$, the divisibility obtained in $\OO'[[\Gamma]]$ already holds
in $\OO[[\Gamma]]$. Indeed $\OO'[[\Gamma]]$ is faithfully flat over
$\OO[[\Gamma]]$, so an element of the smaller ring that divides
another one in the larger ring divides it in the smaller.
\end{proof}

\section{Selmer groups over abelian fields}\label{sec:abelian}

In this section the divisibility of Proposition~\ref{prop:kato} is
transferred, component by component, to the Selmer groups of an
elliptic curve over the cyclotomic $\Z_p$-extension of an abelian field
\eqref{eq:ordsel}. At supersingular primes the analogous divisibility
is proved for the two signed Selmer groups
(Proposition~\ref{pr:signed}). It is then shown that a unit in one of
the two signed series gives cyclic presentations of both signed duals
(Proposition~\ref{pr:both} and Corollary~\ref{cor:pairs}).
Corollary~\ref{cor:arith} is proved at the end of the section.

Let $E/\Q$ be an elliptic curve and $F/\Q$ a fixed finite abelian
extension, with group $G$. Set
\[
 V_m=F(\mu_{p^{m+1}})\quad(m\ge-1),\qquad
 V_\infty=\bigcup_m V_m,\qquad F^{\rm cyc}=V_\infty^\Delta .
\]
Throughout this section $p$ is sufficiently large in terms of
$E$ and $F$. Thus $E$ has good reduction at $p$, $F$ is
unramified at $p$, $p\nmid |G|$ and
$\Gal(V_\infty/\Q)=G\times\Delta\times\Gamma$. Take for $\OO$
the integers in a finite unramified extension of $\Q_p$ splitting
$G$ and containing the coefficients of the finitely many twists
below. Enlarge it for local comparisons as needed. Put
$R=\OO[[\Gamma]]$. For $\theta\in\widehat G$ put
\[
 e_\theta=|G|^{-1}\sum_{h\in G}\theta(h)^{-1}[h]
\]
and similarly for $\chi$ on $\Delta$. Evaluation at $\theta$
selects $e_\theta$, and duality exchanges $e_\theta$ and
$e_{\theta^{-1}}$. Write $X^{\rm ord}, X^\pm$ for the Selmer
duals over $V_\infty$ with coefficients extended to $\OO$.
The variable is $\mathsf X=1+T=[\gamma]$.

For this $\theta$ let $g$ be the primitive newform with good
eigenvalues $a_\ell(E)\theta(\ell)^{-1}$, that is, at the primes
$\ell$ which divide neither the conductor of $E$ nor that of
$\theta$; here $\theta(\ell)$ denotes the value on arithmetic
Frobenius. We use the newform $f_E\otimes\theta^{-1}$ characterized
by its eigenvalues away from finitely many primes, where
$f_E$ is the newform of $E$. When $E$ and $\theta$ have a common conductor prime,
twisting the Fourier coefficients term by term need not
give the primitive newform
\cite[\S2.3, pp.~4--5, before Lemma~2.6]{LW}.
Thus $a_p(g)=a_p(E)\theta(p)^{-1}$ and
$\varepsilon(p)=\theta(p)^{-2}$. By~\cite[(14.10.3)]{Ka} the
Euler polynomial for $g$ uses inverse arithmetic Frobenius.
Consequently
\begin{equation}\label{eq:rep}
 \mathcal T(1)\simeq T_pE\otimes\theta,\qquad
 \mathcal T_0(1)\simeq T_pE\otimes\theta^{-1}
\end{equation}
over $\OO$. Indeed $T_pE(-1)=(T_pE)^\vee$ by the Weil pairing.
Let $\ell\ne p$ be a prime at which $E$ has good reduction and
$\theta$ is unramified. On $T_pE(-1)$ the inverse of the arithmetic
Frobenius at $\ell$ has the characteristic polynomial
$1-a_\ell(E)t+\ell t^2$, which is the Euler polynomial of $E$ at
$\ell$, and on the line of $\theta$ it acts by $\theta(\ell)^{-1}$.
Its polynomial on $T_pE(-1)\otimes\theta$ is therefore
$1-a_\ell(g)t+\varepsilon(\ell)\ell t^2$, the Euler polynomial of
$g$. The
good polynomials identify the rational representations by
Chebotarev and semisimplicity. By Lemma 14.7 and \S15.19 of
\cite{Ka}, a scalar makes the first isomorphism integral, also
in the CM case. Use the lattices of~\cite[\S14.22]{Ka} for
$\mathcal T_0$ and its prescribed dual twist for $\mathcal T$.
Take the second isomorphism dual to the first under the Weil
pairing. Fix these integral maps for the zeta class and the
de Rham comparison alike.

Put $\Q^{(m)}=\Q(\mu_{p^{m+1}})$. Restriction from $\Q^{(m)}$ to $V_m$
identifies cohomology for $\mathcal T(1)$ with invariants after
tensoring by $\theta$, since $|G|$ is a unit. Removing the
$\theta$-basis gives the $\theta^{-1}$-part on the discrete
side. The finite conditions of~\cite[\S14.1]{Ka} descend even
at ramified primes of $F$. Indeed restriction and corestriction
preserve the rational kernels defined by inertia away from $p$
and by $B_{\rm cris}$ at $p$, by the double coset formula and
naturality. They preserve the images on the discrete quotients,
and corestriction after restriction is multiplication by a unit.
For $T_pE$ these are the Kummer conditions
\cite[p.~235]{Ka}. Taking direct limits and duals gives, at an
ordinary prime,
\begin{equation}\label{eq:ordsel}
 \operatorname{char}_R(e_\theta e_\chi X^{\rm ord}) \mid L_v(g,\chi)
\end{equation}
by Proposition~\ref{prop:kato}. Here $\operatorname{char}$ denotes
a generator, $L_v(g,\chi)$ displays the form and branch
of \S\ref{sec:sym}, and $v$ is the place of the coefficient field
of $g$ given by its embedding in the fraction field of $\OO$. The character $\theta$ indexes the dual, so
$g$ is the primitive twist by $\theta^{-1}$. The divisibility
includes anomalous primes.

\subsection{The signed local condition}\label{sec:signed}

For $E/\Q$ with good supersingular reduction and $a_p(E)=0$,
Kobayashi defined the signed Selmer groups over the cyclotomic
$\Z_p$-extension of $\Q$ and proved torsion of their duals
\cite[Definition~1.1 and Theorem~1.2]{Kob}.
He proved the equivalence of the two signed main conjectures
with Kato's main conjecture
\cite[\S5 and Theorem~7.4]{Kob}.
For CM curves over $\Q$ at odd primes of good supersingular
reduction, Pollack and Rubin proved the signed equalities
\cite[theorem on p.~448 and Theorem~7.3]{PR}.
Proposition~\ref{pr:signed} below gives one divisibility, on each
component over the abelian field $F$, for an arbitrary elliptic
curve over $\Q$ with $a_p(E)=0$. It is stated with the series of
the primitive twist.

Suppose $a_p(E)=0$ and put $V_{m,p}=V_m\otimes\Q_p$.
In Kataoka's primitive signed Selmer groups
\cite[Definition 2.2]{Kat}, the condition at $p$ is the
Kummer image of $E^\pm(V_{m,p})\otimes\Q_p/\Z_p$, where $x\in E(V_{m,p})$
belongs to $E^\pm(V_{m,p})$ if
\[
  \operatorname{Tr}_{V_{m,p}/V_{j+1,p}}x\in E(V_{j,p})
         \quad(-1\le j<m,\ (-1)^j=\pm1).
\]
At the places not above $p$ the condition is the Kummer image,
as for the classical Selmer group. The signed Selmer groups over
$V_\infty$ are the direct limits over $m$, under restriction, of
those over $V_m$, and $X^\pm$ are their Pontryagin duals, with
the contragredient action of the Galois group. The index $m$ is one less
than the conductor exponent. We use Kobayashi's signs, as does Kataoka. Kobayashi's
labels for the analytic functions reverse Pollack's
\cite[after Theorem~3.2 and (3.4)--(3.5), p.~7]{Kob},
\cite[after (2.7), p.~11]{Kat}. The last column uses the analytic
convention of~\cite[(2.13)]{GZ} over $\Q$ for $\chi=1$.
\[
 \begin{array}{ccccc}
 m&i&\text{series in \eqref{eq:sign}}&
 \text{map in~\cite{Kat}}&s_m\text{ in~\cite{GZ}}\\ \midrule
 \text{even}&0& L_{v,0}&\operatorname{Col}^+&-\\
 \text{odd}&1& L_{v,1}&\operatorname{Col}^-&+
 \end{array}
\]

The signed tensor products inject into the full Kummer groups.
Indeed $E(V_{\infty,p})[p]=0$ for $V_{\infty,p}=\bigcup_m V_{m,p}$ by
\cite[Proposition 3.6]{Kat}. If the trace of $px$ lies
one level lower, then differences of conjugates of the trace of
$x$ are killed by $p$, hence zero. Thus the trace conditions
cut out $p$-saturated subgroups. The same argument applies to
each level in the union. Compare~\cite[after (2.3) and
Proposition 3.10]{Kat}. The signed Selmer groups over $F^{\rm cyc}=V_\infty^\Delta$ are the
$\Delta$-invariants of those over $V_\infty$; since $|\Delta|$ is
prime to $p$, their duals are the trivial $\Delta$-components of
$X^\pm$.

\begin{prop}\label{pr:signed}
The signed duals are torsion on every component. In $R$,
\[
 \operatorname{char}_R(e_\theta e_\chi X^+) \mid L_{v,0}(g,\chi),
 \qquad
 T^{\ind_{\chi\ne1}}\operatorname{char}_R(e_\theta e_\chi X^-)
           \mid L_{v,1}(g,\chi).
\]
\end{prop}

The plus Coleman map can have a kernel and a cokernel of equal
length at height one. The cokernel of the minus map gives the
extra $T$ for $\chi\ne1$.

\begin{proof}
Theorem 1.5 of~\cite{Kat} assumes in particular surjectivity on
$T_pE$ and good reduction at every prime ramifying in $F$.
Neither hypothesis is needed here. Only the local maps
of~\cite{Kat} are used, and the global input is the inequality
of Lemma~\ref{lem:kglobal} for the primitive form $g^c$, which
allows complex multiplication and shared conductor primes.

\emph{The global sequence.}
The lattice $\mathcal T(1)$ is the dual of $\mathcal T_0(1)$ twisted by one.
Take the $\chi$-components
\[
 H=e_\chi\mathbf H^1(\mathcal T_0(1)),\qquad
 B_2=e_\chi\mathbf H^2(\mathcal T_0(1)),\qquad
 Z=e_\chi Z_0(1).
\]
By Theorem 12.4 of~\cite{Ka} and Lemma~\ref{lem:kglobal},
after twisting and flat scalar extension, $Z\subset H$, $H$ is
torsion-free of rank one, $B_2$ is torsion and
\begin{equation}\label{eq:skglobal}
                  \ell_P B_2\le\ell_P(H/Z)
\end{equation}
at every height-one prime of $R$. Take the fixed $\nu,\beta$
in Proposition~\ref{prop:kato} from~\cite[\S14.22]{Ka}, which
does not require ordinarity. The image $z$ in $H$ of
$z^{(p)}_\beta(1)$ generates $Z$ since $\beta^\pm$ generate
$\mathcal T_0^\pm$.

Put $X_0=e_\theta e_\chi X^+$, $X_1=e_\theta e_\chi X^-$.
Write $M_i$ for the same component of the dual of the signed
Kummer group at $p$ over $V_\infty$, with $i=0$ for plus and
$i=1$ for minus. The sequence
\begin{equation}\label{eq:pt}
                   H\longrightarrow M_i\longrightarrow X_i
                          \longrightarrow B_2
\end{equation}
is exact in the middle. To see this, put
$W'=\mathcal T(1)\otimes_{\Z_p}\Q_p/\Z_p$. By \eqref{eq:rep} restriction and
removal of the basis of the $\theta$-line identify
\[
 H^1(\Q^{(m)}\otimes\Q_p,W')
  \simeq e_{\theta^{-1}}H^1(V_{m,p},E[p^\infty]\otimes_{\Z_p}\OO).
\]
Let $J_{i,m}$ be the inverse image of the projected signed
Kummer subgroup. The trace conditions commute with $G$.
A signed point remains of the same sign at the next level.
The old traces are multiplied by $p$, and the new condition,
if present, follows from membership at the old level. Thus
restriction preserves the $J_{i,m}$.

Use the direct image from the generic point as in
\cite[\S8.2, pp.~180--181]{Ka}. Put
\[
 S_{i,m}=\ker\left(
  H^1_{\mathrm{\acute et}}(\OO_{\Q^{(m)}}[1/p],W')
   \longrightarrow H^1(\Q^{(m)}\otimes\Q_p,W')/J_{i,m}\right).
\]
At each finite level the $\theta^{-1}$-part of the primitive
signed group over $V_m$ maps into $S_{i,m}$. Indeed at any
finite extension $L/\Q_\ell$, $\ell\ne p$, the Kummer image
is zero since $E(L)\otimes\Q_p/\Z_p=0$. A class for $W'$ that
restricts to zero is zero by corestriction, even if $\theta$
ramifies. This gives the inclusion by the degree-one
localization sequence.

Conversely, a class of $S_{i,m}$ restricts to a class unramified
away from $p$. At good places outside $p$ it is locally zero,
as Frobenius minus one is onto $E[p^\infty]$ by finiteness of
the group over the residue field. At the finitely many remaining
places the residue degree in the tower is unbounded, since
$\ell\ne p$ has infinite order in $\Z_p^\times$. The residue
Galois group at infinite level has no pro-$p$ factor, so its
first cohomology on the $p$-primary inertia invariants is zero.
Each unramified localization thus dies at a finite level.
Galois symmetry gives one level for all prolongations.
Consequently
\[
                  e_\chi(\varinjlim_m S_{i,m})^\vee=X_i .
\]
For discrete modules $\vee$ denotes the $\OO$-dual into
$\operatorname{Frac}(\OO)/\OO$, identified with the extended
Pontryagin dual by the perfect trace pairing.

In~\cite[(14.9.1), p.~239]{Ka} for $\mathcal T_0(1)$, quotient the local term
by the annihilator of $J_{i,m}$ under Tate duality and the next
term by its image. This gives
\[
 H^1_{\mathrm{\acute et}}(\OO_{\Q^{(m)}}[1/p],\mathcal T_0(1))
 \longrightarrow J_{i,m}^\vee \longrightarrow S_{i,m}^\vee
 \longrightarrow H^2_{\mathrm{\acute et}}(\OO_{\Q^{(m)}}[1/p],\mathcal T_0(1)).
\]
Indeed the discrete localization modulo $J_{i,m}$ has kernel
$S_{i,m}$. Take inverse limits by corestriction on the outside
and dual restriction in the middle. Compactness gives exactness.
By~\cite[\S12.2, p.~220]{Ka} the outside terms project to
$H$ and $B_2$ with $n=m+1$. This gives \eqref{eq:pt}, since
$e_\chi\varprojlim J_{i,m}^\vee=M_i$.

\emph{The local maps.}
Let $\operatorname{Col}_i:M_i\to R$ be the projections of the maps
$\operatorname{Col}^\pm$ in~\cite[Definitions 4.22 and 4.24]{Kat}.
The local hypotheses hold since $F$ is abelian, unramified at
$p$ and $a_p(E)=0$. In~\cite[Theorem 4.26]{Kat},
$\mathcal R_{-1}$ is the group ring of $G$ with trivial
$\Gamma,\Delta$ actions, and $\mathcal R_0^{\rm nt}$ consists
of the nontrivial $\Delta$-parts of the group ring of
$G\times\Delta$. Applying $e_\theta e_\chi$ gives
\begin{equation}\label{eq:coleman}
 0\to M_0\to R\oplus W\to W\to0,\qquad
 0\to M_1\xrightarrow{\operatorname{Col}_1}R\to W_1\to0 .
\end{equation}
For $\chi=1$ take $W=R/(T)$, $W_1=0$. Otherwise $W=0$,
$W_1=R/(T)$. The map $\operatorname{Col}_0$ is projection onto $R$ after the
first injection. When $W\ne0$, the next arrow sends $(r,w)$
to $-r(0)+a w$, where $a=\theta(p)+\theta(p)^{-1}$. Thus
$\ker\operatorname{Col}_0=W[a]$ and $\operatorname{coker}\operatorname{Col}_0=W/aW$ have equal
length at every height-one prime. For $\chi=1$ and
$\theta(p)^2=-1$ both are $R/(T)$ and $M_0=TR\oplus R/(T)$.
For $\theta(p)^2\ne-1$, $a$ is a unit for large $p$ since
$\theta(p)$ belongs to a fixed finite set.

Fix $m=2k+i\ge1$, put $q=p^{m+1}$ and take $\eta=\chi\xi$ of
conductor $q$, with $\xi$ on $\Gamma$. Let $J=\Gal(V_m/\Q)$.
For the local point $d_m$ of~\cite[Theorem 3.1]{Kat},
Definitions 4.20--4.24 and (4.16) there give
\begin{equation}\label{eq:coleval}
 \operatorname{Col}_i(f)(\xi)P_m(\xi^{-1})
  =(-1)^{k+1}\sum_{\sigma\in J}
              (\theta\eta)(\sigma) f(\sigma d_m).
\end{equation}
Here $f\in M_i$ acts through its finite-level functional and
$P_m(\xi^{-1})$ means evaluation at $\mathsf X=\xi(\gamma)^{-1}$.
Indeed $d_m^+=(-1)^{k+1}d_m$ for $m=2k$ and
$d_m^-=(-1)^{k+1}d_m$ for $m=2k+1$. The factor
$(\widetilde\omega_m^\mp)^\iota$ in (4.16) is the product over
the opposite parity with group elements inverted
\cite[after (2.7), p.~11]{Kat}.

\emph{Integral normalization at $p$.}
Let $c_m$ be the coordinate on $\nu$ of the dual exponential
of the zeta class over $\Q^{(m)}$, before projection to $\chi$.
Evaluation at $\eta$ selects this projection. Theorem 12.5(1)
of~\cite{Ka} for $g^c$, with $r=1$ and character $\eta^{-1}$,
gives for $\delta=\chi(-1)$
\begin{equation}\label{eq:exp}
 \sum_{a\in\Gal(\Q^{(m)}/\Q)}\eta^{-1}(a)a(c_m)
        = L(g,\eta^{-1},1)/\Omega^{\rm K}_\delta .
\end{equation}
Here $L_{\{p\}}=L$ by ramification at $p$.
We use the rational adjunction of the dual exponential
and the formal logarithm in the local Tate pairing,
as in \cite[Definition~6.3 and (6.4)]{Kat}.
For the cyclotomic case see also
\cite[(8.29) and Proposition~8.25]{Kob}. Integrality is needed for the differential.
After restriction to $V_{m,p}$ and removal of the twist in \eqref{eq:rep},
the coordinate in a minimal differential of $E$ is $b c_m$, where
\[
 b\in(\OO_F\otimes_{\Z}\OO)^\times,\qquad h(b)=\theta(h)b\quad(h\in G).
\]
To check the unit, apply the construction of~\cite[\S14.22]{Ka}
also to the untwisted form $f$ of $E$. Fix a modular
parametrization $X_0(N_E)\to E$ over $\Q$ at the conductor
$N_E$ of $E$. Compose with the map from $X_1(N_E)$. Pullback
and the quotient of~\cite[\S6.3, pp.~161--162]{Ka} give
\[
             H^1(E(\C),\Q)\longrightarrow V_\Q(f).
\]
On the Hodge line a fixed N\'eron differential $\omega_E$ maps
to the class of a nonzero rational multiple of $2\pi i f(z)\,dz$
\cite[\S5.2.1, p.~541]{Pol}. Thus the map is an isomorphism
on this line and its conjugate, hence on Betti cohomology.
By the Betti--\'etale comparison in~\cite[\S8.3]{Ka} its
$p$-adic realization is the map
\[
 H^1_{\mathrm{\acute et}}(E_{\overline{\Q}},\Q_p)
        =(V_pE)^\vee\simeq V_pE(-1)\longrightarrow V_v(f)
\]
induced by the same pullback and quotient. By functoriality
of~\cite[\S\S9.2--9.4 and (11.3.3)--(11.3.7)]{Ka}, the map
on $\operatorname{Fil}^1$ is the stated pullback of differentials
also in the comparison used for the dual exponential.

Take as Betti generators for $f$ the images of integral generators
of the two sign lattices for $E$, and as de Rham generator the
image of $\omega_E$. For almost all $p$, \cite[\S14.22, pp.~249--250]{Ka}
therefore gives a filtered lattice $\mathscr D_E$ realizing
$T_pE(-1)$ under this very map, with
$\operatorname{Fil}^1\mathscr D_E=\Z_p\omega_E$ in these coordinates.
Here the two sign lattices are the eigenlattices
$H^1(E(\C),\Z)^\pm$ of complex conjugation. Their sum has index at
most two in $H^1(E(\C),\Z)$, so that for odd $p$ their generators
form a basis of $H^1(E(\C),\Z)\otimes\Z_p$.

Extend scalars to $\OO$ and tensor $\mathscr D_E$ with the
weight-zero lattice of the unramified character $\theta^{-1}$,
using unramified descent as in Proposition~\ref{prop:kato}.
By~\cite[(14.17.2)]{Ka}, the second isomorphism of \eqref{eq:rep},
untwisted by one, and its inverse lift to inverse maps of
filtered lattices. Their rationalizations give the corresponding
de Rham maps by (14.17.3). Thus $\nu$ maps to a generator of
the twisted Hodge line. Over $V_{-1,p}$ write it as
$b\omega_E\otimes e$ for a basis $e$ of the $\theta^{-1}$-line.
Then $b$ is a unit in every factor and invariance gives
$h(b)=\theta(h)b$.

\emph{The trace pairing.}
Put $\varrho=\theta\eta$, a character of $J$, and let
$\log_{\widehat E}$ be the logarithm of the formal group of $E$ over
$\Z_p$ whose differential is $\omega_E$. The order of the two arguments in the Tate pairing affects only a
sign, which does not depend on $m$ or on the characters. After restriction to $k_m$ the characters $\theta$ and
$\theta^{-1}$ are trivial. With the basis $e$ of the line of
$\theta^{-1}$ and the dual basis of the line of $\theta$, the
isomorphisms \eqref{eq:rep} identify both lattices with $T_pE$, and
the Tate pairing with the one given by the Weil pairing.
Both entries were restricted, so restriction and corestriction
give the factor $|G|^{-1}$ in the sum of local pairings.
Thus for $x=\log_{\widehat E}d_m$, $y=b c_m$, up to this sign,
\[
 (\operatorname{loc}z)(\sigma d_m)
    =|G|^{-1}\Tr_{V_{m,p}/\Q_p}(\sigma(x)y)
\]
inside the $\varrho$-sum of \eqref{eq:coleval}. With extended
coefficients, as in~\cite[(6.4), p.~42]{Kat},
\[
 \sum_{\sigma\in J}\varrho(\sigma)\Tr_{V_{m,p}/\Q_p}(\sigma(x)y)
  =\left(\sum_{a\in J}\varrho(a)a(x)\right)
   \left(\sum_{h\in J}\varrho(h)^{-1}h(y)\right).
\]
Indeed expand the trace as $\sum_{h\in J}h$ and put $a=h\sigma$.
Let $S$ be the primes ramified in $F$ and $N_S$ the least multiple
of the conductor of $\theta$ with prime support $S$. Use the
Gauss sum $\tau_S$ of~\cite[Definition 2.5]{Kat}, over the units
modulo $N_S$ for $\theta$ and modulo $N_Sq$ for $\theta\eta$.
In one fixed embedding the first factor is $\tau_S(\theta\eta)$
by~\cite[Theorem 3.1(3)]{Kat}. The second equals $|G|b$ times the
left side of \eqref{eq:exp}, since $h(b)=\theta(h)b$ for $h\in G$.
This cancels $|G|^{-1}$ in the pairing. Thus up to the fixed sign,
\[
 \operatorname{Col}_i(\operatorname{loc}z)(\xi)P_m(\xi^{-1})
   =(-1)^{k+1}b\,\tau_S(\theta\eta)
       \frac{L(g,\eta^{-1},1)}{\Omega^{\rm K}_\delta}.
\]
With compatible roots of unity the Chinese remainder theorem gives
\[
 \tau_S(\theta\eta)=\theta(p)^{m+1}\eta(N_S)\tau_S(\theta)\tau(\eta).
\]
By the primitive Gauss identity and~\cite[(2.5)]{Kat},
$\tau_S(\theta)$ is a $p$-unit. Only the Gauss sum uses the
enlarged support. The $L$-value in \eqref{eq:exp} is for the
primitive form, so no additional Euler factors at $S$ occur.

Since $\varepsilon(p)=\theta(p)^{-2}$ and $m=2k+i$,
\[
 (-1)^{k+1}(-\varepsilon(p))^k\theta(p)^{m+1}=-\theta(p)^{i+1}.
\]
By the reciprocal polynomial calculation in \S\ref{sec:sym},
$P_m(\xi^{-1})=\xi(\gamma)^{-Q^{(i)}}P_m(\xi)$, where
$Q^{(i)}=-p^i/(p+1)$.
As $\xi(\gamma)$ has order $p^m$, cancellation of $P_m(\xi)\ne0$
and \eqref{eq:interpolate} give, at every such $\xi$,
\begin{equation}\label{eq:bothcol}
 \operatorname{Col}_i(\operatorname{loc}z)=u_i [\langle N_S\rangle]\mathsf X^{Q^{(i)}} L_{v,i},
 \qquad u_i\in\OO^\times .
\end{equation}
Here $\langle N_S\rangle$ denotes projection to $\Gamma$ and,
up to the fixed sign,
\[
 u_i=-b\,\tau_S(\theta)\theta(p)^{i+1}\chi(N_S)
                      \Omega_\delta/\Omega^{\rm K}_\delta .
\]
Evaluate $b$ and $\tau_S(\theta)$ in the same embedding. For
large $p$ they and the fixed period ratio are unramified units
by the construction and Lemma~\ref{lem:ratio}. After enlarging
$\OO$, both sides of \eqref{eq:bothcol} are bounded series.
Agreement at infinitely many characters of the prescribed parity
gives the identity by Weierstrass preparation. The series are nonzero
by~\cite[Theorem 13.5(2)]{Ka} for the fixed support $\{p\}$.
The divisibility descends to $R$ as at the end of the proof of
Proposition~\ref{prop:kato}.

\emph{Lengths.}
Since $\operatorname{Col}_i(\operatorname{loc}z)\ne0$ and $H$ is torsion-free
of rank one, the composite $H\to M_i\to R$ is injective.
The map dual to $M_i\to X_i$ is localization into the signed subgroup at
$p$. Its kernel consists of the classes locally zero everywhere,
independently of the sign. Thus
\begin{equation}\label{eq:fine}
         0\longrightarrow H\longrightarrow M_i
              \longrightarrow X_i\longrightarrow C\longrightarrow0,
         \qquad C\hookrightarrow B_2,
\end{equation}
where $C$ denotes the $\theta\chi$-part of the fine dual.
Put $A_0=L_{v,0}$ and $A_1=T^{-\ind_{\chi\ne1}}L_{v,1}$.
These are in $R$ by \eqref{eq:coleman} and the interpolation just
proved. Apply \eqref{eq:common-length} to \eqref{eq:fine}
with $\mathcal L_M=\operatorname{Col}_i$ and $f=L_{v,i}$ by \eqref{eq:bothcol}.
Thus $X_i$ is torsion. By \eqref{eq:coleman} the local lengths
cancel for $i=0$; for $i=1$ the cokernel subtracts precisely
$\ind_{\chi\ne1}\ord_P T$. Hence
\begin{equation}\label{eq:defect}
 \ord_P A_i-\ell_P X_i
       =\ell_P(H/Z)-\ell_P C\ge0
\end{equation}
by \eqref{eq:skglobal}. This proves the proposition.
\end{proof}

\subsection{When a signed series is a unit}
By \eqref{eq:defect} equality of characteristic ideals for
one sign gives equality for the other. Over $\Q$, Kurihara and
Pollack \cite[\S3.2]{KP} study the relation between the greatest
common divisor of the signed series and the fine Selmer group.
Lei and
Sujatha~\cite[Theorem 1.2 and \S3]{LS} compare common irreducible
factors away from $T$ under their hypothesis (Ka).

Recall that $A_0=L_{v,0}$ and $A_1=T^{-\ind_{\chi\ne1}}L_{v,1}$.
\begin{prop}\label{pr:both}
On every component the ideals $(A_i)$ are the products of
$\operatorname{char}_R X_i$ and a common integral ideal dividing
$\gcd(A_0,A_1)$. If $\chi=1$ and $\theta(p)^2=-1$, it even
divides $\gcd(A_0/T,A_1)$. If $\chi\ne1$ and either $A_i$ is a
unit, then
\[
             C=0,\qquad X_0\simeq R/(A_0),\qquad X_1\simeq R/(A_1).
\]
\end{prop}

\begin{proof}
The first claim follows from \eqref{eq:defect} and factoriality.
In the exceptional case the kernel $R/(T)$ of $\operatorname{Col}_0$ maps
injectively to $X_0$, since the composite on $H$ is injective.
This accounts for one factor $T$ in $\operatorname{char}_R X_0$.

By Kitajima and Otsuki~\cite[Main Theorem 1.3 and
Theorem 4.8]{KO} neither signed dual over $V_\infty$ has a
nonzero finite submodule.
In their notation $F'=\Q$, $F_0=F(\mu_p)$ and
$F_\infty=V_\infty$. The field $F$ is unramified at $p$,
$a_p(E)=0$ and the local definitions in~\cite[Definition 2.1]{KO}
include the index $-1$ for the minus sign. Both full torsion
hypotheses follow from Proposition~\ref{pr:signed} over a splitting
ring by summing the components and descending. Absence of finite
submodules persists under finite free scalar extension and passage
to direct summands.

If $A_j$ is a unit, $X_j$ is finite by the structure theorem,
hence zero. By \eqref{eq:fine}, $C=0$ and $H\simeq M_j$.
For $\chi\ne1$ both $M_i$ are free of rank one, with coordinates
$\operatorname{Col}_0$ and $\operatorname{Col}_1/T$ by \eqref{eq:coleman}. In these coordinates
$z$ maps to a unit times $A_i$ in each case. Thus it generates
$H$, and the other presentation follows from \eqref{eq:fine}.
\end{proof}

\begin{cor}\label{cor:pairs}
Let $\mathcal Q$ be a rational orbit of characters of $G$. For
all sufficiently large supersingular $p$, at least the proportion
\[
      \frac12-O_{E,F}\left(\frac{\log\log p}{\log p}\right)
\]
of pairs $(\theta,\chi)\in\mathcal Q\times
(\widehat\Delta\setminus\{1\})$ satisfy the conclusion of
Proposition~\ref{pr:both}: both signed duals are cyclic,
$X_i\simeq R/(A_i)$, and the component $C$ of the fine Selmer
dual is zero.
\end{cor}

\begin{proof}
Fix $\theta\in\mathcal Q$, of order $d$, and let $g$ be the
primitive form attached to $E\otimes\theta^{-1}$. On this
component $A_0(0)=S_1(1)$ by \eqref{eq:sign}. Write $S(g,\chi)$
for this algebraic integer to display the dependence on both
characters.

\emph{Nonvanishing at large order.}
It suffices to treat $s=\ord\chi\ge p^{99/100}$, the characters
of smaller order being too few to affect the proportion. For
such $\chi$ the value $S(g,\chi)$ is nonzero. Indeed, suppose
$S(g,\chi)=0$. Then
\eqref{eq:gauss} gives $L(g,\psi,1)=0$ for every $\psi=\chi^{-a}$
with $a$ a unit modulo $s$ and $a\equiv1\bmod c_0$, where
$c_0=(s,C_0)$ as in \eqref{eq:mass}. Indeed these powers arise
under automorphisms fixing $K$. Write $W(x)$ for the mean of
$\psi(x)$ over these exponents. By \eqref{eq:mass},
$\sum_{x\bmod p}|W(x)|\le p^{1/100+o(1)}$.

Multiply \eqref{eq:fr} for $q=p$, $y=p^{-3/2}$ by
$\bar\psi(x)/\tau(\bar\psi)$ and sum over the units $x$. With
$b_j=a_j/j$ this gives
\begin{align*}
 L(g,\psi,1)
  ={}&\sum_{j\ge1} b_j\psi(j)e^{-2\pi j/p^{3/2}}\\
     &-w_g\varepsilon(p)\psi(N)\frac{\tau(\psi)^2}{p}
           \sum_{j\ge1}\bar b_j\bar\psi(j)e^{-2\pi j/(N\sqrt p)} .
\end{align*}
In the second sum the change to $x^\#$ contributes $\psi(-N)$,
and $\tau(\psi)\tau(\bar\psi)=\psi(-1)p$.

Let $\tilde b$ be the Dirichlet inverse of the sequence $b=(b_j)$. Both sequences
are bounded in modulus by $d(j)/\sqrt j$, by the Euler factors,
where $d(j)$ counts divisors. Multiply by
$\sum_{h\le M}\tilde b_h\psi(h)$ with $M=p^{1/20}$ and average.
In the first sum the terms with $hj\le M$ give
$1+O(p^{-3/2+o(1)}M^{3/2})$ by inversion after replacing
the exponential by one. For $l=hj>M$ the contribution at $l$
is at most
\[
 p^{o(1)}|W(l)|l^{-1/2}\exp(-\pi l/(Mp^{3/2})).
\]
Here the divisor bound suffices up to $p^3$, with the excess
absorbed by the exponential thereafter. For $M<l\le p$ use
$l^{-1/2}<M^{-1/2}$. Above $p$, comparison with an integral
on each progression of step $p$ bounds the whole remainder by
\[
       p^{1/100+o(1)}\left(M^{-1/2}+
                      \frac{\sqrt{Mp^{3/2}}}{p}\right)=o(1).
\]
In the second sum, for $p\nmid hj$, grouping the Gauss variables
by their product gives
\[
 \left|\av_\psi \psi(Nh/j)\tau(\psi)^2/p\right|
 \le 2p^{-1/2}\sum_{x\bmod p}|W(x)|
\]
by the Weil bound~\cite[(1.23)]{FGKM}.
The cost is $\ll p^{-1/2+1/100+o(1)}\sqrt M\,p^{1/4}=o(1)$.
Thus the average is $1+o(1)$, a contradiction.

\emph{Counting units.}
Take the product of $S(g^\iota,\chi)$ over all embeddings
$\iota$ of $K$ and all $\chi$ in this order range. Conjugation
permutes the full collection, so the product is a nonzero
rational integer. The omitted characters number at most
$p^{99/100}d(p-1)=o(p/\log p)$. By \eqref{eq:tame-parseval}
the sum of squares of the absolute values of all factors is
$\ll_g p^2\log^2 p$, on summing over the two parities and the
finitely many embeddings of $K$.
Write $\Pi$ for the product and $t$ for the number of factors.
By the arithmetic--geometric mean inequality,
$\log|\Pi|/t\le\tfrac12\log p+O_g(\log\log p)$. If $r'$ of the
factors are nonunits at one fixed $p$-adic embedding, then
$p^{r'}\mid\Pi$ by unramifiedness. Hence
$r'/t\le\tfrac12+O_g(\log\log p/\log p)$.

Finally $K\subseteq\Q(\mu_d)$ by multiplicity one. As $\theta$
runs over $\mathcal Q$, each embedding of $K$ occurs
$[\Q(\mu_d):K]$ times, even for forms with self-twists. Pairing
each occurrence with all nontrivial $\chi$ gives the stated
proportion of units of $A_0$. Apply Proposition~\ref{pr:both}.
\end{proof}

\subsection{Proof of Corollary~\ref{cor:arith}}
\begin{proof}
The modules $X^{\rm ord}$ and $X^\pm$ of this section are defined
over $V_\infty$, whereas the corollary concerns
$F^{\rm cyc}=V_\infty^\Delta$. The Selmer dual over $F^{\rm cyc}$
is the trivial $\Delta$-component of the dual over $V_\infty$, by
restriction and corestriction, since $|\Delta|$ is prime to $p$.
For the
signed conditions, the averaging projector on completed local
points gives the points over the fixed field and commutes with
traces. In the definition of $E^\pm(k_m)$ the condition with $j=-1$ requires
the trace to $k_0$ to lie in $E(k_{-1})$. For a point fixed by
$\Delta$ this trace is fixed by $\Delta$, and $k_0^\Delta=k_{-1}$, so
that the condition holds.
The same projector works on tensoring by $\Q_p/\Z_p$ and on
Kummer images. This gives the usual trace conditions at the
layers of degree $p^m$ over $F$.

Fix a rational orbit $\mathcal Q$ of characters $\theta$ of $G$
of order $d$. Take $\chi=1$ and the form $g$ attached to one
representative as above. Its coefficient field $K$ lies in
$\Q(\mu_d)$. Each embedding of $K$ occurs $[\Q(\mu_d):K]$ times in
$\mathcal Q$, even with self-twists. Thus each $v\mid p$ occurs
$[\Q(\mu_d):K]f_v$ times. The constants $c_g,\kappa,\rho$ are unchanged
by twisting, since the absolute values at good primes agree.

By \eqref{eq:ordsel} and Proposition~\ref{pr:signed} the duals
are torsion and their two invariants are bounded by the
corresponding analytic invariants. Both invariants are unchanged
by unramified scalar extension and add on direct sums.
Take the depth in \eqref{eq:fourth-orbit} for $\sigma=0$, $b=b_*$.
To each place of $\Q(\mu_d)$ above $p$ assign the
minimum $d_v(n)$ at its restriction to $K$. By \eqref{eq:reflect}
there is one common integer minimum over each of the $j_d$ places
of $\Q(\mu_d)^+$ above $p$. Write $d_i$ for the common minimum
above the $i$th of these places. They have the same local degree,
so each accounts for $\varphi(d)/j_d$ of the $\varphi(d)$
characters of $\mathcal Q$, and $\bar d=j_d^{-1}\sum_i d_i$. Thus
the estimate for $\bar d$ gives
\[
                     \sum_{i=1}^{j_d} d_i\le j_d(\rho+o(1)).
\]
Since $j_d$
has finitely many possible values, the sum is eventually at most
$\lfloor j_d\rho\rfloor$. Apply Lemma~\ref{lem:dv} and sum over
the orbits, for each sign separately in the supersingular case.

If $p$ generates $(\Z/r\Z)^\times/\langle-1\rangle$ it does
so modulo every $d\mid r$. Apply Corollary~\ref{cor:one} with
$b_0<b'<b$. Each component has $\mu=0$ and
$\lambda<\exp(p^{b'})$, so
$\lambda(X)\le |G|\exp(p^{b'})<\exp(p^b)$ for large $p$.
The fine dual is a quotient of the ordinary or either signed
dual. The structure theorem gives finite generation over $\Z_p$,
as in~\cite[Conjecture~A]{CS}.
\end{proof}

\section{Constant terms and the split quintic case}\label{sec:anomalous}

Corollary~\ref{cor:one} decides every place when the real subfield
has a single prime above $p$. This section treats two situations
outside its range. With two primes in the real subfield, as for a
character of order five at a prime $p\equiv\pm1\bmod5$, the orbit
bound leaves at most one of them undecided, and
\S\ref{sec:split-signs} gives a further test at supersingular
primes. When the central value of the twist is nonzero, the
constant term of the series is a test at all places at once
(Proposition~\ref{pr:constant} and Corollary~\ref{cor:zero}).

Let $E$ be as in \S\ref{sec:abelian}.
Fix a Dirichlet character $\psi$ of order $r$ and take $g$ to
be the primitive twist of $E$ by $\psi$, with $\chi=1$.
Suppose first that $\Q(\mu_r)^+$ has two primes above $p$,
as for $r=5$ and $p\equiv\pm1\bmod5$. On extending valuations
to $\Q(\mu_r)$ each embedding of $K$ is repeated equally often.
The two primes of the real subfield have equal weight. Write $d_1,d_2$ for
the common minima above them and $\mu_j,\lambda_j$ for the
corresponding invariants, equal at conjugate places by
\S\ref{sec:sym}. For fixed $b_0<b<1$, one has
\[
 \sum_{j=1}^2\bigl(\mu_j+\ind_{\lambda_j\ge\exp(p^b)}\bigr)
       \le d_1+d_2\le1
\]
at the chosen depth for all sufficiently large $p$, separately
for each sign if $a_p(E)=0$. Indeed $\bar d=(d_1+d_2)/2<1$
by the proof of Theorem~\ref{th:orbit}, and Lemma~\ref{lem:dv}
applies. For $b>2/(2+3\kappa)$, \eqref{eq:fourth-orbit} with
$k=2$ suffices. Thus if one $\mu_j$ is positive, it is one
and \emph{both} $\lambda_j$ are less than $\exp(p^b)$.

\subsection{The two signs at a split prime}\label{sec:split-signs}
At a supersingular prime each sign gives its own test, and the
fine Selmer dual is controlled by either of them.

Suppose $a_p(E)=0$. Take $F$ to be the field cut out by $\psi$.
Use the notation of \S\ref{sec:signed} with $\theta=\psi^{-1}$
and trivial $\chi$, and take lengths at $P=(p)$ in $R$.
For each coefficient place,
\begin{equation}
 \mu(C)\le\ell_P(H/Z)\le\min\{\mu(L_{v,0}),\mu(L_{v,1})\}.
\end{equation}
Indeed $C$ is a quotient of both $X_i$ by \eqref{eq:fine}, and
\eqref{eq:defect} gives
$\mu(L_{v,i})=\ell_P(H/Z)+\ell_P\ker(X_i\to C)$.
Here $p$ is a uniformizer. If either analytic $\mu$ vanishes,
then $H_P=Z_P$, $C_P=0$ and $\mu(X_i)=\mu(L_{v,i})$ for both
signs. No assertion about finite submodules follows from this
localization.

Consequently, if the primes with $d_j>0$ for the two depths
are distinct, or if one depth has no exception, the
fine dual on the whole rational orbit is finitely generated
over $\Z_p$, by the structure theorem. More generally, it
suffices that for some $m\ge1$ and each prime of the real
subfield above $p$, one of the group-ring elements $\Theta_m,\Theta_{m+1}$
has a coefficient nonzero modulo a place above that prime. Indeed
\eqref{eq:sign} then gives $\mu=0$ for the corresponding
parity, and reflection gives the same conclusion at the
conjugate place. Conversely, if above each such prime at least
one signed $\mu$ vanishes, this test succeeds for all
sufficiently large $m$ at that $p$: for $j=m,m+1$ and
$i=j\bmod 2$, the reduction of $\Theta_j$ is a unit multiple of
$T^{Q_j}\operatorname{red}_v L_{v,i}$ modulo $T^{p^j}$,
and $p^j-Q_j\to\infty$.

The separate bounds on $d_1+d_2$ do not exclude the same
exceptional prime at both depths. For a cyclic quintic field
the test on its nontrivial orbit suffices for Conjecture~A
at such a sufficiently large supersingular $p$, since the trivial character is
covered by Corollary~\ref{cor:one} and Proposition~\ref{pr:signed}.

\subsection{The constant term}

For arbitrary $r$ a nonzero central value allows a simultaneous
test at all the places. Put $a=a_p(E)$ and $u=\psi(p)$.
Density is natural density among rational primes.
\begin{prop}\label{pr:constant}
Suppose $L(g,1)\ne0$. At all sufficiently large $p$ the ordinary
series, or both signed series, are units at every place under
the following conditions.
\begin{enumerate}[label=\textup{(\roman*)}]
\item At an ordinary prime, $a$ is congruent to neither $u$ nor
$u^{-1}$ at any place above $p$.
\item At a supersingular prime, $u^2\ne-1$.
\end{enumerate}
In either case $L(g,\xi,1)\ne0$ for every nontrivial finite
character $\xi$ of $\Gamma$.
\end{prop}
The ordinary exceptions have density zero. Those with $\ord u>2$
number $O_r(\sqrt x)$ up to $x$, apart from the fixed finite
exclusions.
\begin{proof}
The fixed algebraic integer $S=s^+(0)=L(g,1)/\Omega_+$ is nonzero,
hence a unit away from a fixed finite set. Sum the Hecke relation
first at zero and then over the units modulo $p$. This gives
\[
 \Theta_0(1)=(au-1-u^2)S,\qquad
 \Theta_1(1)=au\Theta_0(1)-u^2(p-1)S .
\]
In the ordinary case the constant of $L_v$ is therefore
\[
 \alpha^{-2}\bigl(\Theta_1(1)-p u^2\alpha^{-1}\Theta_0(1)\bigr)
             =(1-\alpha^{-1})(1-u^2\alpha^{-1})S ,
\]
using $\alpha+pu^2/\alpha=au$. Since $\alpha\equiv au\bmod v$,
this proves the unit criterion. At $a=0$ the two constants are
$-(1+u^2)S$ and $-u^2(p-1)S$ in order of parity. This explains
the exception $u^2=-1$. For the last assertion, a unit series
has a nonzero value at every finite character of $\Gamma$. Apply
\eqref{eq:interpolate} with the inverse wild character, using
that $P_m$ is nonzero there.

It remains to count the ordinary exceptions. Write $\Phi_e$ for
the $e$th cyclotomic polynomial. For $e=\ord u>2$ a congruence
$a\equiv u^{\pm1}$ at a place above $p$ implies $p\mid\Phi_e(a)$,
a nonzero rational integer. On $Y<p\le2Y$ Hasse's bound allows
$O(\sqrt Y)$ possible integers $a$. Each $\Phi_e(a)$ has size
$\ll_r Y^{\varphi(e)/2}$ and hence has $O_r(1)$ prime factors
exceeding $Y$. Sum over $e\mid r$ and over dyadic intervals.
For $e=1,2$ the congruence forces $a=1,-1$, respectively, for
large $p$. These sets have density zero by the Sato--Tate inputs
in \S\ref{sec:mean}. In the CM case use equidistribution only
at split primes, since inert primes give trace zero.
\end{proof}

Thus when $4\nmid r$, or when $E$ has no CM, the simultaneous
conclusion holds on a set of density one. Indeed in the latter
case the supersingular primes have density zero by Sato--Tate.
For $r=5$, $p\equiv-1\bmod5$ and $u\ne1$, the congruences are
impossible since neither $u$ nor $u^{-1}$ reduces to an element
of $\F_p$. When $L(g,1)=0$ the constant terms give no
information on $\mu$. In particular the vanishing of every
$\mu$ in the split quintic case remains open here.

Let $F$ and $G$ be as in \S\ref{sec:abelian}, and suppose the
primitive twist of $E$ by every character of $G$ has nonzero
central value. If $E$ has no CM or $4\nmid\exp G$,
then on a set of density one
\[
                         E(F^{\rm cyc})=E(F).
\]
Indeed, intersect the finitely many sets just obtained. Each
nontrivial wild character gives a nonzero central value for
every twist. Removing the ramified factors preserves nonvanishing
by~\cite[(14.10.3) and (14.10.5)]{Ka}, as detailed in
\S\ref{sec:control}. At each finite layer $L/F$ of $F^{\rm cyc}/F$ apply
\cite[Corollary~14.3(2)]{Ka} with $A=E$ to every
character $\psi$ of $\Gal(L/\Q)$ nontrivial on $\Gal(L/F)$.
The subgroup killed by $I_\psi=\ker(\Z[\Gal(L/\Q)]
\xrightarrow{\psi}\C)$ is finite. Thus the corresponding
rational isotypic component of $E(L)\otimes\Q$ vanishes.
The torsion in $E(\Q^{\rm ab})$ is finite by
\cite[Theorem~1]{Rib} and Kronecker--Weber.
For $p$ larger than its order the pro-$p$ group
$\Gal(F^{\rm cyc}/F)$ acts trivially on this torsion group, since
its orbits on a set of fewer than $p$ elements are trivial.
For any point $x$ in the tower the differences $\sigma x-x$ are
torsion and define a continuous homomorphism to a group of order
prime to $p$, hence are zero. Without the hypothesis on complex
multiplication and on the exponent of $G$, the same argument
applies at the ordinary primes outside a set of density zero.

\begin{cor}\label{cor:zero}
In Corollary~\ref{cor:arith} let $\mathcal Z$ consist of the rational
orbits for which the associated primitive twist has zero central
value. Outside a set of primes of density zero, the following
refinements hold.
\begin{enumerate}[label=\textup{(\roman*)}]
\item At ordinary primes the sum bounding $\mu$ may be restricted
to $\mathcal Z$. At supersingular primes the same is true for the
minus group. For the plus group adjoin to $\mathcal Z$ the orbits
with $\theta(p)^2=-1$.
\item For each such group, to get $\mu=0$ and
$\lambda<\exp(p^b)$, $b_0<b<1$ fixed, it suffices that $p$
generate $(\Z/d\Z)^\times/\langle-1\rangle$ for the orders $d$
of the retained orbits.
\item The condition on the orders in $\mathcal Z$ alone suffices
for finite generation of the fine Selmer dual over $\Z_p$.
If $\mathcal Z$ is empty, the fine Selmer dual is finite there,
including for CM curves. Theorem~\ref{th:control} below strengthens
this to vanishing.
\end{enumerate}
\end{cor}

\begin{proof}
The primitive forms in a rational character orbit are conjugate
by their good eigenvalues. The normalized symbol values on
$\{0\}-\{\infty\}$ are
conjugate too, so vanishing is constant on the orbit, as is
$\theta(p)^2=-1$. Apply Proposition~\ref{pr:constant} to the
finitely many twists outside $\mathcal Z$, discarding the
union of their ordinary exceptional sets. At a supersingular
prime with $\theta(p)^2=-1$, one has $u=\theta(p)^{-1}$ and
$u^2=-1$. The calculation in the proof of
Proposition~\ref{pr:constant} then gives $L_{v,1}(0)=(p-1)S$,
a unit for all sufficiently large $p$
since $S=L(g,1)/\Omega_+$ is fixed and nonzero. Thus only the
plus group requires the additional orbits. A unit series gives
zero for both invariants by \eqref{eq:ordsel} or
Proposition~\ref{pr:signed} with $\chi=1$. The argument of
Corollary~\ref{cor:arith} applies to the remaining components,
using an exponent strictly between $b_0$ and $b$ before summing.
For the fine group use the minus dual at supersingular primes.
If $\mathcal Z$ is empty, the corresponding torsion module has
$\mu=\lambda=0$ and is finite by the structure theorem.
\end{proof}

\section{Selmer groups when the central value is nonzero}\label{sec:control}

This section determines the Selmer duals on the trivial tame
branch when the central value of the twist is nonzero
(Theorem~\ref{th:control}), and gives a local test for the fine
Selmer group (Theorem~\ref{th:strict}). A unit series shows only
that the Selmer dual is finite. Control at the base field
determines this finite part, and also treats the anomalous
ordinary primes, where the series is not a unit.

Keep $E,F,G$ as in Corollary~\ref{cor:arith} and take $\chi=1$.
In this section $\theta\in\widehat G$ indexes the \emph{discrete}
group. Its dual has index $\theta^{-1}$ in \S\ref{sec:abelian}.
Thus $g$ is the primitive twist by $\theta$. Write $Y_\theta$
for the dual of $e_\theta\Sel(E/F^{\rm cyc})$ in the ordinary
case and $Y_\theta^\pm$ for the analogous signed duals, with
scalars extended to $\OO$. Put $D_{\OO}=\operatorname{Frac}(\OO)/\OO$.
The notation $\operatorname{char}$ now denotes the ideal.

\begin{thm}\label{th:control}
Suppose $L(g,1)\ne0$. For all sufficiently large $p$ the
following assertions hold.
\begin{enumerate}[label=\textup{(\roman*)}]
\item At a good ordinary prime
\[
  \operatorname{char}_R Y_\theta=(L_v(g,1)),\qquad Y_\theta[T]=0 .
\]
Moreover
$Y_\theta\simeq R/(L_v(g,1))$ except when
$\theta(p)=\pm1$ and
$e_\theta\bigoplus_{w\mid p}E(F_w)[p]\ne0$.
In this exception $Y_\theta/TY_\theta\simeq(\OO/p)^2$.
\item At a supersingular prime
\[
             Y_\theta^-=0,\qquad
             Y_\theta^+\simeq R/(L_{v,0}(g,1)).
\]
The latter module is zero unless $\theta(p)^2=-1$,
in which case $Y_\theta^+/TY_\theta^+\simeq\OO$.
\end{enumerate}
\end{thm}
The isomorphisms are noncanonical. In \textup{(ii)} the
exceptional plus quotient detects one factor of $T$. The
characteristic ideal may have further factors.

\subsection{The global calculation}

By modularity $E$ is a quotient of $J_1(N_E)$, where $N_E$
is its conductor. Kato's Corollary 14.3(1) \cite[p.~235]{Ka}
gives finiteness of the part of the Selmer group of $E$ over $F$,
with torsion at all primes, on which $G$ acts through the
character; this is made precise below. To check its hypothesis
from $L(g,1)\ne0$, fix a prime $\ell$ and
take a coefficient place of residue characteristic different
from $\ell$. As in \eqref{eq:rep}, the good Euler polynomials
identify the two semisimple global representations. Restrict
this isomorphism to a decomposition group at $\ell$ and then
take inertia invariants. Formula (14.10.3) of~\cite{Ka} gives
the primitive Euler polynomial even at a shared conductor
prime. By (14.10.5) its reciprocal roots have modulus at most
$\sqrt\ell$, so omitting factors at primes ramifying in $F$
preserves nonvanishing at one.

More precisely, put $I_\theta=\ker(\Z[G]\xrightarrow{\theta}\C)$.
The subgroup killed by $I_\theta$ is finite, hence has trivial
$p$-part for large $p$. Taking the common kernel of integral
generators of $I_\theta$ commutes with flat scalar extension.
Since $\theta^{-1}$ is the complex conjugate of $\theta$,
$I_\theta$ kills both $e_\theta$ and $e_{\theta^{-1}}$. Thus
both components of the base $p$-primary Selmer group vanish,
whether or not the characters are conjugate over $\Q_p$.

Let $\mathcal S$ consist of the places of $F$ above $p$, the bad
places and the infinite places. Put $A_n=E[p^n]$, $A_\infty=E[p^\infty]$
and denote the local Kummer subgroups by $J_{w,n}$, including
$n=\infty$. At each finite bad place $w$, $E(F_w)[p]=0$ for large
$p$ by the structure of the local points, so $H^1(F_w,A_n)=0$
for finite $n$ by local duality and the Euler characteristic~\cite[I, Corollary~2.3 and Theorem~2.8, pp.~28, 31]{ADT}.
At infinity use $p>2$. As $F$ is fixed, $E(F)[p^\infty]=0$
for large $p$, so $\Sel_{p^n}(E/F)$ injects into
$\Sel_{p^\infty}(E/F)$ by the Kummer diagram.

Write $H^1_{\mathcal S}(F,-)$ for cohomology unramified outside
$\mathcal S$. Finite Poitou--Tate duality gives an exact sequence
\[
 0\longrightarrow\Sel_{p^n}(E/F)
 \longrightarrow H^1_{\mathcal S}(F,A_n)
 \longrightarrow\bigoplus_{w\mid p}H^1(F_w,A_n)/J_{w,n}
 \longrightarrow\Sel_{p^n}(E/F)^\vee .
\]
Indeed $A_n$ has order invertible in the $\mathcal S$-integers.
Via the principal polarization and the Weil pairing the local
Kummer subgroup is its own annihilator
\cite[I, Theorem~3.2, especially the diagram on p.~42,
and Corollary~3.4, pp.~41--44]{ADT}.
Outside $\mathcal S$, good reduction and invertibility of $p$
identify it with the unramified subgroup, by reduction and
the Kummer sequence. For unramified orthogonality see
\cite[I, Theorem~2.6]{ADT}.
The annihilator of the global image in the local quotients
therefore consists of the localizations of dual Selmer
classes by \cite[I, Theorem~4.10(b)]{ADT}. On applying $e_\theta$ the outside terms vanish,
using the inverse character on the dual side. Pass to the direct
limit to obtain
\begin{equation}\label{eq:controlbase}
 e_\theta H^1_{\mathcal S}(F,A_\infty)
 \ \xrightarrow{\ \sim\ }\
 e_\theta\left(\bigoplus_{w\mid p}H^1(F_w,A_\infty)\bigg/J\right),
 \qquad J=\bigoplus_{w\mid p}J_{w,\infty}.
\end{equation}

The same finite duality also gives
\[
                    e_\theta H^2_{\mathcal S}(F,A_\infty)=0 .
\]
Indeed the kernel of localization in degree two at finite level
is dual to the strict degree-one kernel, which is contained in the
Selmer group for the inverse component. Take the direct limit,
using $H^2(F_w,A_\infty)=0$ by local duality with
$H^0(F_w,T_pE)=0$.

Global $p$-torsion stays zero over $F^{\rm cyc}$. Otherwise
$\Gamma$ would act on the nonzero finite $p$-group
$E(F^{\rm cyc})[p]$ through a finite $p$-group, and so would fix
a nonzero element, contrary to $E(F)[p]=0$.
Put $\mathcal H=H^1_{\mathcal S}(F^{\rm cyc},A_\infty)$.
Then
\begin{equation}\label{eq:globres}
 \mathcal H^\Gamma=H^1_{\mathcal S}(F,A_\infty),\qquad
 e_\theta H^1(\Gamma,\mathcal H)=0
\end{equation}
by Hochschild--Serre and $\operatorname{cd}_p\Gamma=1$.
At a bad prime the local $H^1$ in the tower has zero invariants,
by restriction from the base, since the decomposition group has
$p$-cohomological dimension at most one. At infinity use $p>2$.

For both parts of Theorem~\ref{th:control} one may pass from
a characteristic ideal to a presentation as follows. If a
finitely generated torsion $R$-module $Y$ has no nonzero finite
submodule and $Y/TY$ is cyclic over $\OO$, then
\begin{equation}\label{eq:cyclic-control}
                 Y\simeq R/\operatorname{char}_R Y .
\end{equation}
Indeed Nakayama gives $Y=R/I$. By factoriality, $I$ is contained
in the principal ideal $\operatorname{char}_R Y$ and agrees with
it at height one. The quotient of the two ideals is therefore
a finite submodule of $Y$, hence zero.

\subsection{Ordinary local control}
This subsection computes the kernel of restriction on the local
quotients at the places above $p$ (Lemma~\ref{lem:local}) and
proves Theorem~\ref{th:control}(i). Greenberg computes the orders of the ordinary local factors
\cite[Proposition~2.5 and Lemma~3.4]{Gre}.
They enter his global formula under finiteness of the base
Selmer group \cite[Theorem~4.1]{Gre}.
Lemma~\ref{lem:local} below keeps track of the two dual
actions of the decomposition group. Fix $w\mid p$, put
$G_w=\Gal(F_w/\Q_p)$, and let $F_{w,\infty}/F_w$ be the cyclotomic
$\Z_p$-extension, with group $\Gamma$. Write the ordinary filtration as
\[
              0\longrightarrow A^0\longrightarrow A_\infty
                 \longrightarrow A^{\rm et}\longrightarrow0
\]
with $A^0$ the connected part and $A^{\rm et}$ the \'etale quotient.
Write $T^0,T^{\rm et}$ for their Tate modules, and $V^0,V^{\rm et}$ for
the rational spaces. For a finite extension $F'$ of $F_w$ contained in
$F_{w,\infty}$ let $U(F')=H^1(F',A_\infty)/J(F')$, with $J(F')$ the Kummer
subgroup, and take direct limits at the infinite level.

\begin{lemma}\label{lem:local}
The map $U(F_w)\to U(F_{w,\infty})^\Gamma$ is onto. Its kernel $H_w$
lies in a $G_w$-equivariant exact sequence
\begin{equation}\label{eq:ordlocal}
 0\longrightarrow A^{\rm et}(F_w)^\vee\longrightarrow H_w
       \longrightarrow\operatorname{Hom}_{\rm cont}(\Gamma,A^{\rm et}(F_w))
       \longrightarrow0 .
\end{equation}
The kernel of restriction on $H^1(F_w,A_\infty)$ maps isomorphically
onto $\operatorname{Hom}_{\rm cont}(\Gamma,A_\infty(F_w))$
inside the last term.
\end{lemma}

\begin{proof}
For every such $F'$ one has $A^0(F')=0$ by the nontrivial
tame action on $A^0[p]$. Thus $A_\infty(F_{w,\infty})$ injects into
$A^{\rm et}(F_{w,\infty})=A^{\rm et}(F_w)$ by total ramification. The action of $\Gamma$
is trivial on the latter, so $A_\infty(F_{w,\infty})=A_\infty(F_w)$.

Local duality gives $H^2(F',A^0)=0$ since $T^{\rm et}(F')=0$.
Hence $H^1(F',A_\infty)$ maps onto $H^1(F',A^{\rm et})$ with kernel
$I(F')=\operatorname{im}H^1(F',A^0)$. Reducing a division point
gives an unramified Kummer cocycle in $A^{\rm et}$. As Frobenius minus
one is onto $A^{\rm et}$, it follows that $J(F')\subseteq I(F')$.
There is a natural $G_w$-equivariant isomorphism
\begin{equation}\label{eq:localfinite}
                      I(F')/J(F')\simeq A^{\rm et}(F')^\vee .
\end{equation}
The quotient of $H^1(F',A^0)$ by its maximal divisible subgroup is
$H^2(F',T^0)=A^{\rm et}(F')^\vee$, by the rational sequence and local
duality. Here $H^2(F',V^0)=0$ and the image of $H^1(F',V^0)$
is divisible with finite quotient.

The connecting image of $A^{\rm et}(F')$ lies in this divisible
subgroup. Lift $b\in A^{\rm et}(F')$ to $P\in E(F')$ by
smoothness. Choose $P_0=P$ and $pP_{i+1}=P_i$ over $\overline{F'}$.
The reductions $\bar P_i$ are $p$-primary. They determine
$u\in V^{\rm et}$ by $p^{-i}u\bmod T^{\rm et}=\bar P_i$ for all $i\ge0$.
Indeed a lift of $\bar P_i$ multiplied by $p^i$ specifies $u$
modulo $p^iT^{\rm et}$, compatibly in $i$. The Kummer cocycle
$c(\sigma)=(\sigma P_i-P_i)_i$ in $T_pE$ projects to
$(\sigma-1)u$ in $T^{\rm et}$. For any lift $v\in V_pE$ of $u$,
\[
                     (\sigma-1)v-c(\sigma)
\]
is therefore a $V^0$-valued cocycle. Its image in $H^1(F',A^0)$
is the connecting class of $b$.

The maximal divisible subgroup of $I(F')$ therefore has corank
$[F':\Q_p]$ by the local Euler characteristic. It contains $J(F')$,
divisible of the same corank, so equals it. The resulting map
in \eqref{eq:localfinite} is induced by the boundary to
$H^2(F',T^0)$ and local duality. Both are $G_w$-equivariant and
restriction corresponds to dual corestriction. At each step
corestriction is multiplication by $p$ on the fixed finite group
$A^{\rm et}(F_w)$. Hence the direct limit is zero and
$U(F_{w,\infty})=H^1(F_{w,\infty},A^{\rm et})$. Inflation--restriction for $A^{\rm et}$
gives surjectivity and \eqref{eq:ordlocal}. For $A_\infty$
the restriction kernel maps into the last term by the injection
$A_\infty(F_w)\hookrightarrow A^{\rm et}(F_w)$.
\end{proof}

\begin{proof}[Proof of Theorem~\ref{th:control}(i)]
By \eqref{eq:controlbase}, \eqref{eq:globres} and
Lemma~\ref{lem:local},
\begin{equation}\label{eq:ordinv}
 (e_\theta\Sel(E/F^{\rm cyc}))^\Gamma
            \simeq e_\theta\bigoplus_{w\mid p}H_w,\qquad
 e_\theta H^1(\Gamma,\Sel(E/F^{\rm cyc}))=0 .
\end{equation}
For the second assertion, localization from $\mathcal H^\Gamma$
is onto the invariants of the local quotients on this component,
hence onto the invariants of its image. Apply the cohomology
sequence of the kernel and image and use \eqref{eq:globres}.
Dualizing gives $Y_\theta[T]=0$.

Let $\alpha_E$ be the ordinary unit root for $E$ and put
$u=\theta(p)$. On $A^{\rm et}$ arithmetic Frobenius acts by $\alpha_E$.
If $f=|G_w|$ then $A^{\rm et}(F_w)$ is the kernel of $\alpha_E^f-1$ on
$\Q_p/\Z_p$. Over $\OO$ the roots of $X^f-1$ are distinct
modulo $p$. Hence the $\theta|_{G_w}$-component of $A^{\rm et}(F_w)$ has
length $v_p(1-u/\alpha_E)$. On the dual replace $u$ by $u^{-1}$.
The sum over $w\mid p$ is induced from $G_w$, and $\Gamma$ is
central. It follows that
\[
 \operatorname{length}_{\OO}(Y_\theta/TY_\theta)=
 v_p(1-u/\alpha_E)+v_p(1-u^{-1}/\alpha_E).
\]
Since $Y_\theta[T]=0$, this is the valuation at $T=0$ of a
characteristic generator. Indeed the assertion for a cyclic
elementary module is immediate and a finite error contributes
equal lengths to the kernel and cokernel of $T$
\cite[Lemma 4.2]{Gre}. By the calculation in
Proposition~\ref{pr:constant}, with $\alpha=u\alpha_E$, the same
valuation occurs for $L_v(g,1)(0)$. Thus the quotient in
\eqref{eq:ordsel}, with index $\theta^{-1}$, has unit constant
term, proving the ideal equality.

Both ends of \eqref{eq:ordlocal} are cyclic on every $G_w$-component.
If at most one contributes, the middle term is cyclic as well.
If both contribute then $u=u^{-1}=\pm1$ by distinctness modulo
$p$, and $a_p(E)=u$ by Hasse's bound. Both lengths are one,
since the root equation gives
\[
                (1-u\alpha_E)(1-up/\alpha_E)=p.
\]
If $e_{\theta|_{G_w}}A_\infty(F_w)\ne0$, its restriction kernel in
Lemma~\ref{lem:local} maps onto the last term of length one,
giving a section on this component. In the absence of such
torsion, $U(F_w)^\vee$ is the $p$-adic completion of $E(F_w)$
by local Tate duality. Its rational representation is regular
by the logarithm and the normal basis theorem. Since $\theta|_{G_w}$
is self-dual, the inverse component is torsion-free of rank one.
Thus the component of $H_w$ embeds into $D_{\OO}$ and is cyclic.

Since $Y_\theta[T]=0$ and $T$ acts nilpotently on finite
$R$-modules, $Y_\theta$ has no nonzero finite submodule.
In the cyclic case \eqref{eq:cyclic-control} concludes the proof.
\end{proof}

\subsection{The exceptional plus component}
For a related control argument see the proof of
\cite[Theorem~5.3]{LL}. Its hypotheses
include finiteness of the base $p$-primary Selmer group
and, by (S5)(b), $4\nmid[F_w:\Q_p]$ at plus primes.
Ahmed and Lim~\cite[\S3, p.~245]{AhL} suggest that the
local kernel may have corank two when the degree is
divisible by four. We identify the two local characters separately.

\begin{proof}[Proof of Theorem~\ref{th:control}(ii)]
At a supersingular prime $E(F_w)[p]=0$ for $w\mid p$.
Indeed the formal group over the unramified field has no
$p$-torsion, and $\#\widetilde E(\F_{p^f})\equiv1\bmod p$ for $f=[F_w:\Q_p]$
since $a_p(E)=0$. This absence of torsion persists in the local
pro-$p$ tower. As in \eqref{eq:globres}, restriction identifies
the semilocal cohomology over $F$ with the $\Gamma$-invariants of
that over $F^{\rm cyc}$. Let $J_\bullet$ denote the semilocal
signed Kummer group over $F^{\rm cyc}$ and
$P=\bigoplus_{w\mid p}H^1(F_w,A_\infty)$.
By \eqref{eq:controlbase} and \eqref{eq:globres}, invariant
global classes on the $\theta$-component correspond to
$e_\theta(P/J)$. Those satisfying the signed condition have
localization in $J_\bullet^\Gamma\subset P$. Since base points
satisfy both trace conditions, $J\subset J_\bullet^\Gamma$ and
\begin{equation}\label{eq:control}
 \big(e_\theta\Sel^\bullet(E/F^{\rm cyc})\big)^\Gamma
             \simeq e_\theta J_\bullet^\Gamma/e_\theta J .
\end{equation}

The group $e_\theta J$ is isomorphic to $D_{\OO}$. Indeed the
$p$-adic completion of the semilocal points is torsion-free, and
after inverting $p$ the logarithm identifies it with
$F\otimes\Q_p$, the regular representation. Projection of the
lattice thus gives a free module of rank one over $\OO$.

By \S\ref{sec:signed}, $J_\pm$ is the $\Delta$-invariant part
of the signed Kummer group over $V_{\infty,p}$. The signed tensor
product embeds there and agrees with the one for the formal
group by~\cite[after (2.3) and Proposition 3.10]{Kat}. The
averaging projector commutes with $\Gamma$ and is self-adjoint
on duals. Hence \eqref{eq:coleman} applies to
$M_\pm=(e_\theta J_\pm)^\vee$ with $\chi=1$ and dual index
$\theta^{-1}$. Putting $a=\theta(p)+\theta(p)^{-1}$ gives
\[
     M_-=R,\qquad M_+=\{(r,w)\in R\oplus\OO:r(0)=aw\}.
\]
Thus $M_+\simeq R$ for $a\ne0$, and $M_+=TR\oplus R/(T)$
for $a=0$, as in \S\ref{sec:signed}.
On the trivial $\Delta$-component the two exceptional
local characters together account locally for the two copies of
$\Lambda/(X)$ in \cite[Theorem~3.34]{KO} when
$4\mid[F_w:\Q_p]$. The separation by character follows
from \cite[Theorem~4.26(1) and Remark~4.27]{Kat}
via \eqref{eq:coleman}.
Taking coinvariants and dualizing gives $e_\theta J_\pm^\Gamma$
isomorphic to $D_{\OO}$ or, in the exceptional plus case,
$D_{\OO}^2$. The inclusion of $e_\theta J$ dualizes to a split
surjection onto $\OO$, so the respective quotients in
\eqref{eq:control} are zero and $D_{\OO}$.

Every nonzero discrete $p$-primary $\Gamma$-module has nonzero
invariants, as is seen on the finite span of the orbit of a
nonzero element of order $p$. This proves the asserted vanishings.
On the trivial $\Delta$-branch with dual index $\theta^{-1}$,
the minus constant $-u^2(p-1)S$ in the proof of
Proposition~\ref{pr:constant} is a unit even when $u^2=-1$,
where $u=\theta(p)$ and $S=L(g,1)/\Omega_+$.
The common ideal of Proposition~\ref{pr:both} is therefore the
unit ideal, so $\operatorname{char}_R Y_\theta^+=(L_{v,0})$.
By~\cite[Theorem~4.8]{KO}, applied as in the proof of
Proposition~\ref{pr:both}, $Y_\theta^+$ has no nonzero finite
submodule. Since $Y_\theta^+/TY_\theta^+$ is cyclic in either
case, \eqref{eq:cyclic-control} gives the assertion.
\end{proof}

\subsection{The fine local condition}
Wuthrich bounds the kernel and cokernel of restriction
from the base fine Selmer group to the $\Gamma$-invariants
over the tower \cite[Proposition~4.1 and Lemma~4.3]{Wu}. For the role of local torsion over $\Q$
in rank zero see \cite[Proposition~2.9]{RS}.
Theorem~\ref{th:strict} gives a characterwise injection and
specifies when it is an isomorphism.
Write $\Sel^0$ for the fine group.

\begin{samepage}
\begin{thm}\label{th:strict}
Under the hypotheses of Theorem~\ref{th:control} the group
$e_\theta\Sel^0(E/F^{\rm cyc})$ vanishes for all sufficiently
large supersingular primes and on a set of primes of density one.
For all sufficiently large ordinary primes there is an injection
\[
  \big(e_\theta\Sel^0(E/F^{\rm cyc})\big)^\Gamma
       \hookrightarrow
   \mathcal K=e_\theta\bigoplus_{w\mid p}
           \operatorname{Hom}_{\rm cont}(\Gamma,E(F_w)[p^\infty]).
\]
Suppose further that $\theta^2=1$ and the ordinary sequence on
$E[p^2]$ splits over each $F_w$, $w\mid p$. Then this injection
is an isomorphism. For $\OO=\Z_p$ the $\Gamma$-invariants
then have order $p$ if $a_p(E)=\theta(p)$ and order one otherwise.
For CM curves the splitting holds at all large ordinary primes.
\end{thm}
\end{samepage}

\begin{proof}
For supersingular $p$ use the minus group. For ordinary $p$
let $\mathcal C$ be the cokernel of
\[
 e_\theta H^1_{\mathcal S}(F,A_\infty)\longrightarrow
        e_\theta\bigoplus_{w\mid p}H^1(F_w,A_\infty).
\]
By \eqref{eq:controlbase} and \eqref{eq:globres}, a
$\Gamma$-invariant element of the fine group comes from a unique
global class over $F$. Its localization
lies in the restriction kernel, identified with $\mathcal K$ by
Lemma~\ref{lem:local}. The base fine component vanishes, so this
gives the injection with image $\ker(\mathcal K\to\mathcal C)$.
If $\mathcal K=0$, vanishing of the invariants implies vanishing
of the fine component. This holds outside the ordinary exceptional
set of Proposition~\ref{pr:constant} with $\psi=\theta$, since
$E(F_w)[p^\infty]$ injects into the \'etale quotient. The
density assertion follows.

Equation \eqref{eq:controlbase} gives a global lift only modulo
the Kummer subgroup. To prescribe the full localization suppose
now that $\theta^2=1$ and the ordinary sequence on $E[p^2]$
splits over each $F_w$. Take $\OO=\Z_p$. The \'etale component
for $\theta$ is zero unless $a_p(E)=\theta(p)$ by the calculation
after \eqref{eq:ordinv}. In the remaining case it has order $p$.
Indeed $v_p(\alpha_E^f-1)=1$ for $f=[F_w:\Q_p]$, since
$f$ is prime to $p$, $\theta(p)^f=1$ and
$v_p(\alpha_E-\theta(p))=1$. The splitting lifts the rational
\'etale $p$-torsion, so $E(F_w)[p^\infty]$ has order $p$,
and induction gives $\dim_{\F_p}\mathcal K=1$.

Work first with coefficients in $E[p]$. Put
\[
 P=e_\theta\bigoplus_{w\mid p}H^1(F_w,E[p]),\qquad
 J_1=e_\theta\bigoplus_{w\mid p}E(F_w)/p ,
\]
using Kummer to view $J_1$ in $P$. The sum of the local Tate
pairings on $P$ is symmetric and nondegenerate. Both the Weil
pairing and the cup product are skew, and $\theta$ is self-dual.
The subspace $J_1$ is its own annihilator and has dimension two,
one from the logarithm and one from torsion. Let $W$ be the
image of $e_\theta H^1_{\mathcal S}(F,E[p])$ in $P$. Global
reciprocity makes $W$ isotropic. Outside $\mathcal S$ the
unramified subspaces are isotropic, and the other local groups
away from $p$ vanish. The finite Poitou--Tate sequence used for
\eqref{eq:controlbase} gives $W\simeq P/J_1$.

Inflate a generator of $\mathcal K$ to a vector $k\in P$ with
values in the local torsion lines. It is isotropic, since the Weil
pairing vanishes on a line, and it lies outside $J_1$. Indeed its
projection to $H^1(F_w,A^{\rm et}[p])$ is
ramified on every nonzero coordinate, whereas the Kummer images
project to unramified classes by reduction. The line
$J_{\rm tor}$ of torsion Kummer classes is orthogonal to $k$.
To see this, divide each local torsion point by $p$ inside the
stable \'etale $p^2$-line given by the splitting. Its Kummer
cocycle then takes values in the very $p$-line on which the
values of $k$ lie. As $J_1=J_1^\perp$ and $k\notin J_1$,
$J_1\cap k^\perp$ has dimension one, hence equals $J_{\rm tor}$.

Write the lift of $k\bmod J_1$ in $W$ as $k+j$. Isotropy gives
\[
             0=\langle k+j,k+j\rangle=2\langle k,j\rangle .
\]
Thus $j\in J_{\rm tor}$. Its image in $H^1(F_w,A_\infty)$ at
each $w$ is zero since torsion points die on tensoring with
$\Q_p/\Z_p$. The image of $k$ survives by Lemma~\ref{lem:local}.
This gives the prescribed localization. The isomorphism persists
after flat scalar extension.

Finally, for a CM curve all endomorphisms are defined over the
CM field. Indeed their action on an invariant differential embeds
the order into that field and commutes with Galois action.
At an ordinary prime the CM action over the local compositum
preserves the connected--\'etale sequence by functoriality of good
reduction. Its action on the rational \'etale line embeds the
CM field into $\Q_p$. Thus $p$ splits. At primes outside the
conductor of the order the two $p$-adic idempotents act over
$\Q_p$. Both summands have rank one by complex uniformization
and Betti--\'etale comparison. They therefore split the
connected--\'etale sequence integrally, hence modulo $p^2$.
\end{proof}

For a CM curve and a quadratic or trivial $\theta$ with nonzero
central twist, the ordinary fine component is consequently
nonzero precisely when $a_p(E)=\theta(p)$, outside a fixed
finite set. This leaves open the infinitude of these primes
and the size of the whole group when nonzero.

\subsection{An example with two exceptional plus components}

Take $E:y^2=x^3-x$ of conductor $32$ and let $F$ be the quartic
subfield of $\Q(\mu_{17})$. All four primitive central values are
nonzero, as verified below. For all sufficiently large $p$ with
\[
             p\equiv3\bmod4,\qquad \left(\frac p{17}\right)=-1 ,
\]
the minus and fine groups over $F^{\rm cyc}$ vanish, and the
$\Gamma$-invariants of the plus group have $\Z_p$-corank two.
Indeed pairing $x$ with $-x$ in the point count gives $a_p(E)=0$.
Frobenius has order four in $G$, so precisely the two quartic
characters are exceptional in Theorem~\ref{th:control}.
The quotient modulo $T$ gives $\lambda\ge2$ for the plus dual.
These primes have density $1/4$ by the prime number theorem in
arithmetic progressions.

Write $a_n$ for the coefficients of the newform $g$ of $E$
\href{https://www.lmfdb.org/EllipticCurve/Q/32/a/3}{(curve 32.a3)}.
The reduction at $2$ is additive. The Hecke recurrences and the
same point count give $a_n=0$ unless $n\equiv1\bmod4$. Also
$|a_n|/n\le d(n)/\sqrt n\le2$. Put $u=\exp(-2\pi/\sqrt{32})<1/3$.
Then $g(i/\sqrt{32})>0$ since $\sum_{n\ge5}2nu^{n-1}<1$.
Thus the Fricke eigenvalue is $-1$. Splitting the Mellin
integral at this fixed point gives $L(g,1)=2\sum a_nu^n/n>0$.

Define the quartic character $\theta$ modulo $17$ by $\theta(3)=i$.
For $\vartheta=\theta$ or $\theta^2$ put $v=\exp(-2\pi/(17\sqrt{32}))$.
The same split gives
\[
 L(g,\vartheta,1)=S+C\bar S,\qquad
 S=\sum_{n\ge1}\frac{a_n\vartheta(n)}n v^n,\qquad
 C=\vartheta(32)\tau(\vartheta)^2/17 .
\]
Indeed sum \eqref{eq:fr} against $\bar\vartheta(x)$ with
$q=17$, $y=1/(17\sqrt{32})$, as in Corollary~\ref{cor:pairs}.
For $\vartheta=\theta^2$ the factor $C$ is one. For the quartic
character $\theta(32)=-1$ and
\[
  \tau(\theta)^2/\tau(\theta^2)
      =\sum_{x\bmod17}\theta(x)\theta(1-x)=-1+4i .
\]
Thus $|C|=1$ and $|\Re C|=1/\sqrt{17}<1/4$.

The table gives $a_n\vartheta(n)$ for $n\equiv1\bmod4$, $1\le n\le61$.
Use $a_\ell=-\sum_{x\bmod\ell}\left(\frac{x^3-x}{\ell}\right)$ for
odd primes and the Hecke recurrences. Both characters vanish
on multiples of $17$.
\[
 \begin{array}{lrrrrrrrr}
 n&1&5&9&13&17&21&25&29\\ \midrule
 \theta&1&-2i&3&6&0&0&1&-10i\\
 \theta^2&1&2&-3&6&0&0&-1&10\\[5pt]
 n&33&37&41&45&49&53&57&61\\ \midrule
 \theta&0&-2i&-10i&-6i&7&-14&0&10i\\
 \theta^2&0&2&-10&-6&-7&14&0&10
\end{array}
\]
The alternating Taylor bounds through degrees three and four
give $0.936<v<0.938$. The omitted tail of $S$ has modulus below
$2(0.938)^{65}/(1-(0.938)^4)<0.14$. Substituting the rational
endpoints term by term gives $\Re S>1$, $|\Im S|<3/5$ for both
rows. Thus for the quartic character
\[
        \Re(S+C\bar S)\ge (1-|\Re C|)\Re S-|\Im S|
                    >3/4-3/5>0.
\]
For the quadratic character the value is $2\Re S>0$.
Conjugation supplies the last value.

\appendix
\section{The even moments of the short sum}

This appendix contains the proof of Theorem~\ref{th:even}.
The notation is that of \S\ref{sec:fourth}. Lemmas~\ref{lem:uniform} and~\ref{lem:cells} construct the cells
and bound the relations between them, Lemma~\ref{lem:torus} is
the moment estimate within one cell, and the proof is completed
in the last subsection.

\subsection{Ratios of small height}
Write $h_W$ for absolute logarithmic Weil height. Fix embeddings
of $\overline{\Q}$ in $\overline{\Q}_p$ and take $v_p(p)=1$.
For $z\in\overline{\Q}^\times$ the product formula gives
\begin{equation}\label{eq:prodform}
             |v_p(z)|\log p\le[\Q(z):\Q]\,h_W(z).
\end{equation}
Call $v_p(x-y)\ge a$ agreement to precision $a$. Two numbers
of bounded degree and height $O(L_M)$ agreeing to precision
$cn$ for fixed $c>0$ are equal for large $p$, since
$L_M=o(n\log p)$.

\begin{lemma}\label{lem:uniform}
From every sequence of data in Theorem~\ref{th:even} with
$p\to\infty$ one can extract a subsequence, fix integers
$d,r$ and $0<c_*<1$, and choose fields $E_p$ of degree at most
$d$ as follows. For each fixed triple $D,C',c>0$, consider
\begin{equation}\label{eq:appr}
 \eta\in\Delta,\qquad [\Q(x):\Q]\le D,\qquad h_W(x)\le C'L_M,
 \qquad v_p(x-\eta)\ge cn .
\end{equation}
For all sufficiently large retained $p$, these $x$ together
generate a group of multiplicative rank at most $r$.
They satisfy $v_p(x-\eta)\ge c_*n$ and lie in a bounded number
of cosets of $E_p^\times$. The threshold and the number of
cosets may depend on the triple.
\end{lemma}

\begin{proof}
\emph{Maximal rank.}
On an infinite subsequence choose $a_{1,p},\ldots,a_{r,p}$
multiplicatively independent modulo torsion for each $p$,
of bounded degree and height $O(L_M)$, each agreeing with
a member of $\Delta$ to precision $c_0n$ for some fixed
$0<c_0\le1$. Maximize $r$ over all subsequences and fixed
bounds. Allow the empty tuple with $c_0=1$.

The maximum exists. Indeed, put $\nu=(u-\alpha)/2$ and take an integer $R>1/\nu$.
For $R$ such approximants the products of their Teichm\"uller
representatives with exponents between $0$ and $\lfloor p^\nu\rfloor$
repeat. The quotient $z$ of the corresponding algebraic products
has bounded degree and satisfies
\[
     v_p(z-1)\ge c_0n,\qquad h_W(z)\ll p^\nu L_M=o(\log q).
\]
Thus $z=1$ by \eqref{eq:prodform} applied to $z-1$, as in the
rational argument of~\cite[Lemma 3.1]{GZ}. Hence $r<R$.

Put $E_p=\Q(a_{1,p},\ldots,a_{r,p})$ and $c_*=c_0/2$.
The product of the degree bounds gives $d$. Now fix $D,C',c$.
Every $x$ in \eqref{eq:appr} has a nonzero power in the group
generated by the tuple, for all sufficiently large retained $p$.
Otherwise one exceptional $x$ at each of infinitely many primes
would enlarge the independent tuple with fixed degree and height
bounds and precision $\min(c,c_0)n$.

\emph{Common precision.}
In fact there is a relation
\begin{equation}\label{eq:division}
 x^a=\prod_{i=1}^r a_{i,p}^{a_i},\qquad
 0<|a|\le p^{O(1)},\qquad a,a_i\in\Z .
\end{equation}
Take logarithmic vectors at all places of $E_p(x)$ weighted by
local degrees divided by the global degree. Their $\ell^1$ norm
is twice the height. The vectors of the generated group span
at most $r$ dimensions. Distinct vectors are separated by a
positive constant depending only on the degree bound, by
Northcott's theorem applied to quotients.

The $(J+1)^{r+1}$ products with exponents from $0$ to $J$ have
vectors of norm $O(JL_M)$. By volume comparison there are at
most $O((1+JL_M)^r)$ distinct vectors. Take $J$ a sufficiently
large multiple of $(1+L_M)^r$. Two vectors coincide, with
different exponents of $x$ by independence. Their quotient is
a root of unity of bounded order. Raising to that order gives
\eqref{eq:division}.

Reduction in the residue field identifies the corresponding
Teichm\"uller products exactly. Thus $v_p((x/\eta)^a-1)\ge c_0n$.
Since $v_p(x/\eta-1)\ge cn>1/(p-1)$ for large $p$, the binomial
formula gives
\begin{equation}\label{eq:precision}
 v_p(x-\eta)\ge c_0n-v_p(a)\ge c_0n-O(1)\ge c_*n .
\end{equation}

Every $E_p$-conjugate of $x$ differs from it by a root of unity
by \eqref{eq:division}. The root has degree at most $D^2$.
Taking a common multiple of the possible orders gives an integer
$N_D$ with $x^{N_D}\in E_p$. For fixed $p$ the set in
\eqref{eq:appr} is finite by Northcott. Together with the tuple
it generates a group of rank $r$ modulo cyclic torsion. Its image
modulo $E_p^\times$ has exponent dividing $N_D$ and hence order
at most $N_D^{r+1}$.
\end{proof}

\subsection{Cells and short linear relations}
\begin{lemma}\label{lem:cells}
Fix a positive integer $t$ and a real $C>0$. On a subsequence as
in Lemma~\ref{lem:uniform} there is, for each retained $p$, a
number $1\le b_\circ\le p$ and a partition of $\Delta$ into
$O(p/b_\circ)$ sets of size $O(b_\circ)$, called cells, with the
following properties.
\begin{enumerate}[label=\textup{(\roman*)}]
\item Each cell has a centre $\zeta\in\Delta$. For every member
$\eta$ there is $x_\eta\in E_p^\times$ with
\[
 h_W(x_\eta)\le2L_M,\qquad v_p(x_\eta-\eta/\zeta)\ge c_* n.
\]
Together the $x_\eta$ generate a group of rank at most $r$
modulo torsion.
\item Fix any $t$ cells, allowing repetitions. At most $p^{o(1)}$
cells contain an $\eta$ satisfying
\begin{equation}\label{eq:span}
 a_0\eta\equiv\sum_{i=1}^{t}a_i\eta_i\pmod q,\qquad
 a_i\in\Z,\quad \max_i|a_i|\le M^C,\quad a_0\ne0
\end{equation}
for some $\eta_i$ in the respective fixed cells. The coefficients
and the $\eta_i$ may depend on $\eta$. The estimate is uniform
over the prescribed cells.
\end{enumerate}
\end{lemma}

\begin{proof}
The partition and (i) are obtained by a direct construction.
Part (ii) is proved by contradiction, in three steps. First,
among the cells that are reached, a large set of centres is
selected whose pairwise ratios admit no algebraic approximation
of small degree and height. Next, the sequences of data indexed
by $p$ are reduced to a field $\mathbb L$ with an algebraically
closed subfield $\mathbb F$, in which the congruences
\eqref{eq:span} become linear relations over $\mathbb F$.
Finally, in the span over $\mathbb F$ of the prescribed centres,
a nonzero element has only finitely many factorizations into a
fixed number of lines.

\emph{Construction.}
Use $E_p,d,r,c_*$ of Lemma~\ref{lem:uniform}. Put
\[
 \mathcal B=\{\eta\in\Delta:\ \exists y\in E_p,\ h_W(y)\le L_M,\
                            v_p(y-\eta)\ge c_*n\},
 \qquad b_\circ=|\mathcal B|.
\]
Then $1\in\mathcal B=\mathcal B^{-1}$. Each lift $y$ is unique
by \eqref{eq:prodform}. The lifts have rank at most $r$ by
Lemma~\ref{lem:uniform} with $(D,C',c)=(d,1,c_*)$.

For fixed $j\ge1$, $|\mathcal B^j|\ll_j b_\circ$. The logarithmic
vectors of products of $j$ lifts lie in a ball of radius $2jL_M$
in dimension at most $r$. Cover it by $O_{j,r}(1)$ sets of
diameter at most $L_M$. Two products in one set have ratio in
$E_p$ of height at most $L_M$, so their Teichm\"uller ratio
belongs to $\mathcal B$. More generally, the $\eta$ occurring
in \eqref{eq:appr} for any fixed triple lie in a bounded number
of translates of $\mathcal B$. First separate the boundedly many
classes of $x$ modulo $E_p^\times$. Within each class use one
field containing the finite family. The height is absolute;
the logarithmic map factors through the same multiplicative
group modulo torsion. The vectors thus have rank at most $r$
and norm at most $2C'L_M$.
The same covering applies by \eqref{eq:precision}.

Take a maximal collection of disjoint translates $\zeta\mathcal B$.
There are at most $(p-1)/b_\circ$ centres, and
$\zeta\mathcal B^2$ cover $\Delta$. Assign each element to one
of the enlarged translates containing it, keeping each centre in
its own cell. Products of two lifts give (i). Every translate of
$\mathcal B$ contains at most one centre.

\emph{Separating the centres.}
If (ii) fails, there are $\epsilon>0$ and a further infinite
subsequence with $t$ prescribed cells at each $p$ giving at least
$p^\epsilon$ target cells. For a fixed integer $j\ge1$ join two
distinct target centres when their ratio admits an approximation
\eqref{eq:appr} with $(D,C',c)=(j,j,1/j)$. Inversion preserves
this condition. By the covering just proved, the degree is
bounded by $K_j$ once $p\ge P_j$. Choose $j_p\to\infty$ so slowly
that $p\ge P_{j_p}$ and $K_{j_p}\le p^{\epsilon/3}$. A greedy
independent set has at least $p^{\epsilon/2}$ members for large $p$.

Fix an integer $\ell>2/\epsilon$. Among the ordered $\ell$-tuples
from this set some product in $\Delta$ has at least
$p^{\ell\epsilon/2-1}$ representations. List these tuples for
each $p$. Each fixed index is defined for all sufficiently large
$p$. The congruences \eqref{eq:span} will give infinitely many
factorizations of one element in a finite-dimensional space.

\emph{Passing to a field.}
For each centre in each indexed tuple choose representatives and
coefficients satisfying \eqref{eq:span}. Form the countable ring $\mathcal A$ of
sequences of algebraic numbers generated initially by the rational
constants, these integer coefficients and the
lifts in (i) of the ratios of all members used to their centres.
Fill finitely many missing entries by $1$. Close under
coordinatewise inversion with $0$ sent to $0$ and under adjoining
all roots of monic polynomials. For the latter operation list the
roots in any order at each $p$ and include the resulting finitely
many sequences. Countably many iterations suffice. Each sequence
still has bounded degree and height $O(L_M)$, with bounds depending
on that sequence. For roots use the compositum of the coefficient
fields and the local bound by the largest of $1$ and the coefficient
norms, with an extra factor of two at infinity.

Let $\mathcal R$ be the countable ring of local sequences generated
by $\mathcal A$ and the sequences of centres in the tuples and
the prescribed cells. For $z=(z_p)\in\mathcal R$,
$v_p(z_p)\ge-o(n)$ by \eqref{eq:prodform}, since centres are
units. A diagonal subsequence gives simultaneous limits
\[
              v_*(z)=\lim_p v_p(z_p)/n\in[0,+\infty]
                   \qquad(z\in\mathcal R).
\]
The valuation laws make $\mathfrak p=\{z:v_*(z)>0\}$ a proper
prime ideal. Put $\mathbb L=\operatorname{Frac}(\mathcal R/\mathfrak p)$
and let $\mathbb F$ be the image of $\mathcal A$. A sequence in
$\mathcal A$ of nonzero image is eventually nonzero, so its
coordinatewise inverse gives an inverse in $\mathbb F$.
All monic polynomials split there. Thus $\mathbb F$ is
algebraically closed.

Write $\zeta_1,\ldots,\zeta_t$ also for the images of the prescribed
centres. Substitution of (i) in \eqref{eq:span} gives an identity
in $\mathbb L$, since the error has valuation at least $c_*n$.
The image of $a_0$ is nonzero by \eqref{eq:prodform} and the lifts
are units. All factors of the chosen product therefore lie in
\[
              V=\operatorname{span}_{\mathbb F}
                   (\zeta_1,\ldots,\zeta_t)\subset\mathbb L.
\]
If the images of two sequences of selected centres $\zeta,\zeta'$
are proportional over $\mathbb F$, let $x\in\mathcal A$ represent
their ratio. Then $v_*(\zeta-x\zeta')>0$, so for some fixed
$c>0$ and all large retained $p$,
\[
                 v_p(\zeta_p/\zeta'_p-x_p)\ge cn .
\]
The degree and height bounds on $x_p$ give fixed $D,C'$.
Once $j_p\ge\max(D,C',1/c)$ distinct centres would be adjacent.
Thus $\zeta_p=\zeta'_p$ eventually. Applied in each position,
this shows that distinct indices give distinct ordered tuples
of lines in $V$.

\emph{Finiteness of the factorizations.}
For the multiplication map $\mathsf m:V^{\otimes\ell}\to\mathbb L$
the kernel contains no nonzero pure tensor. Given a nonzero
product $z$, the tuples of lines with product line $\mathbb Fz$
form the intersection of the Segre variety with
$\mathbf P(\mathsf m^{-1}(\mathbb Fz))$. This intersection avoids the
hyperplane $\mathbf P(\ker\mathsf m)$ there. A positive-dimensional
projective variety over an algebraically closed field meets every
hyperplane. If the ambient projective space is a point the
conclusion is immediate. The intersection is therefore finite,
a contradiction.
\end{proof}

\subsection{The moment estimate on a torus}

Let $\mathcal X$ be a finite subset of $E^\times$ for a number
field $E$ of degree at most $d$. Its additive span over $\Z$ is
free of finite rank. On the dual torus with Haar probability
measure write $[a]$ for the character of frequency $a$. Thus
$[jx]=[x]^j$.

\begin{lemma}\label{lem:torus}
Suppose $\mathcal X$ generates a multiplicative group of rank at
most $r$ modulo torsion. For $1\le U\le V\le M$, $M\ge2$,
$|c_x|\le1$ and $t_x\in\mathbf R$,
\[
 \left\|\sum_{x\in\mathcal X} c_x
 \sum_{j\perp\mathcal D} b_j\bigl(w(j/V)-w(j/U)\bigr)
            e(jt_x)[jx]\right\|_{2k}^2\ll |\mathcal X|\log M .
\]
The constant depends only on $d,r,k,g,w$ and the cardinality bound
for $\mathcal D$.
\end{lemma}

\begin{proof}
For trigonometric polynomials $P,Q$ with
$\int P\bar Q|Q|^{2k-2}=0$,
\begin{equation}\label{eq:peel}
        \|P+Q\|_{2k}^2\le\|Q\|_{2k}^2+C_k\|P\|_{2k}^2 .
\end{equation}
The linear terms vanish on expanding the $2k$th power.
By H\"older the terms with $j\ge2$ factors from $P,\bar P$
cost at most $\binom{2k}{j}\|P\|_{2k}^j\|Q\|_{2k}^{2k-j}$.
Bound each odd power product by the mean of its neighbours and
compare with the $k$th power of the right side. The coefficient
of $\|Q\|_{2k}^2$ in \eqref{eq:peel} is one. Hence successive pieces $P$ may be
removed at the cost of $C_k$ times the sum of their squared norms
if no frequency in $P$ can cancel $2k-1$ remaining frequencies
with either sign.

Choose at most $r$ independent rows spanning the finite
valuation matrix of a generating set for the multiplicative
group. Let $\mathcal T$ consist of the rational primes below
the selected places. Write $j=am$ with $a$ supported on
$\mathcal T$, $m\perp\mathcal T$. Then $b_j=b_a b_m$ and
\[
 \sum_{a\ {\rm supported\ on}\ \mathcal T}|b_a|
    \le\prod_{\ell\in\mathcal T}(1-\ell^{-1/2})^{-2}\ll_r1 .
\]
By the triangle inequality it suffices to fix $a\perp\mathcal D$,
remove $b_a$ and give a uniform bound.

Partition smoothly in $j=am$ using $w(s/2)-w(s)$ with
$s=j/2^i$, $0\le i\le\lceil\log_2 M\rceil+1$.
At fixed $x,i$ the piece has supremum $O(1)$. Indeed, including
$w(j/V)-w(j/U)$ gives a weight $W_0(s)$ supported in $[1/2,2]$
with uniformly bounded derivatives, since in each transition
$2^i$ is comparable to the endpoint. Deplete $b_m$ at
$\mathcal D\cup\mathcal T$ by \eqref{eq:conv}. The absolute sum
of the inverse coefficients is at most
$\prod_{\ell\in\mathcal D\cup\mathcal T}(1+\ell^{-1/2})^2$.
For the coefficient at $d'$ put $Y=2^i/(ad')$. Each phase,
including the translation $t_x$, gives a sum of the form
\[
 \sum_{l\ge1} b_l W_0(l/Y)e(lv)
  = Y^{-1}\int_\mathbf R K(t)\,
         g\left(v+\frac{t+\mathrm i}{Y}\right)dt
 \qquad(v\in\mathbf R),
\]
where $\int K(t)e(st)\,dt=W_0(s)e^{2\pi s}/s$, extended by
zero off the support. Two integrations by parts give
$\|K\|_1\ll1$. Also $y|g(v+\mathrm i y)|\ll_g1$ by invariance
and decay at the cusps. This proves the supremum bound.

At each selected finite place the valuation of $jx$ is that of
$x$ shifted by the valuation of $a$. Group by this valuation
and remove the smallest group in valuation order first.
The ultrametric inequality gives the noncancellation in
\eqref{eq:peel}. Repeat within each group at the next place.

Next, at each embedding $\tau:E\hookrightarrow\C$, group the pairs
$(x,i)$ by
\[
                 2^\nu\le2^i|\tau x|<2^{\nu+1}.
\]
Split the integers $\nu$ into residue classes modulo a fixed
integer $J$ with $2^J>16k$, using Cauchy's inequality at cost $J$
for the squared norm. Within each residue class remove the largest
remaining $\nu$. Its frequencies have absolute value at least
$2^{\nu-1}$ at $\tau$, whereas the remaining ones have absolute
value at most $2^{\nu-J+2}$. Thus \eqref{eq:peel} applies again.
There are at most $r+d$ stages, each summing squared norms.
The total factor is bounded in terms of $r,d,k$.

In any final group two pairs $(x,i),(x',i')$ have $x/x'$ a unit
and
\[
              \tfrac12\le 2^{i-i'}|\tau(x/x')|\le2
                         \quad\text{for all }\tau .
\]
The product formula gives $|i-i'|\le1$. The units have bounded
height and degree, so there are $O_d(1)$ by Northcott.
Each group therefore has $O_d(1)$ pairs. The supremum estimate
and the count $O(|\mathcal X|\log M)$ of all pairs give the result.
\end{proof}

\subsection{Summing over the cells}

\begin{proof}[Proof of Theorem~\ref{th:even}]
Fix $k,\alpha,u,\beta,g,w$, the bounds in $L_M\asymp p^\alpha$
and a bound on $|\mathcal D|$. Suppose the quotient of the left
of \eqref{eq:allmoments} by $p^k L_M^k$ exceeds $p^\epsilon$
for some fixed $\epsilon>0$ along a sequence with $p\to\infty$.
The phases, weights and deleted primes may all vary. Apply
Lemma~\ref{lem:cells} with $t=k$, $C=k+1$. The degree and rank
bounds are fixed on the retained subsequence.

For $1\le U\le V\le M$ let $Y_{\mathcal C}$ be the sum in
\eqref{eq:allmoments} with $G_{U,V}$ and $\eta$ restricted to a
cell $\mathcal C$. For uniform $x\bmod q$,
\begin{equation}\label{eq:cellnorm}
                \|Y_{\mathcal C}\|_{2k}^2\ll|\mathcal C|L_M .
\end{equation}
Take $Q=p^{\lfloor c_*n\rfloor}$ and write $x=x_0+(q/Q)y$.
For fixed $x_0$ average over $y\bmod Q$. The result for
$|Y_{\mathcal C}|^{2k}$ equals the Haar moment in
Lemma~\ref{lem:torus} with $\mathcal X=\{x_\eta:\eta\in\mathcal C\}$
and phases $t_\eta+\eta x_0/q$. These lifts are distinct since
different elements of $\Delta$ differ modulo $p$. In fact, for
$1\le j_i\le M$ and any $2k$ signs,
\[
 \sum_i\pm j_i\eta_i\equiv0\pmod Q
   \quad\Longleftrightarrow\quad
 \sum_i\pm j_i x_{\eta_i}=0 .
\]
After division by the centre the congruence gives an algebraic
sum of valuation at least $\lfloor c_*n\rfloor$. Its degree is
bounded and its height is $O_k(L_M)$, so \eqref{eq:prodform}
forces equality. The converse follows by reduction. The two
orthogonality relations thus retain exactly the same terms with
their original complex coefficients. Applying Lemma~\ref{lem:torus}
and averaging over $x_0\bmod q/Q$ proves \eqref{eq:cellnorm}.

Subdivide $[\beta,1]$ into finitely many intervals $[a',a]$ of
length below $\beta/(2k)$. By telescoping and the triangle
inequality it suffices to take $V=M^a$, $U=M^{a'}=V^{1-\vartheta}$
on one interval. Thus $\vartheta<1/(2k)$. Expand the moment by
ordered tuples of $2k$ cells. For one choice of $\eta_i$ from
each cell consider the rows
\begin{equation}\label{eq:rows}
 (j_1,\ldots,j_k,-j_{k+1},\ldots,-j_{2k}),\qquad
 \sum_{i\le k} j_i\eta_i\equiv\sum_{i>k}j_i\eta_i\pmod q,
 \qquad U/2\le j_i\le V .
\end{equation}

\emph{Rank at least $k$ for some choice.}
Fix a choice of representatives admitting $k$ independent rows.
In those rows take $k$ columns with
nonzero determinant. Multiplication by the adjugate gives
\eqref{eq:span} for these $k$ representatives in terms of the
others with coefficients at most $k!V^k\le M^{k+1}$ in absolute
value. This uses no division modulo $q$. Once the other $k$
cells are given, each of the $k$ cells has at most $p^{o(1)}$
choices by Lemma~\ref{lem:cells}(ii). There are thus
$O((p/b_\circ)^k p^{o(1)})$ tuples. For each, retain the
expectation of the product of the $2k$ cell sums, the last $k$
conjugated, with \emph{all} choices of representatives.
H\"older and \eqref{eq:cellnorm} bound its absolute value by
$O((b_\circ L_M)^k)$. Summing gives $O(p^{k+o(1)}L_M^k)$.

\emph{Rank below $k$ for every choice.}
For each tuple of representatives there are $O(V^{k-1})$ rows
by projecting their span injectively onto independent coordinates.
Here absolute values may be taken term by term. By the divisor
bound in \eqref{eq:rs} the product of the $2k$ coefficients costs
at most $V^{-k(1-\vartheta)+o(1)}$. The total is
\[
           \ll p^{2k}V^{-1+k\vartheta+o(1)}=o(1)
\]
since $V\ge M^\beta$. The two estimates contradict the assumed
power loss on the original sequence.
\end{proof}

\section*{Disclosure} The authors used ChatGPT (OpenAI) and Claude Fable (Anthropic) to locate relevant literature, check mathematical arguments and improve the exposition of the paper. These tools also suggested simplifications to some of the authors' original proofs. The authors independently verified all mathematical arguments and references and take full responsibility for the content of the paper.

\end{document}